\documentclass[10pt]{article}
\usepackage[english]{babel}
\usepackage{natbib}
\usepackage{url}
\usepackage{inputenc}
\usepackage{amsfonts}
\usepackage{amsmath}
\usepackage{empheq}
\usepackage{graphicx}
\usepackage{subcaption}
\graphicspath{{images/}}
\usepackage{parskip}
\usepackage{fancyhdr}
\usepackage{bbold}
\usepackage{amssymb}
\usepackage{vmargin}
\usepackage{array}
\usepackage{amsthm}
\usepackage[ruled,vlined]{algorithm2e}
\usepackage{hyperref}
\usepackage{caption}
\usepackage{float}
\usepackage{fourier-orns}
\usepackage{listings}
\usepackage{mathtools}

\usepackage[shortlabels]{enumitem}
\mathtoolsset{showonlyrefs=true}
\usepackage{epsfig}

\usepackage[bbgreekl]{mathbbol}
\usepackage[scr=boondoxo,scrscaled=1.05]{mathalfa}

\newtheorem{assumption}{Assumption}
\newtheorem{theorem}{Theorem}[section]

\newtheorem{lemma}[theorem]{Lemma}
\newtheorem{remark}{Remark}[section]
\theoremstyle{definition}

\newtheorem{prop}{Proposition}[section]

\newcommand{\cha}{\mathbb{1}_{\Omega_0}}

\newcommand{\om}{{\Omega_{0}}}
\newcommand{\R}{{\mathbb{R}}}

\newcommand{\bydef}{\stackrel{\mbox{\tiny\textnormal{\raisebox{0ex}[0ex][0ex]{def}}}}{=}}

\usepackage[dvipsnames]{xcolor}

\makeatletter
\newcommand\subsubsubsection{\@startsection{paragraph}{4}{\z@}{-2.5ex\@plus -1ex \@minus -.25ex}{1.25ex \@plus .25ex}{\normalfont\normalsize\bfseries}}
\newcommand\subsubsubsubsection{\@startsection{subparagraph}{5}{\z@}{-2.5ex\@plus -1ex \@minus -.25ex}{1.25ex \@plus .25ex}{\normalfont\normalsize\bfseries}}
\makeatother
\title{Proving the existence of localized solutions with continuous symmetries in the planar Swift--Hohenberg PDE}
\author{
Dominic Blanco
\footnote{Rutgers University, Department of Mathematics, 110 Frelinghuysen Road, Piscataway, NJ, 08854, USA. {\tt dominic.blanco@rutgers.edu}}
}
\begin{document}

\maketitle
\begin{abstract}
    In this article, we extend the framework developed by Cadiot, Lessard, and Nave (2024) to obtain rigorous proofs of existence of smooth, localized solutions to semilinear partial differential equations possessing continuous symmetries. Because of these symmetries (translations and rotations), solutions are not isolated. Following van den Berg and Blanco (2026), we isolate a solution within its group orbit by adding unfolding parameters and phase conditions, which leads to an augmented zero finding problem, for which we derive a Newton--Kantorovich approach based on the construction of an approximate inverse around an approximate solution $\overline{u}$. More specifically, combining a meticulous analysis and computer-assisted techniques, the Newton--Kantorovich approach is validated thanks to the computation of explicit bounds. We present the strategy for constructing $\overline{u}$ and the approximate inverse, as well as the computation of these bounds. We demonstrate the methodology on the planar Swift--Hohenberg PDE by proving the existence of localized patterns, for which no spatial symmetry is enforced, and we discuss their (in)stability. The algorithmic details to perform the computer-assisted proofs can be found on GitHub (Blanco, 2026).
    \end{abstract}

\begin{center}
{\bf \small Key words.} 
{ \small Localized stationary planar patterns, Swift--Hohenberg, Continuous symmetries, Unfolding parameters, Computer-Assisted Proofs, (In)stability analysis}
\end{center}
\section{Introduction}
In this paper, we apply the approach of \cite{unbounded_domain_cadiot} to constructively prove the existence of solutions to a class of semilinear autonomous partial differential equations (PDEs) with continuous symmetries. That is, we consider a PDE of the form 
\begin{align}\label{eq : f(u)=0 on Hl_G}
     &\mathbb{F}(u) = 0, ~~ \text{ where } \mathbb{F}(u) = \mathbb{L}u + \mathbb{G}(u)\\
     \lim_{|x| \to \infty} &u(x) = 0,~\text{and}~u: \mathbb{R}^m \to \mathbb{R}.
\end{align}
In the above, $\mathbb{L}$ is a linear differential operator with constant coefficients, $\mathbb{G}$ is a polynomial operator of degree $N_{\mathbb{G}} \in \mathbb{N}$  where $N_{\mathbb{G}} \geq 2$. That is, we can decompose it as a finite sum 
 \vspace{-.3cm}
\begin{equation}\label{def: G and j}
     \mathbb{G}(u) \bydef \displaystyle\sum_{i = 2}^{N_{\mathbb{G}}}\mathbb{G}_i(u) 
     \vspace{-.2cm}
\end{equation}
where $\mathbb{G}_i$ is a product of $i$ factors, each a constant-coefficient differential operator applied to $u$.
In particular, for $i \in \{2,\dots,N_{\mathbb{G}}\}$, $\mathbb{G}_i$ can be decomposed as follows
\vspace{-.2cm}
\[
\mathbb{G}_i(u) \bydef  \mathbb{G}_{i,1}u \dots \mathbb{G}_{i,i}u
\vspace{-.2cm}
\]
 where $\mathbb{G}_{i,j}$ is a linear differential operator with constant coefficients for all  $j \in \{1, \dots, i\}$. $\mathbb{G}(u)$ depends on the derivatives of $u$ but we only write the dependency in $u$ for simplification.  \par One model that fits the form of \eqref{eq : f(u)=0 on Hl_G} is the Swift-Hohenberg equation (SH). We wish to prove the existence, local uniqueness, and (in)stability of localized stationary patterns in SH. By localized pattern, we mean a stationary solution $u = u(x)$ where $u(x) \to 0$ as $|x| \to \infty$. The SH equation is defined as
\begin{align}\label{eq : swift_hohenberg}
    u_t = -((I_d + \Delta)^2 u + \mu u + \nu_1 u^2 + \nu_2 u^3), ~~ u = u(x,t), ~~x \in \mathbb{R}^2
\end{align}
where $\mu > 0$ and $(\nu_1,\nu_2) \in \mathbb{R}^2$. Note that the sign of $\mu$ is essential in this paper while $\nu_1$ and $\nu_2$ can be chosen freely. Localized patterns in SH have been well documented. In 2D, the most popular type of patterns have dihedral symmetry (cf. \cite{jason_review_paper,sh_cadiot,jason_spot_paper,jason_ring_paper,sandstede_paper,hexagon2021lloyd,hexagon2008,squareSakaguchi_1997}). By dihedral, we mean the group $D_j$ which represents the symmetry of the $j$-gon. Various numerical and analytical studies have led to a deeper understanding of these dihedral planar patterns. In this paper, we wish to investigate patterns without this common symmetry. In fact, we will study patterns with continuous symmetries present, which introduce a variety of analytical and numerical challenges.
\begin{figure}[t]
\centering
 \begin{minipage}{.33\linewidth}
  \centering\epsfig{figure=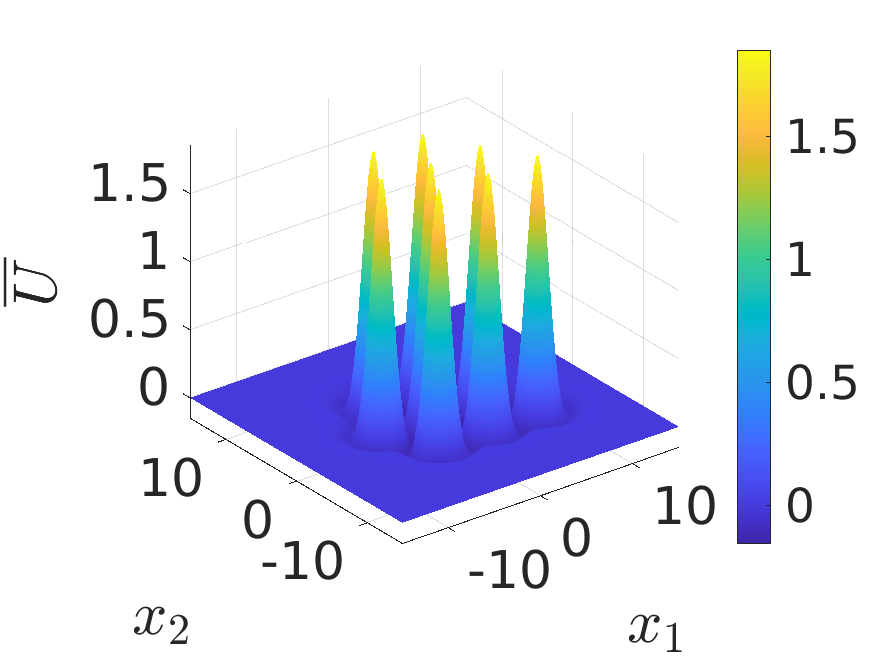,width=\linewidth}
  \end{minipage}%
 \begin{minipage}{.33\linewidth}
  \centering\epsfig{figure=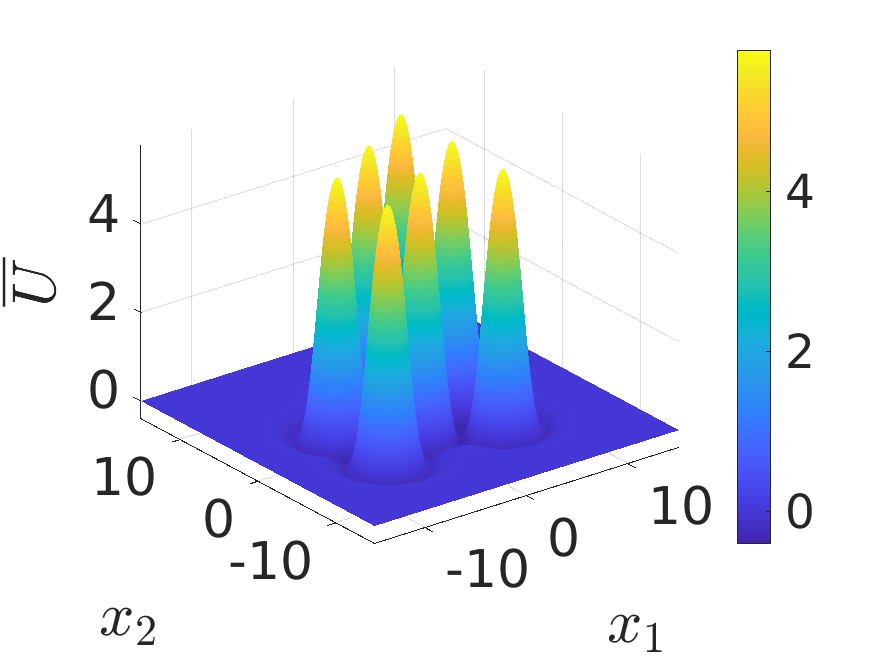,width=\linewidth}
 \end{minipage} %
 \begin{minipage}{.33\linewidth}
  \centering\epsfig{figure=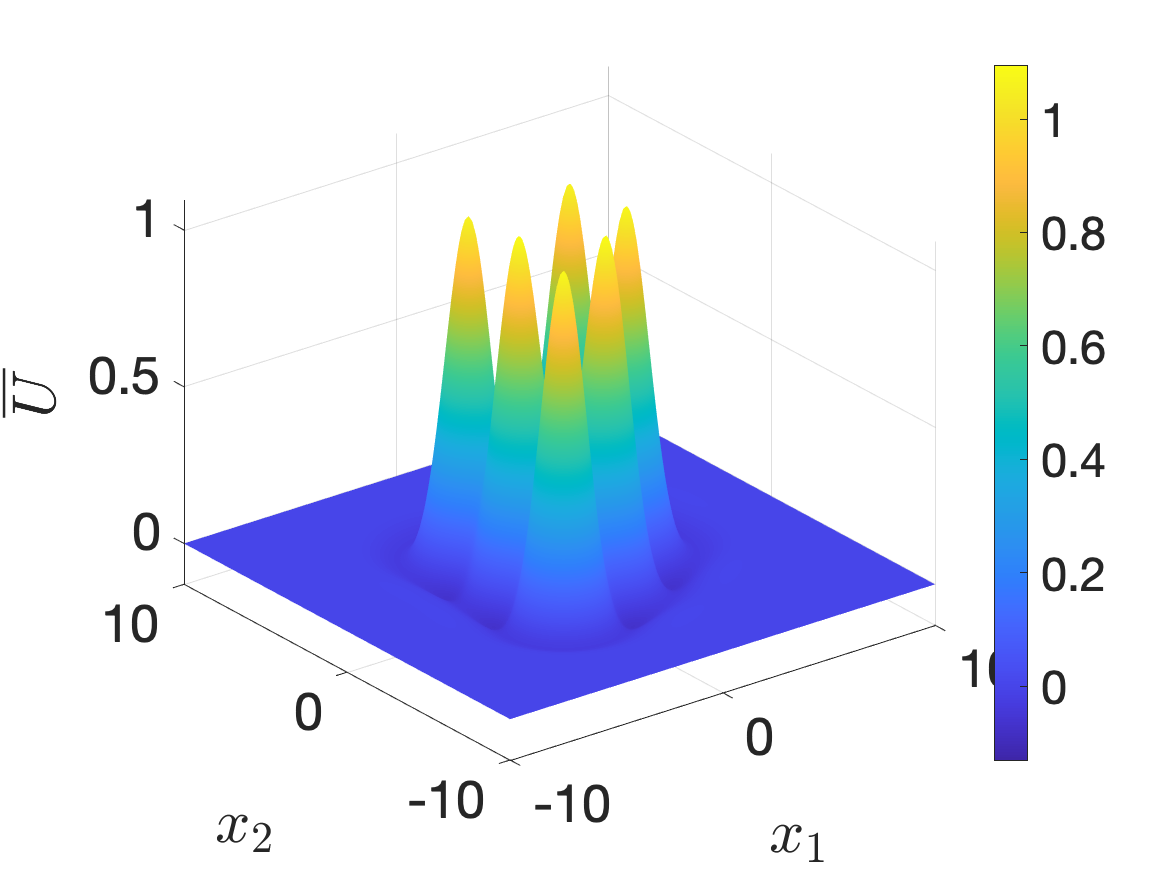,width=\linewidth}
 \end{minipage} 
 \caption{Plot of an approximate solution used to prove an unstable localized pattern in Theorem \ref{th : proof1} (L), a stable localized pattern in Theorem \ref{th : proof2} (C), and an unstable localized pattern in Theorem \ref{th : proof3} (R).}
 \label{fig : intro}\end{figure}%
\par Many works on SH require restrictions on the value of the parameter $\mu$. For instance, requiring $\mu \in (0,\mu^{*})$ for some $\mu^* > 0$. This requirement is so that one is near a bifurcation allowing for the analysis to proceed. We wish to study a wide range of patterns and not restrict the value of $\mu$. To do so, we will use computer-assisted proofs (CAPs). In \cite{olivier_radial}, the authors present a method for rigorously proving radially symmetric solutions that does not depend on the value of $\mu$. Using the radially symmetric ansatz,  the PDE is transformed into an ordinary differential equation. The approach then relies on  a rigorous enclosure of the center stable manifold by using a Lyapunov-Perron operator. This allows one to solve a boundary value problem on $(0,\infty)$. The restriction to radially symmetric solutions was removed in \cite{sh_cadiot}. In this work, the authors obtained rigorous proofs of three localized patterns in SH that are not radially symmetric again with no restrictions on the parameter values $\mu$. The aforementioned work applies a previous work by the same authors \cite{unbounded_domain_cadiot} for proving the existence and local uniqueness of localized solutions to semilinear autonomous PDEs on $\mathbb{R}^m$. The approach is based on Fourier series and describes the necessary tools to construct an approximate solution, $u_0$, and an approximate inverse $\mathbb{A}$ of the linearization $D\mathbb{F}(u_0)$ about $u_0$. Then, by using a Newton-Kantorovich approach, one can prove the existence of a true solution to \eqref{eq : f(u)=0 on Hl_G} in a vicinity of $u_0$, using the Banach fixed point theorem. This involves the computation of specific bounds, which are established rigorously in a computer-assisted manner using the arithmetic on intervals  \cite{julia_interval}. In \cite{sh_cadiot}, the three localized patterns were proven to have $D_2$-symmetry, and it was conjectured that they have more symmetry than this. This conjecture was then answered by the authors of \cite{symmetry_blanco_cadiot}, where a general approach to prove localized patterns with the symmetry of any finite group, $\mathcal{G}$, was developed. The approach begins in the same way as that of \cite{unbounded_domain_cadiot} in that an approximate solution $u_0$ is built using Fourier series. As $\mathcal{G}$ may not be a space (crystallographic) group, $u_0$ is constructed with $\mathcal{H}$-symmetry where $\mathcal{H}$ is the maximal square lattice space subgroup of $\mathcal{G}$ (cf. Definition 2.1 of \cite{symmetry_blanco_cadiot}). The authors then average $u_0$ over the remaining group elements of $\mathcal{G}$, and denote this new approximate solution $w_0$. They then use $w_0$ to perform the CAP leveraging the fact that $u_0$ (which is easier to compute with) is close to $w_0$. This leads to additional bounds that one must estimate for the Newton-Kantorovich Theorem. The authors obtained the proofs of seven distinct dihedral-symmetric patterns, including one with $D_5$-symmetry. 
\par In all of the aforementioned works, the use of symmetry was a key factor. By using the approach developed by the authors of \cite{JB_symmetries_1,JB_symmetries_2}, one can enforce space group symmetry into Fourier series coefficients and perform a proof on the space of symmetric functions. When a space group symmetry is not present, these approaches cannot be used, and it often leads to the solution having continuous symmetries. On periodic domains, to study problems with continuous symmetries, one can use the approach of the authors of \cite{continuous_sym}. Here, the authors consider the periodic version of \eqref{eq : f(u)=0 on Hl_G}, $F$. The approach again relies on Fourier series, and one constructs $u_0$ in this way. In the case of 2D SH, the kernel of $DF(u)$ at a solution $u$ contains $\partial_{1} u$ and $\partial_{2} u$. The authors then set up an augmented zero finding problem, $\overline{F}$ with two \emph{unfolding parameters} $\beta_1$ and $\beta_2$. By carefully choosing the augmented problem $\overline{F}$, one can prove that zeros of it necessarily require $\beta_1 = \beta_2 = 0$. Hence, zeros of $\overline{F}$ are equivalent to those of $F$ meaning one obtains rigorous proofs of solutions with continuous symmetries. The approach also provides a way to study the (in)stability of the solution. The authors then obtain the proofs of four periodic solutions to SH along with their (in)stability. 
\par In \cite{continuous_sym}, the authors conclude by saying that the approach could be extended to unbounded domains by adding the third element in the kernel, $\partial_\theta u = x_1 \partial_{x_2} u - x_2 \partial_{x_1} u$, with a third unfolding parameter. We will use this in this paper to obtain our rigorous proofs. Our goal will be to combine the methodologies by the authors of \cite{unbounded_domain_cadiot} and \cite{continuous_sym} to study localized patterns with continuous symmetries.
\par The remainder of this paper is organized as follows. We will begin by setting up the augmented zero finding problem in Section \ref{sec : setup} and recalling all relevant notations from \cite{unbounded_domain_cadiot} and \cite{continuous_sym}. In Section \ref{sec : CAP}, we state the Newton-Kantorovich type theorem (cf. Theorem \ref{th: radii polynomial}) and the necessary objects to apply it. One of these objects includes the approximate solutions, some of which are shown in Figure \ref{fig : intro}. In Section \ref{sec : bounds}, we perform the analysis needed to apply Theorem \ref{th: radii polynomial}. Following this, as done in \cite{continuous_sym}, we prove that the unfolding parameters vanish at a zero of the augmented system providing us with a zero of the original problem of interest. This is performed in Section \ref{sec : vanishing}. With a localized solution now proven, Section \ref{sec : instability} applies the tools developed by the author of \cite{cadiot2025stabilityanalysislocalizedsolutions} to determine the (in)stability of the solution. We then state our results in Section \ref{sec : results}, and conclude in Section \ref{sec : conclusion}. Throughout the main text, the analysis is carried out on full Fourier series under the assumption that the solution is real-valued. In the implementation, real-valuedness is enforced through a decomposition into even and odd parts, which makes the computations cheaper. Since this decomposition is an isometry, its details are deferred to Appendix~\ref{app : real valued}. 
\section{Formulation of the Problem}\label{sec : setup}
As mentioned previously, we are interested in localized stationary solutions to \eqref{eq : swift_hohenberg}. That is, solutions of the zero finding problem 
\begin{align}\label{zero finding SH}
    \mathbb{F}(u) \bydef (I+\Delta)^2 u + \mu u + \nu_1 u^2 + \nu_2 u^3, ~ u = u(x), ~ x \in \mathbb{R}^2, ~ \lim_{|x| \to \infty} u(x) = 0.
\end{align}
We write $\mathbb{F}$ as
\begin{align}
    \mathbb{F}(u) = \mathbb{L}u + \mathbb{G}(u), \qquad \mathbb{L} \bydef (I + \Delta)^2 + \mu I, \qquad \mathbb{G}(u) \bydef \nu_1 u^2 + \nu_2 u^3 .\label{def:L-and-G-sh-2d}
\end{align}
We use the Lebesgue notation $L^2 = L^2(\R^2)$ or $L^2(\Omega_0)$ for a bounded domain $\om$. We will define $\om \bydef (-d,d)^2$. More generally, $L^p = L^p(\R^2)$ is the usual $p$ Lebesgue space associated to its  norm $\| \cdot \|_{p}$, and $L^2$ is associated to its inner product $(\cdot,\cdot)_2$. Given a Banach space $X$,  denote by $\mathcal{B}(X)$ the space of bounded linear operators on $X$ and given $\mathbb{B} \in \mathcal{B}(L^2)$, denote by $\mathbb{B}^*$ the adjoint of $\mathbb{B}$ in $L^2.$ Denote by $\mathcal{S} \bydef \{u \in C^{\infty}(\mathbb{R}^2), ~ \sup_{x \in \mathbb{R}^2} |x^{\beta} \partial^{\alpha} u(x)| < \infty ~\text{for all} ~ \beta,\alpha \in \mathbb{N}_0^2\}$ the \emph{Schwartz space} on $\mathbb{R}^2$.

Denote by  $\mathcal{F} :L^2 \to L^2$ the \textit{Fourier transform} operator and
write $\mathcal{F}(f) \bydef \hat{f}$, where $\hat{f}$ is defined as 
\begin{align}\label{def : Fourier transform}
    \hat{f}(\zeta) \bydef \int_{\R^2}f(x)e^{-i2\pi x\cdot \zeta}dx
\end{align}
for all $\zeta \in \R^2$. Similarly, the \textit{inverse Fourier transform} operator is expressed as $\mathcal{F}^{-1}$ and defined as $\mathcal{F}^{-1}(f)(x) \bydef \int_{\R^2}f(\zeta)e^{i2\pi x\cdot \zeta}d\zeta$. In particular, recall the classical Plancherel's identity
\begin{equation}\label{eq : plancherel definition}
    \|f\|_2 = \|\hat{f}\|_2, \quad \text{for all }f \in L^2.
\end{equation}
Finally, for $f_1,f_2$, the continuous convolution of $f_1$ and $f_2$ is represented by $f_1*f_2$, and defined as 
\begin{equation*}
    (f_1*f_2)(x) = \int_{\mathbb{R}^2} f_1(x-y) f_2(y) dy, ~  \text{ for all } x \in \R^2.
\end{equation*}
We now recall the assumptions from \cite{unbounded_domain_cadiot}.

\begin{assumption}\label{ass:A(1)}
Assume that the Fourier transform of the linear operator $\mathbb{L}$ is given by 
\begin{equation} \label{eq:assumption1_on_L}
\mathcal{F}\big(\mathbb{L}u\big)(\zeta) = l(\zeta) \hat{u}(\zeta), \quad \text{for all } u\in L^2,
\end{equation}
where $l(\cdot)$ is a polynomial in $\zeta$. Moreover, assume that
\begin{equation} \label{eq:l>0}
|l(\zeta)| >0, \qquad \text{for all } \zeta \in \mathbb{R}^2.
\end{equation}
\end{assumption}

\begin{assumption}\label{ass : LinvG in L1}
For all $2 \leq i \leq N_{\mathbb{G}}$ and $1 \leq p \leq i$, assume that there exists a polynomial $g_{i,p} : \R^2 \to \mathbb{C}$ such that
\vspace{-.2cm}
\[
\mathcal{F}\bigg(\mathbb{G}_{i,p} u\bigg)(\zeta) = g_{i,p}(\zeta)\hat{u}(\zeta),
\quad \text{for all } \zeta \in \mathbb{R}^2, \text{ and  assume that } ~\frac{g_{i,p}}{l} \in L^1.
\vspace{-.2cm}
\]
\end{assumption}
Assumption \ref{ass:A(1)} guarantees that $\mathbb{L}$ is invertible (for SH, $l(\zeta) = (1-4\pi^2|\zeta|^2)^2 + \mu \geq \mu > 0$), whereas Assumption \ref{ass : LinvG in L1} is stronger than semilinearity as it assumes additional decay for each $g_{i,p}.$ Using Assumption \ref{ass:A(1)}, we define the Hilbert space  of function $\mathcal{H}$ as 
\begin{align}
    \mathcal{H} \bydef \biggl\{ u \in L^2 \ : \ \int_{\mathbb{R}^2} |\hat{u}(\zeta)|^2 |l(\zeta)|^2 d\zeta < \infty\biggr\}\label{def : Hl}
\end{align}associated to its natural inner product $(\cdot,\cdot)_{\mathcal{H}}$ and norm defined as
\begin{align}
    (u,v)_{\mathcal{H}} \bydef \int_{\mathbb{R}^2} \hat{u}(\zeta) \overline{\hat{v}(\zeta)} |l(\zeta)|^2 d\zeta ~ \text{and} ~ \|u\|_{\mathcal{H}} \bydef \|\mathbb{L} u\|_{2}.
\end{align}
In particular, note that $\mathbb{L} : \mathcal{H} \to L^2(\R^2)$ is an isometric isomorphism and \cite{unbounded_domain_cadiot} provides that $\mathbb{G} : \mathcal{H} \to  H^1(\R^2)$ is smooth (under Assumption \ref{ass : LinvG in L1}). 
\par Since we are interested in solutions with continuous symmetries, zeros of $\mathbb{F}$ will not be isolated. In the case of SH, define
\begin{align}
    \partial_{\theta} \bydef x_1 \partial_{x_2} - x_2 \partial_{x_1}.
\end{align}
We now provide the following useful lemma.
\begin{lemma}\label{lem : invariance identities}
Let $u \in H^4(\mathbb{R}^2) \cap C^4(\mathbb{R}^2)$ be real-valued, and assume that either $u \in \mathcal{S}$ or $\mathbb{F}(u) = 0$ outside a bounded set. Then
\begin{align}\label{eq:invariance-identity}
    (\mathbb{F}(u), \partial_{x_1} u)_2 = 0, ~~(\mathbb{F}(u), \partial_{x_2} u)_2 = 0, ~~(\mathbb{F}(u), \partial_{\theta} u)_2 = 0.
\end{align}
\end{lemma}
\begin{proof}
The proof can be found in Appendix \ref{app : invariance}.
\end{proof}
In particular, the identities \eqref{eq:invariance-identity} hold for all real-valued functions $u \in \mathcal{S}$ or where $\mathbb{F}(u) = 0$ outside a bounded set, not only for solutions. $\partial_{x_j}$ is the infinitesimal generator for translation in the $x_j$ direction and $\partial_{\theta}$ is that for rotations. Translation and rotation invariance explains why the solution is not isolated. Since we have these three invariant directions, we augment $\mathbb{F}$ with three unfolding parameters $\beta_1, \beta_2$ and $\beta_3$ and three phase conditions. As we have added three unfolding parameters, we consider the spaces
\begin{align}
    H_1 \bydef \mathbb{R}^3 \times \mathcal{H}, ~ \text{and} ~ H_2 \bydef \mathbb{R}^{3} \times L^2.
\end{align}
Given $w \bydef (\beta_1,\beta_2,\beta_3,u)$, we define their norms as
\begin{align}
    \|w\|_{H_1} \bydef \sqrt{|\beta_1|^2 + |\beta_2|^2 + |\beta_3|^2 + \|u\|_{\mathcal{H}}^2}, ~ \text{and} ~ \|w\|_{H_2} \bydef \sqrt{|\beta_1|^2 + |\beta_2|^2 + |\beta_3|^2 + \|u\|_{2}^2}.
\end{align}
Now, let $\overline{u}$ be a real valued \emph{approximate} solution, i.e.~$\mathbb{F}(\overline{u}) \approx 0$. For $w \bydef (\beta_1,\beta_2,\beta_3,u)$ we consider the augmented system $\overline{\mathbb{F}} : H_1 \to H_2$ as
\begin{align}
    \overline{\mathbb{F}}(w) \bydef \begin{bmatrix}
        ( \mathbb{L}(u-\overline{u}),\xi_1)_2 \\
        (\mathbb{L}(u-\overline{u}),\xi_2)_2 \\
        (\mathbb{L}(u-\overline{u}),\xi_3)_2 \\
        \mathbb{F}(u) + \beta_1 \xi_4+ \beta_2 \xi_5+ \beta_3 \xi_6
    \end{bmatrix},\label{def:F_bar-2d}
\end{align}
where $\xi_j \in  L^2(\mathbb{R}^2)$ for $j = 1,2,3$ and $\xi_j \in H^s(\mathbb{R}^2)$ for some $s \in \left(1,\frac{3}{2}\right)$ for $j = 4,5,6$ are fixed functions. Moreover, for $j = 4,5,6$, we have $\mathrm{supp}(\xi_j) \subset \overline{\om}$. In practice, we choose 
\begin{align}
    &\xi_1 \approx  \mathbb{L}^{-1}\partial_{x_1} \overline{u}, ~\xi_2 \approx  \mathbb{L}^{-1}\partial_{x_2} \overline{u}, ~\xi_3 \approx \mathbb{L}^{-1} \partial_{\theta} \overline{u},~\xi_4 \approx \partial_{x_1} \overline{u},~\xi_5 \approx \partial_{x_2} \overline{u},~\xi_6 \approx \partial_{\theta} \overline{u}.
\end{align}
The unfolding parameters are Lagrange multipliers for the phase conditions. These fix the position of $u$ along the group orbit generated by translations and rotations. By the way we choose the $\xi_j$'s, these are enforced up to the (small) error in the approximations $\xi_j \approx \mathbb{L}^{-1}\partial \overline{u}$. In particular, 
\[
  D\overline{\mathbb{F}}(w) = \begin{bmatrix}
        0 & 0 & 0 & \xi_1^*\mathbb{L}  \\
        0 & 0 & 0 & \xi_2^*\mathbb{L}  \\
        0 & 0 & 0 & \xi_3^*\mathbb{L}  \\
        \xi_4 & \xi_5 & \xi_6 & D\mathbb{F}(u)
    \end{bmatrix}
\]
where $\xi_j^*$ denotes the functional $v \mapsto (v,\xi_j)_2$. Note that the point $\overline{w} = (0,0,0,\overline{u})$ satisfies the phase conditions. We will later justify that the unfolding parameters $\beta_1, \beta_2,$ and $\beta_3$ are identically zero when we are at a solution.
\subsection{Periodic Spaces}\label{sec : periodic spaces}
We study stationary solutions of~\eqref{eq : swift_hohenberg} with no symmetry enforced. Recall that $\om = (-d,d)^2$. We also let
\begin{align}
    \tilde{n} = \left(\tilde{n}_1,\tilde{n}_2\right) \bydef \left(\frac{n_1}{2d},\frac{n_2}{2d}\right).
\end{align}
We represent $u$ on $\om$ by its full Fourier series
\[
    u(x) = \sum_{n \in \mathbb{Z}^2} a_n \mathrm{e}^{2\pi i \tilde{n} \cdot x}.
\]
We identify $u$ with its sequence of Fourier coefficients $(a_{n})_{n \in \mathbb{Z}^2}$. We work with complex sequences that represent real-valued functions. That is, they correspond to conjugate symmetric sequences, ~$a_{-n} = a_n^*$, where $*$ denotes complex conjugation. Let $\ell^p$ denote the following Banach space
\begin{align}    \ell^p \bydef \left\{U = (u_n)_{n \in \mathbb{Z}^2}: ~ \|U\|_p \bydef \left( \sum_{n \in \mathbb{Z}^2} |u_n|^p\right)^\frac{1}{p} < \infty \right\}.
\end{align}
For the special case $p=2$, $\ell^2$ is a Hilbert space on sequences and we denote $(\cdot,\cdot)_2$ its inner product given by
\[
(U,V)_2 \bydef \sum_{n \in \mathbb{Z}^2} u_n v_n^*
\]
for all $U = (u_n)_{n \in \mathbb{Z}^2}, V = (v_n)_{n \in \mathbb{Z}^2} \in \ell^2.$
Moreover, for a bounded operator $K : \ell^2 \to \ell^2$, $K^*$ denotes the adjoint of $K$ in $\ell^2$. 
\par Now, the differential operators $\mathbb{L}$ and $\mathbb{G}$ have Fourier coefficients equivalents.  The linear differential operator $\mathbb{L}$ has a Fourier coefficients representation $L$, which is an infinite diagonal matrix with coefficients $\left(l(\tilde{n})\right)_{n\in \mathbb{Z}^2}$ on the diagonal where 
$l$ is the symbol of $\mathbb{L}$ given in \eqref{eq:assumption1_on_L}, that is, $(LU)_n \bydef l(\tilde{n})U_n = \left((1-4\pi^2|\tilde{n}|^2)^2 + \mu\right)U_n$ for all $n \in \mathbb{Z}^2$. Hence, we can also define the space $\mathscr{h}$ as 
\begin{align}
    \mathscr{h} \bydef \{U \in \ell^2, ~ \|U\|_{\mathscr{h}} \bydef \|LU\|_{2} < \infty\}.
\end{align}
Now, given Fourier coefficients $U = (U_n)_{n \in \mathbb{Z}^2},  V= (V_n)_{n \in \mathbb{Z}^2}$ corresponding to the usual exponential Fourier series expansion, we define the discrete convolution as 
\[
(U*V)_n = \sum_{k \in \mathbb{Z}^2} U_{n-k}V_k.
\]
Using this, $\mathbb{G}$ has a Fourier coefficients representation $G$, for which products of functions are turned into discrete convolutions for sequences: $G(U) \bydef \nu_1 U*U + \nu_2 U*U*U$.
We also recall that Young's convolution inequality is applicable and 
\begin{align}\label{eq : youngs inequality}
    \|U*V\|_2 \leq \|U\|_2\|V\|_1
\end{align}
for all $U \in \ell^2$ and all $V \in \ell^1$. In fact, given $U \in \ell^1$, this above allows to  define
\begin{align}\label{def : discrete conv operator}
    \mathbb{U}: \ell^2 &\to \ell^2 \\
    V &\mapsto  U * V
\end{align}
 the discrete convolution operator associated to $U$. We also define the spaces $X_1 \bydef \mathbb{R}^3 \times \mathscr{h}, X_2 \bydef \mathbb{R}^3 \times \ell^2$. Letting $W \bydef (\beta_1,\beta_2,\beta_3,U)$, we define their norms as
 \begin{align}
     \|W\|_{X_1} \bydef \sqrt{|\beta_1|^2 + |\beta_2|^2 + |\beta_3|^2 + |\om| \|U\|_{\mathscr{h}}^2}, ~ \text{and} ~ \|W\|_{X_{2}} \bydef \sqrt{|\beta_1|^2 + |\beta_2|^2 + |\beta_3|^2 + |\om| \|U\|_{2}^2}.
 \end{align}
At this point, we now have everything we need to define $F : \mathscr{h} \to \ell^2$ as
\begin{align}
    F(U) \bydef LU + G(U).
\end{align}
Now, let $\Xi_j \bydef \gamma(\xi_j)$ for $j = 1,\dots,6$. This allows us to define $\overline{F} : X_1 \to X_2$ as
\begin{align}
    \overline{F}(W) \bydef \begin{bmatrix}
        |\om|(L(U-\overline{U}),\Xi_1)_2 \\
        |\om|(L(U-\overline{U}),\Xi_2)_2 \\
        |\om|(L(U-\overline{U}),\Xi_3)_2 \\
        F(U) + \beta_1 \Xi_4 + \beta_2 \Xi_5 + \beta_3 \Xi_6
    \end{bmatrix}.
\end{align}
We now need to establish a transition between $\mathbb{F}$ and $F$ (respectively $\overline{\mathbb{F}}$ and $\overline{F}$). This is the goal of the next section.
\subsubsection{Transition between Fourier coefficients and functions}
To begin the transition, we introduce the map
$\gamma : L^2 \to \ell^2$, given as
\begin{equation}\label{def : gamma}
    \left(\gamma(u)\right)_n \bydef  \frac{1}{|\om|}\int_{\om} u(x) e^{-2\pi i \tilde{n}\cdot x}dx
\end{equation}
for all $n \in \mathbb{Z}^2$. Similarly, we define $\gamma^\dagger : \ell^2 \to L^2$ as 
\begin{equation}\label{def : gamma dagger}
    \gamma^\dagger(U)(x) \bydef \mathbb{1}_{\om}(x) \sum_{n \in \mathbb{Z}^2} u_n e^{2\pi i \tilde{n} \cdot x}
\end{equation}
for all $x = (x_1,x_2) \in \R^2$ and all $U =\left(u_n\right)_{n \in \mathbb{Z}^2} \in \ell^2$, where $\mathbb{1}_{\om}$ is the characteristic function on $\om$. Given $u \in L^2$, $\gamma(u)$ represents the Fourier coefficients indexed on $\mathbb{Z}^2$ of the restriction of $u$ on $\om$. Conversely, given a sequence $U\in \ell^2$, $\gamma^{\dagger}\left(U\right)$  is the function representation of $U$ in $L^2.$ In particular, notice that $\gamma^\dagger\left(U\right)(x) =0$ for all $x \notin \om.$  Hence, the map $\gamma^\dagger$ provides a direct path for constructing functions in $L^2_{\om}$ thanks to sequences in  $\ell^2.$

Then, recalling similar notations from \cite{unbounded_domain_cadiot}
\begin{align}
    L^2_{\om} \bydef \left\{u \in L^2 : \text{supp}(u) \subset \overline{\om} \right\},~
   \mathcal{H}_{\om} \bydef \left\{u \in \mathcal{H} : \text{supp}(u) \subset \overline{\om} \right\}.
\end{align}
Moreover, recall that $\mathcal{B}(L^2)$ (respectively $\mathcal{B}(\ell^2)$) denotes the space of bounded linear operators on $L^2$ (respectively $\ell^2$) and denote by $\mathcal{B}_{\om}(L^2)$ the following subspace of $\mathcal{B}(L^2)$
\begin{equation}\label{def : Bomega}
    \mathcal{B}_{\om}(L^2) \bydef \{\mathbb{K}_{\om} \in \mathcal{B}(L^2) :  \mathbb{K}_{\om} = \mathbb{1}_{\om}\mathbb{K}_{\om} \mathbb{1}_{\om}\}.
\end{equation}
Finally, define $\Gamma : \mathcal{B}(L^2) \to \mathcal{B}(\ell^2)$ and $\Gamma^\dagger : \mathcal{B}(\ell^2) \to \mathcal{B}(L^2)$ as follows
\begin{equation}\label{def : Gamma and Gamma dagger}
    \Gamma(\mathbb{K}) \bydef \gamma \mathbb{K} \gamma^\dagger ~~ \text{ and } ~~  \Gamma^\dagger(K) \bydef \gamma^\dagger {K} \gamma 
\end{equation}
for all $\mathbb{K} \in \mathcal{B}(L^2)$ and all $K \in \mathcal{B}(\ell^2).$

The maps defined above in \eqref{def : gamma}, \eqref{def : gamma dagger} and \eqref{def : Gamma and Gamma dagger} are fundamental in our analysis as they allow to pass from the problem on $\R^2$ to the one in $\ell^2$ and vice-versa. Furthermore, using Parseval's identity, we obtain natural isometric isomorphisms, when restricted to the relevant spaces.
\begin{lemma}\label{lem : gamma and Gamma properties}
    The map $\sqrt{|\om|} \gamma : L^2_{\om} \to \ell^2$ (respectively $\Gamma : \mathcal{B}_\om(L^2) \to \mathcal{B}(\ell^2)$) is an isometric isomorphism whose inverse is given by $\frac{1}{\sqrt{|\om|}} \gamma^\dagger : \ell^2 \to L^2_{\om}$ (respectively $\Gamma^\dagger :   \mathcal{B}(\ell^2) \to \mathcal{B}_\om(L^2)$). In particular,
    \begin{align}\label{eq : parseval's identity}
        \|u\|_2 = \sqrt{|\om|}\|U\|_2 \text{ and } \|\mathbb{K}\|_{\mathcal{B}(L^2)} = \|K\|_{\mathcal{B}(\ell^2)}
    \end{align}
    for all $u \in L^2_{\om}$ and $\mathbb{K}\in \mathcal{B}_\om(L^2)$, and where $U \bydef \gamma(u)$ and ${K} \bydef \Gamma(\mathbb{K})$.
\end{lemma}
\begin{proof}
    The proof relies on Parseval's identity and Lemma 3.2 from \cite{unbounded_domain_cadiot}.
\end{proof}

The above lemma not only provides a one-to-one correspondence between the elements in $L^2_{\om}$ (respectively $\mathcal{B}_\om(L^2)$) and the ones in $\ell^2$ (respectively $\mathcal{B}(\ell^2)$) but it also provides an identity on norms.
\begin{remark}[Real-valuedness and the cosine/sine basis]\label{rem : real valued}
We look for real-valued solutions of $\mathbb{F}$. Theorem~\ref{th: radii polynomial} is applied on the real Hilbert spaces of real-valued functions in $H_1$ and $H_2$, so the solution obtained is real-valued by construction (see Appendix~\ref{app : real valued}). All statements and proofs below are given for $\overline{\mathbb{F}}$ and its periodic counterpart $\overline{F}$, written with full (complex exponential) Fourier series. For efficiency, however, the finite-dimensional quantities, such as the matrices $\overline{B}^N$, $M(\overline{W})$, $P^N$ and their norms, are computed in a cosine/sine basis, in which they are real rather than complex. This change of basis is an isometric isomorphism, so the computed norms are the same; the real-valued formulation used in the implementation and the corresponding transfer principle (Lemma~\ref{lem : transfer}) are given in Appendix~\ref{app : real valued}.
\end{remark}
\section{Setting up the Computer-Assisted Proof}\label{sec : CAP}
In this section, we state the Radii-Polynomial Theorem we wish to apply. By Remark~\ref{rem : real valued}, we state it for $\overline{\mathbb{F}}$ on the real Hilbert spaces of real-valued functions in $H_1$ and $H_2$. We introduce the fixed point operator $\mathbb{T} : \overline{B_r(\overline{w})} \to \overline{B_r(\overline{w})}$ given by
\begin{align}
    \mathbb{T}(w) \bydef w - \overline{\mathbb{A}}\overline{\mathbb{F}}(w).
\end{align}
We want to prove there exists an $r > 0$ such that $\mathbb{T}$ is well-defined and a contraction. To do so, we introduce the following theorem
\begin{theorem}\label{th: radii polynomial}
Let $\overline{\mathbb{A}} : H_2 \to H_1$ be a bounded linear operator. Moreover, let $\mathcal{Y}_0, \mathcal{Z}_1$ be non-negative constants and let  $\mathcal{Z}_2 : (0, \infty) \to [0,\infty)$ be a non-negative function  such that
  \begin{align}\label{eq: definition Y0 Z1 Z2}
    \|\overline{\mathbb{A}}\overline{\mathbb{F}}(\overline{w})\|_{H_1} \leq &\mathcal{Y}_0\\
    \|I_d - \overline{\mathbb{A}}D\overline{\mathbb{F}}(\overline{w})\|_{\mathcal{B}(H_1)} \leq &\mathcal{Z}_1\\
    \|\overline{\mathbb{A}}\left({D}\overline{\mathbb{F}}(h) - D\overline{\mathbb{F}}(\overline{w})\right)\|_{\mathcal{B}(H_1)} \leq &\mathcal{Z}_2(r)\|h - \overline{w}\|_{H_1}, ~~ \text{for all } h \in B_r(\overline{w})
\end{align}  
If there exists $r>0$ such that
\begin{equation}\label{condition radii polynomial}
    \frac{1}{2}\mathcal{Z}_2(r)r^2 - (1-\mathcal{Z}_1)r + \mathcal{Y}_0 <0, ~\text{and}~\mathcal{Z}_1 + \mathcal{Z}_2(r)r < 1 
 \end{equation}
then there exists a unique $\tilde{w} = (\tilde{\beta}_1,\tilde{\beta}_2,\tilde{\beta}_3,\tilde{u}) \in \overline{B_r(\overline{w})} \subset H_1$ such that $\overline{\mathbb{F}}(\tilde{w})=0$, where $B_r(\overline{w})$ is the open ball of $H_1$ centered at $\overline{w}$. 
\end{theorem}
\begin{proof}
The proof can be found in \cite{van2021spontaneous}.
\end{proof}
That $\tilde{\beta}_1 = \tilde{\beta}_2 = \tilde{\beta}_3 = 0$, and hence $\mathbb{F}(\tilde{u}) = 0$, is established in Section \ref{sec : vanishing}. In order to apply Theorem \ref{th: radii polynomial}, we need to build $\overline{u}$ and $\overline{\mathbb{A}}$. We must also choose $\xi_j$ for $j \in \{1,\dots,6\}$ and construct them with the correct properties. These objects will be the topic of the next section.
\subsection{Numerical Construction}\label{sec : numerical construction}
We follow similar steps as described in Section 4 of \cite{symmetry_blanco_cadiot}, but without the goal of enforcing any symmetry. We let $N_0$ be the size of our sequences (vectors) and $N$ be the size of our operators (matrices). We always choose $N_0 \geq N$. Given $V = (v_n)_{n \in \mathbb{Z}^2}$, we introduce the projection operators
\begin{align}
    (\pi^{\mathcal{N}}V)_n \bydef \begin{cases}
        v_n & |n| \leq \mathcal{N} \\
        0 & \mathrm{else}
    \end{cases}, ~~(\pi_{\mathcal{N}}V)_n \bydef \begin{cases}
        0 & |n| \leq \mathcal{N} \\
        v_n & \mathrm{else}
    \end{cases}.
\end{align}
We also let $I^{\mathcal{N}} \bydef \{n \in \mathbb{Z}^2, ~ |n| \leq \mathcal{N}\}$ where $|n| \bydef \max\{|n_1|,|n_2|\}$. We then construct an initial guess of the form 
\begin{align}
    \overline{u}_0(x) = \sum_{k = 1}^{K}\upsilon_k \mathrm{sech}(\rho_k \sqrt{(x_1-p_{1,k})^2 + (x_2-p_{2,k})^2}),
\end{align}
for some constants $K,\upsilon_k$ and $\rho_k$ chosen at random and $|p_{1,k}|,|p_{2,k}| \leq \frac{d}{2}$ chosen at random within this regime. The idea is to place a "spot" at a random place in the domain rather than in a dihedral ring as done in \cite{symmetry_blanco_cadiot}. We compute a Fourier series approximation of $\overline{u}_0$, which we denote by $\overline{U}_0$ with $N_0$ Fourier coefficients. We then run Newton's method on this initial guess to obtain a better approximation, still denoted $\overline{U}_0 = \pi^{N_0} \overline{U}_0$. As we chose the parameters at random, there is no guarantee that Newton's method will converge. With enough effort, we were able to get it to converge to obtain a candidate for the proof. Now, $\overline{U}_0 \in \ell^2$, but not in $\mathscr{h}$. As a result, we perform a projection into the space of trace-zero functions. As no symmetry is enforced, we need to ensure that $\overline{u}_0$ along with its first, second, and third partial derivatives are all zero on $\partial \om$. In particular, the trace zero conditions read 
\begin{align}
    \partial_{n}^j u|_{ \partial  \om} = 0 \text{ for all}~ j \in \{0,1,2,3\}\label{trace condition : general}
\end{align}
where $\partial_{n}$ is the normal derivative on $\partial  \om$.
This can be done as outlined in \cite{sh_cadiot}, and we omit the details. After performing the trace, we obtain $\overline{U} \in \mathscr{h}$. We then define $\overline{u} = \gamma^{\dagger}(\overline{U}) \in \mathcal{H}$. 
\par For the operator $\overline{\mathbb{A}}$, our construction is similar to that of a variety of previous works using this approach (cf. \cite{gs_cadiot_blanco,symmetry_blanco_cadiot,unbounded_domain_cadiot,sh_cadiot,blanco_cadiot_fassler_saddle}). Firstly, we introduce the notation 
\begin{align}
    \overline{\mathbb{L}}\bydef \begin{bmatrix}
        1 & 0 & 0 & 0 \\
        0 & 1 & 0 & 0 \\
        0 & 0 & 1 & 0 \\
        0 & 0 & 0 & \mathbb{L}
    \end{bmatrix}, ~ \overline{L} \bydef \begin{bmatrix}
        1 & 0 & 0 & 0 \\
        0 & 1 & 0 & 0 \\
        0 & 0 & 1 & 0 \\
        0 & 0 & 0 & L
    \end{bmatrix}, ~ \overline{\mathbb{1}_{\mathbb{R}^2 \setminus \om}} \bydef \begin{bmatrix}
        1 & 0 & 0 & 0 \\
        0 & 1 & 0 & 0 \\
        0 & 0 & 1 & 0 \\
        0 & 0 & 0 & \mathbb{1}_{\mathbb{R}^2 \setminus \om}
    \end{bmatrix}.\label{def : Lbar}
\end{align}
We start by building an operator $\overline{\mathbb{B}} : H_2 \to H_1$. We build it based on $\overline{B}^N$ such that
\begin{align}
    \overline{B}^N \approx \overline{\pi}^N \left(D\overline{F}(\overline{W})\overline{L}^{-1}\right)^{-1} \overline{\pi}^N, ~~ \overline{B}^N = \overline{\pi}^N \overline{B}^N\overline{\pi}^N,
\end{align}
where $\overline{\pi}^N \bydef \mathrm{diag}(1,1,1,\pi^N)$ and $\overline{\pi}_N \bydef \mathrm{diag}(0,0,0,\pi_N)$ act on $X_2$. Then, we define
\begin{align}
    \overline{B} \bydef \overline{\pi}_N + \overline{B}^N.
\end{align}
Then, we can define what we were looking for
\begin{align}
    \overline{\mathbb{B}} \bydef \overline{\mathbb{1}_{\mathbb{R}^2 \setminus \om}}
    + \Gamma^{\dagger}(\overline{B}), ~~ \overline{\mathbb{A}} \bydef \overline{\mathbb{L}}^{-1} \overline{\mathbb{B}}.
\end{align}
We now provide the notation 
\begin{align}
    \overline{\mathbb{B}} \bydef \begin{bmatrix}
        \mathbb{b}_{11} & \mathbb{b}_{12} & \mathbb{b}_{13} & \mathbb{b}_{14}^* \\
        \mathbb{b}_{21} & \mathbb{b}_{22} & \mathbb{b}_{23} & \mathbb{b}_{24}^* \\ \mathbb{b}_{31} & \mathbb{b}_{32} & \mathbb{b}_{33} & \mathbb{b}_{34}^* \\
        \mathbb{b}_{41} & \mathbb{b}_{42} & \mathbb{b}_{43} & \mathbb{b}_{44}
    \end{bmatrix}, ~ \overline{B}^N \bydef \begin{bmatrix}
        b_{11}^N & b_{12}^N & b_{13}^N & (b_{14}^N)^* \\
        b_{21}^N & b_{22}^N & b_{23}^N & (b_{24}^N)^* \\
        b_{31}^N & b_{32}^N & b_{33}^N & (b_{34}^N)^* \\
        b_{41}^N & b_{42}^N & b_{43}^N & b_{44}^N
    \end{bmatrix},
\end{align}
where, for instance, $\mathbb{b}_{44} : L^2 \to L^2$ and $b_{j4}^N \in \pi^N \ell^2$, so that $(b_{j4}^N)^* : \pi^N\ell^2 \to \mathbb{R}$, for $j = 1,2,3$. In fact, we have that $\mathbb{b}_{44} \bydef \Gamma^{\dagger}(b_{44}^N + \pi_N)$ and
\begin{align}
    \|\mathbb{b}_{44}\|_{\mathcal{B}(L^2)} = \max\{1,\|b_{44}^N\|_{\mathcal{B}(\ell^2)}\}.
\end{align}
Similarly, for $j = 1,2,3$ we have $\mathbb{b}_{j4}^*v = (\gamma(v),b^N_{j4})_{2}$ for all $v \in L^2$. Since $\gamma(v) = \gamma(\mathbb{1}_{\om}v)$, Lemma~\ref{lem : gamma and Gamma properties} gives $\|\gamma(v)\|_2 = \frac{1}{\sqrt{|\om|}}\|\mathbb{1}_{\om}v\|_2 \leq \frac{1}{\sqrt{|\om|}}\|v\|_2$, so by the Cauchy--Schwarz inequality $|\mathbb{b}_{j4}^*v| \leq \frac{1}{\sqrt{|\om|}}\|b_{j4}^N\|_2\|v\|_2$. Equality holds for $v = \gamma^\dagger(b_{j4}^N)$, since then $\gamma(v) = b_{j4}^N$ and $\|v\|_2 = \sqrt{|\om|}\|b_{j4}^N\|_2$. Therefore
\begin{align}
\|\mathbb{b}_{j4}^*\|_{\mathcal{B}(L^2,\mathbb{R})} = \frac{1}{\sqrt{|\om|}}\|b_{j4}^N\|_{2}.
\end{align} We then introduce the quantity
\begin{align}
    C_{\mathbf{B}} \bydef (|\om|^{-1}(\|b_{14}^N\|_{2}^2 + \|b_{24}^N\|_{2}^2 + \|b_{34}^{N}\|_{2}^2) + \max\{1,\|b_{44}^N\|_{\mathcal{B}(\ell^2)}\}^2)^{\frac{1}{2}} \geq \left\| \begin{bmatrix}
    \mathbb{b}_{14}^* \\
    \mathbb{b}_{24}^* \\
    \mathbb{b}_{34}^* \\
    \mathbb{b}_{44}
\end{bmatrix}\right\|_{\mathcal{B}(L^2,H_2)}.
\end{align}
With $\overline{u}$ and $\overline{\mathbb{A}}$ built, we are ready to apply Theorem \ref{th: radii polynomial} to \eqref{eq : swift_hohenberg}. Let us now compute the bounds.
\section{Computing the Bounds}\label{sec : bounds}
In this section, we aim to compute the required bounds for Theorem \ref{th: radii polynomial}.
We will begin with the $\mathcal{Y}_0$ bound. 
\begin{lemma}
Let $\mathcal{Y}_0 > 0$ be defined as 
\begin{align}
    \mathcal{Y}_0 \bydef \sqrt{\|\overline{B}^N\overline{F}(\overline{W})\|_{X_2}^2 + |\om| \|(\pi^{N_0} - \pi^N) L \overline{U} + (\pi^{3N_0} - \pi^N) G(\overline{U})\|_{2}^2}.
\end{align}
Then, it follows that $\|\overline{\mathbb{A}}\overline{\mathbb{F}}(\overline{w})\|_{H_1} \leq \mathcal{Y}_0$.
\end{lemma}
\begin{proof}
We start from the definition.
\begin{align}
    \|\overline{\mathbb{A}}\,\overline{\mathbb{F}}(\overline{w})\|_{H_1}  = \|\overline{\mathbb{B}}\,\overline{\mathbb{F}}(\overline{w})\|_{H_2}
    = \|\overline{B}\,\overline{F}(\overline{W})\|_{X_2}
    &= \sqrt{\|\overline{B}^N\overline{F}(\overline{W})\|_{X_2}^2 + \|\overline{\pi}_N\overline{F}(\overline{W})\|_{X_2}^2}.
    \end{align}
The first term involves the matrix $\overline{B}^N$ and is computed in the cosine/sine basis. For the second term, the action of $L$ can be performed without constructing the full matrix, and
    \begin{align}
    \|\overline{\pi}_N\overline{F}(\overline{W})\|_{X_2}&=\sqrt{|\om|}\|\pi_N F(\overline{U})\|_{2} = \sqrt{|\om|} \|(\pi^{N_0} - \pi^N) L \overline{U} + (\pi^{3N_0} - \pi^N) G(\overline{U})\|_{2},
\end{align}
which concludes the proof.
\end{proof}
Next, we move to the $\mathcal{Z}_2$ bound.  

\begin{lemma}\label{lem : Z2}
Let 
\begin{align}
    \kappa \bydef \|1/l\|_{2} = \left(\frac{2\sqrt{\mu} + (1 + \mu)(2\pi - 2\arctan(\sqrt{\mu}))}{16\pi\mu^{\frac{3}{2}}(1+\mu)}\right)^{\frac{1}{2}}.
\end{align}
Note that $\|u\|_{\infty} \leq \kappa \|u\|_{\mathcal{H}}$. Let $\mathcal{Z}_2(r): (0,\infty) \to [0,\infty)$ be defined as 
\begin{align}
    \mathcal{Z}_2(r) \bydef C_{\mathbf{B}} \left(\frac{2|\nu_1|\kappa }{\mu} + 6|\nu_2|\kappa^2 \sqrt{|\om|}\|\overline{U}\|_{2} + \frac{3|\nu_2| \kappa^2 r}{\mu}\right).
\end{align}
Then, it follows that $\|\overline{\mathbb{A}}(D\overline{\mathbb{F}}(h) - D\overline{\mathbb{F}}(\overline{w}))\|_{\mathcal{B}(H_1)} \leq \mathcal{Z}_2(r)r$.
\end{lemma}
\begin{proof}
Firstly, observe that
\begin{align}
    \|\overline{\mathbb{A}}(D\overline{\mathbb{F}}(h) - D\overline{\mathbb{F}}(\overline{w}))\|_{\mathcal{B}(H_1)} &=\|\overline{\mathbb{B}}(D\overline{\mathbb{F}}(h) - D\overline{\mathbb{F}}(\overline{w}))\|_{\mathcal{B}(H_1,H_2)}\\
    &= \left\|\overline{\mathbb{B}}\begin{bmatrix}
        0 & 0 & 0 & 0 \\
        0 & 0 & 0 & 0 \\
        0 & 0 & 0 & 0 \\
        0 & 0 & 0 & D\mathbb{G}(h_4) - D\mathbb{G}(\overline{u})
    \end{bmatrix}\right\|_{\mathcal{B}(H_1,H_2)} \\
    &= \left\| \begin{bmatrix}
        \mathbb{b}_{14}^* \\\mathbb{b}_{24}^* \\ \mathbb{b}_{34}^* \\
        \mathbb{b}_{44}
    \end{bmatrix}(D\mathbb{G}(h_4) - D\mathbb{G}(\overline{u}))\right\|_{\mathcal{B}(\mathcal{H},H_2)} \\
    &\leq C_{\mathbf{B}} \|D\mathbb{G}(h_4) - D\mathbb{G}(\overline{u})\|_{\mathcal{B}(\mathcal{H},L^2)}.
\end{align}
Now, let $p = h_4 - \overline{u} \in \overline{B_r(0)} \subset \mathcal{H}$. Then, using the proof of Lemma 3.4 from \cite{sh_cadiot}, we have
\begin{align}
    D\mathbb{G}(h_4) - D\mathbb{G}(\overline{u}) = 2\nu_1 \mathbb{p} + 6\nu_2 \overline{\mathbb{u}}\mathbb{p} + 3\nu_2 \mathbb{p}^2.
\end{align}
Hence, we have
\begin{align}
    \|D\mathbb{G}(h_4) - D\mathbb{G}(\overline{u})\|_{\mathcal{B}(\mathcal{H},L^2)} &= \|2\nu_1 \mathbb{p} + 6\nu_2 \overline{\mathbb{u}}\mathbb{p} + 3\nu_2 \mathbb{p}^2\|_{\mathcal{B}(\mathcal{H},L^2)} \\
    &\leq \|(2\nu_1 + 6\nu_2 \overline{\mathbb{u}})\mathbb{p}\|_{\mathcal{B}(\mathcal{H},L^2)} + 3|\nu_2| \|\mathbb{p}^2\|_{\mathcal{B}(\mathcal{H},L^2)} \\
    &= \sup_{s \in \mathcal{H}, \|s\|_{\mathcal{H}} = 1} \left(\|(2\nu_1 + 6\nu_2 \overline{u})p s\|_{2} + 3|\nu_2| \|p^2 s\|_{2}\right).
\end{align}
Now, observe that
\begin{align}
    &\|p^2s\|_{2} \leq \frac{\kappa^2}{\mu} \|p\|_{\mathcal{H}}^2 \|s\|_{\mathcal{H}} \leq \frac{\kappa^2}{\mu} r^2.\end{align} 
Also,
    \begin{align}
    \|(2\nu_1 + 6\nu_2 \overline{u})p s\|_{2} \leq 2|\nu_1|\|ps\|_{2} + 6|\nu_2| \|\overline{u}ps\|_{2} 
    &\leq  \frac{2|\nu_1|\kappa}{\mu} \|p\|_{\mathcal{H}} \|s\|_{\mathcal{H}} + 6|\nu_2|\|\overline{u}\|_{2} \|ps\|_{\infty} \\
    & \leq \frac{2|\nu_1|\kappa r}{\mu} + 6|\nu_2|\kappa^2 \sqrt{|\om|}\|\overline{U}\|_{2} r \\
    &=  \left(\frac{2|\nu_1|\kappa }{\mu} +6|\nu_2|\kappa^2 \sqrt{|\om|}\|\overline{U}\|_{2}\right) r.
\end{align}
Hence, we have the desired
\begin{align}
    \|\overline{\mathbb{A}}(D\overline{\mathbb{F}}(h) - D\overline{\mathbb{F}}(\overline{w}))\|_{\mathcal{B}(H_1)}  &\leq C_{\mathbf{B}} \left(\frac{2|\nu_1|\kappa }{\mu} + 6|\nu_2|\kappa^2 \sqrt{|\om|}\|\overline{U}\|_{2} + \frac{3|\nu_2| \kappa^2 r}{\mu}\right)r.
\end{align}
\end{proof}

Next is the $\mathcal{Z}_1$ bound. We first recall the notation from \cite{sh_cadiot}
\begin{align}
    \overline{v} \bydef 2\nu_1 \overline{u} + 3\nu_2 \overline{u}^2, ~ \overline{V} \bydef \gamma(\overline{v}), ~ \overline{V}^N \bydef \pi^{2N} \overline{V}, \overline{v}^N \bydef \gamma^{\dagger}(\overline{V}^N).\label{def : v0}
\end{align}
Notice that $\overline{\mathbb{v}} = D\mathbb{G}(\overline{u})$, the multiplication operator by $\overline{v}$. Next, let $\mathbb{M}(\overline{w}), M(\overline{W})$ be defined as
\begin{align}
    \mathbb{M}(\overline{w}) \bydef \begin{bmatrix}
        -1 & 0 & 0 & \xi_1^*\mathbb{L}  \\
        0 & -1 & 0 & \xi_2^*\mathbb{L}  \\
        0 & 0 & -1 & \xi_3^*\mathbb{L}  \\
         \xi_4 & \xi_5 & \xi_6 & \overline{\mathbb{v}}^N
    \end{bmatrix}, ~ \text{and} ~M(\overline{W}) \bydef \begin{bmatrix}
        -1 & 0 & 0 & |\om|\Xi^*_1L  \\
        0 & -1 & 0 & |\om|\Xi^*_2L \\
        0 & 0 & -1 & |\om|\Xi^*_3L \\
        \Xi_4 & \Xi_5 & \Xi_6 & \overline{\mathbb{V}}^N
    \end{bmatrix}.\label{def : M operators}
\end{align}
By construction, $\Xi_j = \pi^N \Xi_j$ for $j \in \{1,\dots,6\}$. We now have the following lemma, which provides a similar result to that from Lemma 4.12 of \cite{symmetry_blanco_cadiot}.
\begin{lemma}\label{lem : Z1 full}
Let $Z_1, \mathcal{Z}_u > 0$ be such that
\begin{align}
    &Z_1 \geq \left\| I_d - \overline{B}(I_d + M(\overline{W})\overline{L}^{-1})\right\|_{\mathcal{B}(X_2)}, ~~\mathcal{Z}_u \geq \|(\Gamma^{\dagger}(L^{-1}) - \mathbb{L}^{-1})\overline{\mathbb{v}}^N\|_{\mathcal{B}(L^2)}.
\end{align}
Then, defining
\begin{align}
    \mathcal{Z}_1 \bydef Z_1 + C_{\mathbf{B}}\left(\mathcal{Z}_u + \frac{1}{\mu} \|\overline{V} - \overline{V}^N\|_{1}\right),
\end{align}
we have $\|I_d - \overline{\mathbb{A}}D\overline{\mathbb{F}}(\overline{w})\|_{\mathcal{B}(H_1)} \leq \mathcal{Z}_1$.
\end{lemma}
\begin{proof}
First, observe that
\begin{align}
    \|I_d - \overline{\mathbb{A}}D\overline{\mathbb{F}}(\overline{w})\|_{\mathcal{B}(H_1)} &\leq \|I_d - \overline{\mathbb{A}}(\overline{\mathbb{L}} + \mathbb{M}(\overline{w}))\|_{\mathcal{B}(H_1)} + \left\|\overline{\mathbb{A}} \begin{bmatrix}
        0 & 0 & 0 & 0 \\
        0 & 0 & 0 & 0 \\
        0 & 0 & 0 & 0 \\
        0 & 0 & 0 & \overline{\mathbb{v}} - \overline{\mathbb{v}}^N
    \end{bmatrix}\right\|_{\mathcal{B}(H_1)} \\
    &= \|I_d - \overline{\mathbb{B}}(I_d + \mathbb{M}(\overline{w}) \overline{\mathbb{L}}^{-1})\|_{\mathcal{B}(H_2)} + \left\| \begin{bmatrix}
        \mathbb{b}_{14}^* \\
        \mathbb{b}_{24}^* \\
        \mathbb{b}_{34}^* \\
        \mathbb{b}_{44}
    \end{bmatrix} (\overline{\mathbb{v}} - \overline{\mathbb{v}}^N) \mathbb{L}^{-1}\right\|_{\mathcal{B}(L^2,H_2)}.\label{split Z_inf}
\end{align}
For the first term in \eqref{split Z_inf}, observe that
{\small\begin{align}
    &\|I_d - \overline{\mathbb{B}}(I_d + \mathbb{M}(\overline{w}) \overline{\mathbb{L}}^{-1})\|_{\mathcal{B}(H_2)} \leq \|I_d - \overline{B}(I_d + M(\overline{W}) \overline{L}^{-1})\|_{\mathcal{B}(X_2)} + C_{\mathbf{B}} \left\|
         \overline{\mathbb{v}}^N(\Gamma^{\dagger}(L^{-1}) - \mathbb{L}^{-1})\right\|_{\mathcal{B}(L^2)},
\end{align}}
The first term leads to the $Z_1$ bound and the second leads to the $\mathcal{Z}_u$ bound, since $\|\overline{\mathbb{v}}^N(\Gamma^{\dagger}(L^{-1}) - \mathbb{L}^{-1})\|_{\mathcal{B}(L^2)} = \|(\Gamma^{\dagger}(L^{-1}) - \mathbb{L}^{-1})\overline{\mathbb{v}}^N\|_{\mathcal{B}(L^2)}$ by taking adjoints ($\overline{\mathbb{v}}^N$, $\mathbb{L}^{-1}$ and $\Gamma^\dagger(L^{-1})$ are self-adjoint). For the second term in \eqref{split Z_inf}, we have
\begin{align}
    \left\| \begin{bmatrix}
        \mathbb{b}_{14}^* \\
        \mathbb{b}_{24}^* \\
        \mathbb{b}_{34}^* \\
        \mathbb{b}_{44}
    \end{bmatrix} (\overline{\mathbb{v}} - \overline{\mathbb{v}}^N) \mathbb{L}^{-1}\right\|_{\mathcal{B}(L^2,H_2)} &\leq C_{\mathbf{B}} \|\mathbb{L}^{-1}\|_{\mathcal{B}(L^2)} \|\overline{\mathbb{v}} - \overline{\mathbb{v}}^N\|_{\mathcal{B}(L^2)} \leq \frac{C_{\mathbf{B}}}{\mu} \|\overline{V} - \overline{V}^N\|_{1}.
\end{align}
This concludes the proof.
\end{proof}
We now compute the $Z_1$ and $\mathcal{Z}_u$ bounds. We will begin with $Z_1$, where we rely on Lemma 4.13 from \cite{symmetry_blanco_cadiot}. 
\begin{lemma}\label{lem : Z1_extra}
Let $M^N \bydef \overline{\pi}^N + \overline{\pi}^NM(\overline{W})\overline{L}^{-1}\overline{\pi}^N$. Let $Z_1 > 0$ be such that   
\begin{align}
    Z_1 \geq \varphi(Z_{1,1},Z_{1,2},Z_{1,3},Z_{1,4})
\end{align}
where $\varphi$ is defined in Lemma 4.1 of \cite{gs_cadiot_blanco} and
{\small\begin{align}
    &Z_{1,1} \bydef \sqrt{\|(\overline{\pi}^N - \overline{B}^NM^N) (\overline{\pi}^N - (M^N)^{*} (\overline{B}^N)^{*})\|_{\mathcal{B}(X_2)}},~Z_{1,3} \bydef \sqrt{\left\|\pi^NL^{-1}(\overline{\mathbb{V}}^N)^*\pi_N\overline{\mathbb{V}}^N L^{-1} \pi^N\right\|_{\mathcal{B}(\ell^2)}}\\
    &Z_{1,2} \bydef \max_{n \in \mathbb{Z}^2 \setminus I^N} \frac{1}{|l(\tilde{n})|} \sqrt{\| \overline{B}^NM(\overline{W})\pi_N M(\overline{W})^{*}(\overline{B}^N)^{*}\|_{\mathcal{B}(X_2)}},~Z_{1,4} \bydef \max_{n \in \mathbb{Z}^2 \setminus I^N} \frac{1}{|l(\tilde{n})|} \|\overline{V}^N\|_{1}.
\end{align}}
Then, $Z_1$ satisfies its bound from Lemma \ref{lem : Z1 full}.
\end{lemma}
\begin{proof}
The proof can be found in \cite{symmetry_blanco_cadiot}. 
\end{proof}
\begin{remark}
Lemma \ref{lem : Z1_extra} is one place where the benefit of the real-valued formulation is viewed. In particular, the constants $Z_{1,1}, Z_{1,2}$ and $Z_{1,3}$ involve matrix norm computations, which are more computationally efficient when using the real valued system. Hence, they can be computed through Remark \ref{rem : real valued} using the tools discussed in Appendix \ref{app : real valued}. On the other hand, $Z_{1,4}$ does not involve any matrices, and can be computed directly on full Fourier sequences. 
\end{remark}
Next is the $\mathcal{Z}_u$ bound. Note that the result from Lemma 3.12 of \cite{sh_cadiot} cannot be immediately applied since $D_2$-symmetry was required. However, we can use a similar idea to what was used in Lemma 4.4 of  \cite{symmetry_blanco_cadiot}. More specifically, the computation of $\mathcal{Z}_u$ will use a decomposition of $\overline{V}^N$ into parts of definite parity. Its result is summarized in the next lemma.
\begin{lemma}\label{lem : Zu}
Let $a,C_0,C_1(d),C_{12}(d),$ and $C_2(d) > 0$ and $b \in \mathbb{C}$ be  constants defined as follows
\begin{align} 
a &\bydef \frac{\sqrt{-1+\sqrt{1+\mu}}}{2}, ~~ b \bydef \sqrt{2}a - i \frac{\sqrt{\mu}}{2\sqrt{2}a} \\
C_0 &\bydef \sup_{r \in [0,\infty)}  e^{\sqrt{2} ar}\left|\frac{1}{2i\sqrt{\mu}}\bigg(K_0(br) - K_0(\overline{b}r) \bigg)\right| \\
C_1(d) &\bydef 4\left(\frac{2ad+1+e^{-2ad}}{a^2} + e^{-2ad}\left(4d + \frac{e^{-2ad}}{a}\right) + \left(\frac{1+e^{-2ad}}{a} + 2d
    \right)\frac{2e^{-1}+1}{a(1-e^{-ad})}\right) \\
     & \qquad + ~   \frac{4(2e^{-1}+1)^2}{a^2(1-e^{-ad})^2} +\frac{2}{a}\left( \frac{1+e^{-2ad}}{a} + 2d + e^{-2ad}(4d+\frac{e^{-2ad}}{a})+ \frac{2e^{-1}+1}{a(1-e^{-ad})}\right)\\
     C_{12}(d) &\bydef  8\left(2d + \frac{1}{2a}\right) \left(2d + \frac{1+e^{-2ad}}{2a} + \left(2d + \frac{3+e^{-2ad}}{2a}\right)\frac{1}{1-e^{-ad}} +  \frac{4e^{-1} + 1 +e^{-2ad}}{2a(1-e^{-ad})^2}\right)\\
      C_2(d) &\bydef \frac{2}{a} \left[\frac{1+e^{-2ad}}{a} + 2d + e^{-2ad}(4d + \frac{e^{-2ad}}{a}) + \frac{(2e^{-1}+e^{-2ad})}{a(1-e^{-ad})} \right].
\end{align} 
Next, let $E_1, E_2, E_{1,2} \in \ell^2$ be defined as 
{\small\begin{align}
    &E_1 \bydef \gamma(\mathbb{1}_{\om}(x) \cosh(2ax_1)),~ E_2 \bydef \gamma(\mathbb{1}_{\om}(x) \cosh(2ax_2)),~E_{1,2} \bydef \gamma(\mathbb{1}_{\om}(x) \cosh(2ax_1)\cosh(2ax_2)).
\end{align}}
Let $\overline{V}^N$ be defined as in \eqref{def : v0}, and decompose $\overline{V}^N = \overline{V}_1^N + \overline{V}_2^N + \overline{V}_3^N + \overline{V}_4^N$, where  we have that $\gamma^\dagger(\overline{V}_1^N),\dots,\gamma^\dagger(\overline{V}_4^N)$ are the parts of $\overline{v}^N$ that are, respectively, even--even, even--odd, odd--even and odd--odd in $(x_1,x_2)$. Finally, define $\mathcal{Z}_{u,2,j} > 0$ for $j = 1,2,3,4$
\begin{align}
    \mathcal{Z}_{u,2,j}^2 &\bydef \biggl(\frac{C_0^2 e^{-2ad} |\om|}{a^2} (\overline{V}_{j}^N,\overline{V}_{j}^N * \pi^{4N}(E_1 + E_2))_2  \\
    &+e^{-4ad}C_0^2|\om|(\overline{V}_{j}^N,\overline{V}^N_{j} * [C_1(d) \pi^{4N} E_1+ C_{12}(d)\pi^{4N} E_{1,2}+  C_{2}(d)\pi^{4N}E_2])_2 \biggr) .
\end{align}
Following this, let $\mathcal{Z}_{u,1}, \mathcal{Z}_{u,2},\mathcal{Z}_u > 0$ be such that
{\small\begin{align}
    \mathcal{Z}_{u,1} \bydef \sqrt{\frac{C_0^2 e^{-2ad} |\om|}{a^2} (\overline{V}^N,\overline{V}^N * \pi^{4N}(E_1 + E_2))_2},~\mathcal{Z}_{u,2} \bydef \sum_{j = 1}^4  \mathcal{Z}_{u,2,j},~\mathcal{Z}_u \bydef \sqrt{\mathcal{Z}_{u,1}^2 + \mathcal{Z}_{u,2}^2}.
\end{align}}
Then, it follows that $ \mathcal{Z}_u$ satisfies the estimate in Lemma \ref{lem : Z1 full}.
\end{lemma}
\begin{proof}
The proof follows using similar steps to Lemma 3.12 of \cite{sh_cadiot}. Essentially, we use the full Fourier estimate to compute $\mathcal{Z}_{u,1}$. For $\mathcal{Z}_{u,2}$, we separate the terms into even-even, even-odd, odd-even, and odd-odd parts so that we can rely on the results from the aforementioned lemma in \cite{sh_cadiot}.
\end{proof}
Now that we have computed the bounds $\mathcal{Y}_0, \mathcal{Z}_2(r)$, and $\mathcal{Z}_1$, we can attempt to verify a zero of $\overline{\mathbb{F}}$. At this point, we need to show that the unfolding parameters, $\tilde{\beta}_j$ for $j = 1,2,3$ are zero when we have a solution to $\overline{\mathbb{F}}$. This will show that we actually obtain a zero of $\mathbb{F}$. This will be the topic of the next section.
\subsection{Vanishing of the Unfolding Parameters}\label{sec : vanishing}
Assuming we have obtained a successful proof via Theorem \ref{th: radii polynomial}, we wish to prove that $\tilde{\beta}_j = 0$ for $j = 1,2,3$. We provide a theorem which provides a condition under which the unfolding parameters are $0$.
\begin{theorem}\label{th : vanishing unfolding}
Let $\overline{u}$ be real-valued and let $\tilde{w} \bydef (\tilde{\beta}_1,\tilde{\beta}_2,\tilde{\beta}_3,\tilde{u})$ be a zero of $\overline{\mathbb{F}}$ proven via Theorem \ref{th: radii polynomial}. That is, $\tilde{w} \in \overline{B_{r_0}(\overline{w})}$. Define the matrix $\mathbb{M}$ as
\begin{align}
    \mathbb{M} \bydef \begin{bmatrix}
        ( \xi_4, \partial_{x_1} \tilde{u})_{L^2(\om)} & ( \xi_5, \partial_{x_1} \tilde{u})_{L^2(\om)} & ( \xi_6, \partial_{x_1} \tilde{u})_{L^2(\om)} \\
        ( \xi_4, \partial_{x_2} \tilde{u})_{L^2(\om)} & ( \xi_5, \partial_{x_2} \tilde{u})_{L^2(\om)} & ( \xi_6, \partial_{x_2} \tilde{u})_{L^2(\om)} \\
        ( \xi_4, \partial_{\theta}\tilde{u})_{L^2(\om)} & ( \xi_5, \partial_{\theta}\tilde{u})_{L^2(\om)} & ( \xi_6, \partial_{\theta}\tilde{u})_{L^2(\om)} \\
    \end{bmatrix}.\label{def : M}
\end{align}
If $\mathbb{M}$ is invertible, then $\tilde{\beta}_1 = \tilde{\beta}_2 = \tilde{\beta}_3 = 0$ and $\tilde{u}$ is a real-valued zero of $\mathbb{F}$.
\end{theorem}
\begin{proof}
Firstly, since $\overline{\mathbb{F}}(\tilde{w}) = 0$, we have
\begin{align}
    \mathbb{F}(\tilde{u}) = -\sum_{j = 1}^3 \tilde{\beta}_j \xi_{j+3}.
\end{align}
Since $\mathrm{supp}(\xi_j) \subset \overline{\om}$ for $j = 4,5,6$, it follows that $\mathrm{supp}(\mathbb{F}(\tilde{u})) \subset \overline{\om}$. Moreover, since $\xi_j \in H^s(\mathbb{R}^2)$ for some $s \in \left(1,\frac{3}{2}\right)$, one can use the bootstrapping argument from Proposition 2.5 of \cite{unbounded_domain_cadiot} up to $\tilde{u} \in H^{4+s}(\mathbb{R}^2) \cap C^4(\mathbb{R}^2)$. Therefore, $\tilde{u}$ satisfies the assumptions of Lemma \ref{lem : invariance identities}.
\par With this in mind, we extend the proof of Theorem 2.6 from \cite{continuous_sym}. We take the inner product of the last component of $\overline{\mathbb{F}}(\tilde{w}) = 0$ with $\partial_{x_1}\tilde{u}$, $\partial_{x_2}\tilde{u}$ and $\partial_\theta \tilde{u}$. We use Lemma \ref{lem : invariance identities} and that $\mathrm{supp}(\xi_j) \subset \overline{\om}$ for $j = 4,5,6$ to get
\begin{align}
    &0 = (\mathbb{F}(\tilde{u}),\partial_{x_1} \tilde{u})_2 + \sum_{j = 1}^{3} \tilde{\beta}_j (\xi_{j+3},\partial_{x_1} \tilde{u})_2 = \sum_{j = 1}^{3} \tilde{\beta}_j (\xi_{j+3},\partial_{x_1} \tilde{u})_{L^2(\om)} = (\mathbb{M}\tilde{\beta})_1 \\
    & 0 = (\mathbb{F}(\tilde{u}),\partial_{x_2} \tilde{u})_2 + \sum_{j = 1}^{3} \tilde{\beta}_j (\xi_{j+3},\partial_{x_2} \tilde{u})_2= \sum_{j = 1}^{3} \tilde{\beta}_j (\xi_{j+3},\partial_{x_2} \tilde{u})_{L^2(\om)} = (\mathbb{M}\tilde{\beta})_2\\
    &0 = (\mathbb{F}(\tilde{u}),\partial_{\theta} \tilde{u})_2 + \sum_{j = 1}^{3} \tilde{\beta}_j (\xi_{j+3},\partial_{\theta} \tilde{u})_2= \sum_{j = 1}^{3} \tilde{\beta}_j (\xi_{j+3},\partial_{\theta} \tilde{u})_{L^2(\om)} = (\mathbb{M}\tilde{\beta})_3,
\end{align}
where $\tilde{\beta} \bydef (\tilde{\beta}_1,\tilde{\beta}_2,\tilde{\beta}_3)$. Since $\mathbb{M}$ is invertible by assumption, we have $\tilde{\beta} = 0$, so the last component of $\overline{\mathbb{F}}(\tilde{w}) = 0$ reduces to $\mathbb{F}(\tilde{u}) = 0$.
\end{proof}
\begin{remark}
Note that one could have chosen exactly $\xi_4 = \partial_{x_1} \overline{u}, \xi_5 = \partial_{x_2} \overline{u}$ and $\xi_6 = \partial_{\theta} \overline{u}$. As these functions are already compactly supported on $\om$, there would not have been a need to enforce $\xi_j \in H^s(\mathbb{R}^2)$ for $s \in \left(1,\frac{3}{2}\right)$ and $j = 4,5,6$. If we would have done this, then there would have been an additional term in $\mathcal{Z}_1$ since these choices would have more than $N$ coefficients. $\partial_{x_j} \overline{u}$ for $j = 1,2$ each have $N_0$ coefficients, so Parseval would have provided a simple bound. This is not the case for $\partial_{\theta} \overline{u}$, which has infinitely many coefficients. Hence, this would have required a theoretical bound to control. While such a bound is computable, we opted for this approach for simplicity. In particular, enforcing $\xi_j \in H^s(\mathbb{R}^2)$ for $s \in \left(1,\frac{3}{2}\right)$ only requires $\xi_j = 0$ on $\partial \om$ and we have $\Xi_j = \pi^N \Xi_j$. Hence, the trace required is much simpler than the one required for $\overline{u}$, so the numerical cost is reasonable.
\end{remark}
Applying Theorem \ref{th : vanishing unfolding} requires one to check the invertibility of $\mathbb{M}$. The process for doing so can be found in Appendix \ref{apen : M invertible}.
\section{(In)stability}\label{sec : instability}
One of the main goals the authors of \cite{continuous_sym} had was to conclude about the (in)stability of the proven solution. Due to the continuous symmetry forcing us to use an augmented system, it was unclear what properties of the spectrum remained. The authors provided these properties allowing for them to obtain the (in)stability. We wish to do the same in our case with problems posed on unbounded domains; however, we claim that no additional theory is needed. In particular, the approach developed by the author of \cite{cadiot2025stabilityanalysislocalizedsolutions} directly controls the spectrum of $D\mathbb{F}(\tilde{u})$ requiring no need to go through the spectrum of the augmented system. As a result, the work by the authors of \cite{continuous_sym} served as a way for us to set up an augmented system which would allow us to verify the existence of a localized pattern with continuous symmetries. We will not require any of their theory to conclude about the (in)stability. We now summarize the steps from \cite{cadiot2025stabilityanalysislocalizedsolutions} to apply them to our case.  
\par While \eqref{eq : swift_hohenberg} was treated in \cite{cadiot2025stabilityanalysislocalizedsolutions}, we wish to expand on the computational details for completeness. First, we recall some properties established in \cite{cadiot2025stabilityanalysislocalizedsolutions}. In our case, we have
\begin{align}
    u_t = -\mathbb{F}(u).
\end{align}
 Let $\sigma(-D\mathbb{F}(\tilde{u}))$ be the spectrum of $-D\mathbb{F}(\tilde{u})$. Then, Lemma 2.2 of \cite{cadiot2025stabilityanalysislocalizedsolutions} provides that $\sigma(-D\mathbb{F}(\tilde{u}))$ is the following disjoint union
\begin{align}
    \sigma(-D\mathbb{F}(\tilde{u})) = \sigma_{ess}(-D\mathbb{F}(\tilde{u})) \cup Eig(-D\mathbb{F}(\tilde{u}))
\end{align}
where $\sigma_{ess}(-D\mathbb{F}(\tilde{u}))$ is the essential spectrum of $-D\mathbb{F}(\tilde{u})$ and $Eig(-D\mathbb{F}(\tilde{u}))$ its eigenvalues. Since $-D\mathbb{F}(\tilde{u})$ is self-adjoint on $L^2$ with domain $\mathcal{H}$, its spectrum is real. Moreover, based on the definition of $-\mathbb{L}$, we readily have
\begin{align}
    \sigma_{ess}(-D\mathbb{F}(\tilde{u})) = \sigma(-\mathbb{L}) = (-\infty,-\mu].
\end{align}
Since the essential spectrum is strictly negative, what remains is to control the eigenvalues.
\subsection{Control of the eigenvalues}
In this section, given $\delta > 0$, we define 
\begin{align}
    \sigma_{\delta} \bydef (\delta-\mu,\infty).
\end{align}
Our goal is to find a Jordan domain, $\mathcal{J}$, such that
\begin{align}
    Eig(-D\mathbb{F}(\tilde{u})) \cap \sigma_{\delta} \subset \mathcal{J}.
\end{align}
We now state the following lemma.
\begin{lemma}
Let $r_0$ be obtained via an application of Theorem \ref{th: radii polynomial}. Also let 
\begin{align}
    \delta \bydef \mu - \delta_0.
\end{align}
for some fixed $\delta_0 \in (0,\mu)$. Then we let
\begin{align}
    \lambda_{\mathrm{max}} \bydef \|\overline{V}\|_{1} + 2|\nu_1|\kappa r_0 + 3|\nu_2| \kappa r_0 (2\|\overline{U}\|_{1} + \kappa r_0) - \mu.
\end{align}
Finally, we define
\begin{align}
    \mathcal{J} \bydef [-\delta_0,\lambda_{\mathrm{max}}].
\end{align}
Then, we have that
\begin{align}
    Eig(-D\mathbb{F}(\tilde{u})) \cap \sigma_{\delta} \subset \mathcal{J}.\label{def : Jordan domain}
\end{align}
\end{lemma}
\begin{proof}
The proof can be found within Lemma 5.2 of \cite{cadiot2025stabilityanalysislocalizedsolutions}.
\end{proof}
Now, in order to obtain precise control on $Eig(-D\mathbb{F}(\tilde{u})) \cap \sigma_{\delta}$, we use the spectrum of $-DF(\overline{U})$, as presented in \cite{cadiot2025stabilityanalysislocalizedsolutions}. We summarize how we do this and recall the notations in the next section.
\subsection{Using the spectrum of \texorpdfstring{$-DF(\overline{U})$}{DFU}}
In this section, we summarize how we use the spectrum of $-DF(\overline{U})$ to control the spectrum of $-D\mathbb{F}(\tilde{u})$. First, we compute a pseudo-diagonalization of $-DF(\overline{U})$. That is $P$ and $P^{-1}$ such that
\begin{align}
    \mathcal{D} = -P^{-1} DF(\overline{U}) P
\end{align}
is close to being diagonal. In fact, we make the following choice for the construction of $P$
\begin{align}
    P = P^N + \pi_N
\end{align}
where $P^N = \pi^N P^N  \pi^N$ is essentially a finite square matrix indexed by $\{n \in \mathbb{Z}^2 : |n| \leq N\}$. Then, assuming that $P^N : \pi^N\ell^2 \to  \pi^N\ell^2$ is invertible, we denote $(P^N)^{-1 } : \pi^N\ell^2 \to  \pi^N\ell^2$ its inverse and get that $P^{-1}$ is given as follows 
\begin{align}
    P^{-1}= (P^N)^{-1} + \pi_N.
\end{align}
Then, using similar notations as in \citep{cadiot2025stabilityanalysislocalizedsolutions}, we define $S$ as the diagonal matrix having the same diagonal as $\mathcal{D}$, that is 
\begin{align*}
    (SU)_n = \lambda_n U_n, \text{ where } \lambda_n \bydef \mathcal{D}_{n,n} \text{ for all } n \in \mathbb{Z}^2.
\end{align*}
Moreover, we define $R$ as 
\begin{align*}
    R \bydef \mathcal{D} - S.
\end{align*}
Using such a pseudo-diagonalization, \citep{cadiot2025stabilityanalysislocalizedsolutions} provides a Gershgorin-type of approach for enclosing the eigenvalues away from the essential spectrum. More specifically, we recall the following result which will allow us to construct disks around $(\lambda_n)_{n \in \mathbb{Z}^2}$ containing the eigenvalues of $-D\mathbb{F}(\tilde{u})$. In particular, we will be able to count the eigenvalues, taking into account multiplicity. We now state the central result of \cite{cadiot2025stabilityanalysislocalizedsolutions}.
\begin{lemma}\label{lem : link of spectrum unbounded to U0}
  Let $\mathcal{J}$ be defined as in \eqref{def : Jordan domain}. Furthermore, let $t \in \mathbb{C}$ be such that $S+tI_d$ is invertible. Moreover, let $r_0$ and $\tilde{u}$ be obtained through an application of Theorem \ref{th: radii polynomial}.
  Now, let us introduce various constants satisfying the following 
  {\small\begin{align*}
     \mathcal{Q}_{u,1} &\geq   \sup_{\upsilon \in \mathcal{J}} \left\|\mathbb{1}_{\mathbb{R}^2 \setminus \om} \left(\mathbb{L} + \upsilon I_d\right)^{-1} \overline{\mathbb{v}}^N\right\|_{\mathcal{B}(L^2)}\\
\mathcal{Q}_{u,2} & \geq  \sup_{\upsilon \in \mathcal{J}} \| \cha \left(\Gamma^\dagger\left((L+\upsilon I_d )^{-1}\right) - (\mathbb{L}+\upsilon I_d)^{-1}\right)\overline{\mathbb{v}}^N \|_{\mathcal{B}(L^2)}\\
\mathcal{Q}_{u,3} & \geq  \sup_{\upsilon \in \mathcal{J}}  \|\pi^N (S+ tI_d)^{-1}P^{-1}(L+\upsilon I_d)\|_{\mathcal{B}(\ell^2)} \| \cha \left(\Gamma^\dagger\left((L+\upsilon I_d )^{-1}\right) - (\mathbb{L}+\upsilon I_d)^{-1}\right)\overline{\mathbb{v}}^N \|_{\mathcal{B}(L^2)}\\
     \mathcal{C}_1   &\geq \sup_{\upsilon \in \mathcal{J}} \frac{1}{r_0}  \left\| \left(\mathbb{L} +\upsilon I_d\right)^{-1} \left(\overline{\mathbb{v}}^N-D\mathbb{G}(\tilde{u})\right)\right\|_{\mathcal{B}(L^2)}\\
     \mathcal{C}_2   &\geq  \sup_{\upsilon \in \mathcal{J}} \frac{1}{r_0}  \|\pi^N (S+ tI_d)^{-1}P^{-1}(L+\upsilon I_d)\|_{\mathcal{B}(\ell^2)} \left\| \cha \left(\mathbb{L} +\upsilon I_d\right)^{-1} \left(\overline{\mathbb{v}}^N-D\mathbb{G}(\tilde{u})\right)\right\|_{\mathcal{B}(L^2)}\\
     Q_{1,1} &\geq \sup_{\upsilon \in \mathcal{J}}  \|\pi_N (L +\upsilon I_d)^{-1}R \pi^N\|_{\mathcal{B}(\ell^2)}, ~~~~ Q_{1,2} \geq  \sup_{\upsilon \in \mathcal{J}} \|\pi_N (L +\upsilon I_d)^{-1}R\pi_N\|_{\mathcal{B}(\ell^2)}\\
       Q_{1,3} &\geq\| \pi^N(S+ tI_d)^{-1}R\pi^N\|_{\mathcal{B}(\ell^2)}, ~~~~ Q_{1,4} \geq \| \pi^N(S+ tI_d)^{-1}R\pi_N\|_{\mathcal{B}(\ell^2)}.
  \end{align*}}
  If 
  \begin{equation}\label{eq : condition C1 r0}
      \mathcal{C}_1r_0 <1,
  \end{equation}
 we define $\rho_1$ as 
$\rho_1 \bydef\frac{\mathcal{Q}_{u,1}+\mathcal{C}_1r_0}{1-\mathcal{C}_1r_0}.$
If in addition
\begin{equation}\label{eq : condition for kappa1 and C1 r0}
    1-Q_{1,2}-\mathcal{Q}_{u,2} - (1+\rho_1^2)^\frac{1}{2}\mathcal{C}_1r_0 > 0,
\end{equation}
 then we define
{\small\begin{equation}\label{eq : value for epsilon infinity n}
\begin{aligned}
\rho_2 &\bydef \frac{Q_{1,1} + (\mathcal{Q}_{u,2} + (1+\rho_1^2)^\frac{1}{2}\mathcal{C}_1r_0)\|P^N\|_{\mathcal{B}(\ell^2)}}{1-Q_{1,2}-\mathcal{Q}_{u,2} - (1+\rho_1^2)^\frac{1}{2}\mathcal{C}_1r_0}\\
      \epsilon_n^{(\infty)} &\bydef |\lambda_n + t|\left(Q_{1,3} + Q_{1,4} \rho_2 + \left(\mathcal{Q}_{u,3} + \mathcal{C}_2r_0(1+\rho_1^2)^\frac{1}{2} \right)\left(\|P^N\|_{\mathcal{B}(\ell^2)} +   \rho_2 \right)   \right)\\
      \epsilon_n^{(p)} &\bydef |\lambda_n + t|\left(Q_{1,3} + Q_{1,4} \frac{Q_{1,1} + 2\mathcal{Q}_{u,2}\|P^N\|_{\mathcal{B}(\ell^2)}}{1-Q_{1,2}-2\mathcal{Q}_{u,2}} +  2\mathcal{Q}_{u,3}\left(\|P^N\|_{\mathcal{B}(\ell^2)} +   \frac{Q_{1,1} + 2\mathcal{Q}_{u,2}\|P^N\|_{\mathcal{B}(\ell^2)}}{1-Q_{1,2}-2\mathcal{Q}_{u,2}} \right) \right) \\
      \epsilon_n &\bydef \max\left\{\epsilon_n^{(\infty)}, \epsilon_n^{(p)}\right\}
\end{aligned}
\end{equation}}
for all $n \in \mathbb{Z}^2$.

 Let  $k \in \mathbb{N}$ and $I \subset \mathbb{Z}^2$ such that $|I| = k$. If  $\left(\cup_{n \in I} \overline{B_{\epsilon_n}(\lambda_n)}\right) \bigcap\left( \cup_{n \in \mathbb{Z}^2 \setminus I} \overline{B_{\epsilon_n}(\lambda_n)}\right) = \varnothing$ and $\cup_{n \in I} \overline{B_{\epsilon_n}(\lambda_n)} \subset \mathcal{J}$, then there are exactly $k$ eigenvalues of $-D\mathbb{F}(\tilde{u})$ in $\cup_{n \in I} \overline{B_{\epsilon_n}(\lambda_n)} \subset  \mathcal{J}$ counted with multiplicity.
 \end{lemma}
\begin{proof}
The proof can be found in \cite{cadiot2025stabilityanalysislocalizedsolutions}. 
\end{proof}
By Lemma 5.1 of \cite{cadiot2025stabilityanalysislocalizedsolutions}, $\partial_{x_1}\tilde u$, $\partial_{x_2}\tilde u$ and $\partial_\theta \tilde u$ lie in $\mathrm{Null}( D\mathbb{F}(\tilde u))$, since $\tilde u \in H^\infty(\mathbb{R}^2)$ by Proposition 2.5 of \cite{unbounded_domain_cadiot}. Hence, whenever Lemma~\ref{lem : link of spectrum unbounded to U0} encloses exactly three eigenvalues in a neighborhood of $0$, these eigenvalues are equal to $0$.
Our goal is now to compute the bounds required of Lemma \ref{lem : link of spectrum unbounded to U0}. This is the goal of the next section.
\subsection{Computing the bounds for control of the spectrum}
In this section, we aim to compute the bounds for Lemma \ref{lem : link of spectrum unbounded to U0}. First, we provide the following preliminary lemma.
\begin{lemma}\label{lem : K1 K2}
Let $t \in \mathbb{C}$ be such that $S + t I_d$ is invertible. Moreover, let $\upsilon \in \mathcal{J}$. Then,
\begin{align}
    \|\pi^N (S + tI_d)^{-1} P^{-1} (L +\upsilon I_d)\|_{\mathcal{B}(\ell^2)} &\leq \mathcal{K}_1 \|\pi^N (S + t I_d)^{-1} (P^N)^{-1} (L+\lambda_{\max} I_d) \pi^N\|_{\mathcal{B}(\ell^2)},
\end{align}
where
\begin{align}
    \mathcal{K}_1 \bydef 1 + \frac{\|I_d - (P^N)^{-1}P^N\|_{\mathcal{B}(\ell^2)}\|(P^N)^{-1}\|_{\mathcal{B}(\ell^2)}}{1 -  \|I_d - (P^N)^{-1}P^N\|_{\mathcal{B}(\ell^2)}}.\label{def : K1}
\end{align}
Additionally, we have
\begin{align}
        \sup_{\upsilon \in \mathcal{J}} \|\pi_N (L +\upsilon I_d)^{-1}\|_{\mathcal{B}(\ell^2)} \leq \sup_{\upsilon \in \mathcal{J}}\max_{n \in \mathbb{Z}^2 \setminus I^N} \frac{1}{|l(\tilde{n}) +\upsilon|} \bydef \mathcal{K}_2.\label{def : K2}
\end{align}
\end{lemma}
\begin{proof}
To obtain \eqref{def : K1}, we use the proof of Lemma C.1 from \cite{blanco_cadiot_fassler_saddle}. The replacement of $L+\upsilon I_d$ by $L + \lambda_{\max}I_d$ uses that, for $\upsilon \in \mathcal{J} = [-\delta_0,\lambda_{\max}]$ and all $n$, $0 < l(\tilde{n}) - \delta_0 \leq l(\tilde{n}) + \upsilon \leq l(\tilde{n}) + \lambda_{\max}$, so that $(L + \upsilon I_d)\pi^N = (L + \lambda_{\max}I_d)\pi^N D_\upsilon$ with $D_\upsilon$ diagonal and $\|D_\upsilon\|_{\mathcal{B}(\ell^2)} \leq 1$. For \eqref{def : K2}, the proof follows from using the Fourier transform of $L +\upsilon I_d$.
\end{proof}
With these lemmas available, let us proceed with the bounds. We first estimate the $Q_{1,k}$ bounds for $k = 1,2,3,4$. These bounds are fully estimated thanks to computations involving Fourier coefficients operators. We state the following lemma.
\begin{lemma}
Let $\mathcal{K}_1, \mathcal{K}_2$ be defined as in Lemma \ref{lem : K1 K2}. Let $Q_{1,k}$ for $k = 1,2,3,4$ be bounds defined as in Lemma \ref{lem : link of spectrum unbounded to U0}. Then, letting
\begin{align}
    &Q_{1,1} \bydef \mathcal{K}_2 \sqrt{\|(P^N)^* \overline{\mathbb{V}}^N \pi_N \overline{\mathbb{V}}^N P^N\|_{\mathcal{B}(\ell^2)}} \\
    &Q_{1,2} \bydef \mathcal{K}_2 \|\overline{V}^N\|_{1} \\
    &Q_{1,3} \bydef \mathcal{K}_1 \|\pi^N (S + t I_d)^{-1} R \pi^N\|_{\mathcal{B}(\ell^2)} \\
    &Q_{1,4} \bydef \mathcal{K}_1 \sqrt{\|\pi^N(S + tI_d)^{-1} (P^N)^{-1} \overline{\mathbb{V}}^N \pi_N\overline{\mathbb{V}}^N (P^N)^{-*} (S + t I_d)^{-*} \pi^N  \|_{\mathcal{B}(\ell^2)}}.
\end{align}
Then,  $Q_{1,k}$ satisfy their bounds from Lemma \ref{lem : link of spectrum unbounded to U0}.
\end{lemma}
\begin{proof}
The proof follows through using similar steps to those of Lemma C.3 from \cite{blanco_cadiot_fassler_saddle}.
\end{proof}
Next, we state the lemma for the bounds $\mathcal{Q}_{u,k}$ for $k = 1,2,3$. 
\begin{lemma}
Let $a_{\upsilon},\tilde{a}, \tilde{C}_0, \tilde{C}_1(d),\tilde{C}_{12}(d),$ and $\tilde{C}_2(d) > 0$ and $b_\upsilon \in \mathbb{C}$ be constants defined as follows
\begin{align}
    &a_{\upsilon} \bydef \frac{\sqrt{-1 + \sqrt{1 + \mu + \upsilon}}}{2}, ~ b_{\upsilon} \bydef \sqrt{2} a_{\upsilon} - i \frac{\sqrt{\mu + \upsilon}}{2\sqrt{2} a_{\upsilon}},~\tilde{a} \bydef
 \inf_{\upsilon \in \mathcal{J}}a_{\upsilon} \\
    &\tilde{C}_0 \bydef \sup_{\upsilon \in \mathcal{J}} \sup_{r \in [0,\infty)} e^{\sqrt{2}\tilde{a}r}\left|\frac{1}{2i\sqrt{\mu + \upsilon}}(K_0(b_{\upsilon}r) - K_0(b_{\upsilon}^* r))\right| \\
    \tilde{C}_1(d) &\bydef 4\left(\frac{2\tilde{a}d+1+e^{-2\tilde{a}d}}{\tilde{a}^2} + e^{-2\tilde{a}d}\left(4d + \frac{e^{-2\tilde{a}d}}{\tilde{a}}\right) + \left(\frac{1+e^{-2\tilde{a}d}}{\tilde{a}} + 2d
    \right)\frac{2e^{-1}+1}{\tilde{a}(1-e^{-\tilde{a}d})}\right) \\
     & \qquad + ~   \frac{4(2e^{-1}+1)^2}{\tilde{a}^2(1-e^{-\tilde{a}d})^2} +\frac{2}{\tilde{a}}\left( \frac{1+e^{-2\tilde{a}d}}{\tilde{a}} + 2d + e^{-2\tilde{a}d}(4d+\frac{e^{-2\tilde{a}d}}{\tilde{a}})+ \frac{2e^{-1}+1}{\tilde{a}(1-e^{-\tilde{a}d})}\right)\\
     \tilde{C}_{12}(d) &\bydef  8\left(2d + \frac{1}{2\tilde{a}}\right) \left(2d + \frac{1+e^{-2\tilde{a}d}}{2\tilde{a}} + \left(2d + \frac{3+e^{-2\tilde{a}d}}{2\tilde{a}}\right)\frac{1}{1-e^{-\tilde{a}d}} +  \frac{4e^{-1} + 1 +e^{-2\tilde{a}d}}{2\tilde{a}(1-e^{-\tilde{a}d})^2}\right)\\
      \tilde{C}_2(d) &\bydef \frac{2}{\tilde{a}} \left[\frac{1+e^{-2\tilde{a}d}}{\tilde{a}} + 2d + e^{-2\tilde{a}d}(4d + \frac{e^{-2\tilde{a}d}}{\tilde{a}}) + \frac{(2e^{-1}+e^{-2\tilde{a}d})}{\tilde{a}(1-e^{-\tilde{a}d})} \right].
\end{align}
Next, let $\tilde{E}_1, \tilde{E}_2,$ and $\tilde{E}_{1,2} \in \ell^2$ be defined as 
{\small\begin{align}
    &\tilde{E}_1 \bydef \gamma(\mathbb{1}_{\om}(x) \cosh(2\tilde{a}x_1)),~ \tilde{E}_2 \bydef \gamma(\mathbb{1}_{\om}(x) \cosh(2\tilde{a}x_2)),~\tilde{E}_{1,2} \bydef \gamma(\mathbb{1}_{\om}(x) \cosh(2\tilde{a}x_1)\cosh(2\tilde{a}x_2)).
\end{align}}
Also let $\overline{V}_j^N$ for $j = 1,\dots,4$ be defined as in Lemma \ref{lem : Zu}. Then, let $(\mathcal{Q}_{u,2,k})$ for $k = 1,2,3,4$ be defined as 
\begin{align}
        \mathcal{Q}_{u,2,k}^2 &\bydef \biggl(\frac{\tilde{C}_0^2 e^{-2\tilde{a}d} |\om|}{\tilde{a}^2} (\overline{V}_{k}^N,\overline{V}_{k}^N * \pi^{4N}(\tilde{E}_1 + \tilde{E}_2))_2  \\
    &+e^{-4\tilde{a}d}\tilde{C}_0^2|\om|(\overline{V}_{k}^N,\overline{V}_{k}^N * [\tilde{C}_1(d) \pi^{4N} \tilde{E}_1+ \tilde{C}_{12}(d)\pi^{4N} \tilde{E}_{1,2}+  \tilde{C}_{2}(d)\pi^{4N}\tilde{E}_2])_2 \biggr).
\end{align}
Following this, let $\mathcal{Q}_{u,1}, \mathcal{Q}_{u,2}, \mathcal{Q}_{u,3}$ be defined as 
{\small\begin{align}
        \mathcal{Q}_{u,1} \bydef \sqrt{\frac{\tilde{C}_0^2 e^{-2\tilde{a}d} |\om|}{\tilde{a}^2} (\overline{V}^N,\overline{V}^N * \pi^{4N}(\tilde{E}_1 + \tilde{E}_2))_2},~\mathcal{Q}_{u,2} \bydef \sum_{k = 1}^4  \mathcal{Q}_{u,2,k},~ \mathcal{Q}_{u,3} \bydef \mathcal{K}_1 \mathcal{Q}_{u,2}.
\end{align}}
Then, $\mathcal{Q}_{u,k}$ for $k = 1,2,3$ satisfy their respective bounds from Lemma \ref{lem : link of spectrum unbounded to U0}.
\end{lemma}
\begin{proof}
The proof follows from similar steps to those used in Lemma C.4 of \cite{blanco_cadiot_fassler_saddle}.
\end{proof}
Finally, we compute the $\mathcal{C}_k$ bounds for $k = 1,2$.
\begin{lemma}\label{lem : scriptC12 comp}
Let $V = 2\nu_1 e_0 + 6\nu_2 \overline{U}$ where
$e_0 \bydef \begin{cases}
        1 & n = (0,0) \\
        0 & \mathrm{else}
    \end{cases}.$
Let $\mathcal{C}_1,\mathcal{C}_2$ be defined as 
\begin{align}
    &\mathcal{C}_1 \bydef \frac{\kappa}{\mu-\delta_0} (\max\{2|\nu_1|, \|V\|_{1}\} + 3|\nu_2| \kappa r_0) + \frac{1}{(\mu - \delta_0)r_0} \|\overline{V}^N - \overline{V}\|_{1},~~\mathcal{C}_2 \bydef \mathcal{K}_1\mathcal{C}_1
\end{align}
Then, it follows that $\mathcal{C}_1$ and  $\mathcal{C}_2$ satisfy their respective definition in Lemma \ref{lem : link of spectrum unbounded to U0}. 
\end{lemma}
\begin{proof}
Firstly, observe that
{\small\begin{align}
    \sup_{\upsilon \in \mathcal{J}}\|(\mathbb{L} +\upsilon I_d)^{-1} (\overline{\mathbb{v}}^N - D\mathbb{G}(\tilde{u}))\|_{\mathcal{B}(L^2)} &\leq \frac{1}{\mu - \delta_0} \|\overline{V}^N - \overline{V}\|_{1} + \sup_{\upsilon \in \mathcal{J}}\|(\mathbb{L} +\upsilon I_d)^{-1} (D\mathbb{G}(\overline{u}) - D\mathbb{G}(\tilde{u}))\|_{\mathcal{B}(L^2)},
\end{align}}
using a similar trick to what was done in Lemma \ref{lem : Z1 full}.
Next, since $\tilde{u} \in B_{r_0}(\overline{u})$, we know there exists an $h \in B_{r_0}(0)$ such that $\tilde{u} = \overline{u} + h$. We now proceed from the definition.
{\footnotesize\begin{align}
    \sup_{\upsilon \in \mathcal{J}}\|(\mathbb{L} +\upsilon I_d)^{-1} (D\mathbb{G}(\overline{u}) - D\mathbb{G}(\tilde{u}))\|_{\mathcal{B}(L^2)} &\leq \sup_{\upsilon \in \mathcal{J}}\|(\mathbb{L} +\upsilon I_d)^{-1}\|_{\mathcal{B}(L^2)} \|D\mathbb{G}(\overline{u}) - D\mathbb{G}(\tilde{u})\|_{\mathcal{B}(L^2)} \\
    &\leq \sup_{\upsilon \in \mathcal{J}}\sup_{\zeta \in \mathbb{R}^2} \frac{1}{|l(\zeta) + \upsilon|} \|2\nu_1 \overline{\mathbb{u}} + 3\nu_2 \overline{\mathbb{u}}^2 - 2\nu_1( \overline{\mathbb{u}} + \mathbb{h}) - 3\nu_2 (\overline{\mathbb{u}} + \mathbb{h})^2\|_{\mathcal{B}(L^2)} \\
    &\leq \frac{1}{\mu - \delta_0} \|(2\nu_1 + 6\nu_2 \overline{\mathbb{u}}) \mathbb{h} + 3\nu_2 \mathbb{h}^2\|_{\mathcal{B}(L^2)}\\
    &= \frac{1}{\mu - \delta_0} \|\mathbb{v} \mathbb{h} + 3\nu_2 \mathbb{h}^2\|_{\mathcal{B}(L^2)},
\end{align}}
where $\mathbb{v}$ is the multiplication operator associated to $v \bydef 2\nu_1 + 6\nu_2\overline{u}$. Note that $v = 2\nu_1$ outside $\om$ and $v = \gamma^\dagger(V)$ on $\om$.
Now, letting $p \in L^2, \|p\|_{2} = 1$, we get
\begin{align}
    \|\mathbb{v} \mathbb{h} + 3\nu_2 \mathbb{h}^2\|_{\mathcal{B}(L^2)} &= \sup_{\|p\|_2 = 1} \|vhp + 3\nu_2 h^2p\|_{2} \\
    &\leq \sup_{\|p\|_2 = 1} \left(\|vhp\|_{2} + 3|\nu_2| \|h^2 p\|_{2}\right) \\
    &\leq \|v\|_\infty \kappa \|h\|_{\mathcal{H}} + 3|\nu_2| \kappa^2 \|h\|_{\mathcal{H}}^2 \\
    &\leq \kappa\left(\max\{2|\nu_1|,\|V\|_{1}\} + 3|\nu_2|\kappa r_0\right) r_0,
\end{align}
where we used $\|v\|_{\infty} \leq \max\{2|\nu_1|, \|V\|_1\}$ (since $v = 2\nu_1$ outside $\om$). This gives us $\mathcal{C}_1$.For $\mathcal{C}_2$, we use Lemma \ref{lem : K1 K2} and multiply by $\mathcal{K}_1$ to get the result.
\end{proof}
\section{Results}\label{sec : results}
In this section, we present our results. We present nine computer-assisted proofs of localized solutions in 2D Swift Hohenberg with no symmetries enforced. We separate our proofs into two sections based on their (in)stability, which we conclude about using the theory developed in Section \ref{sec : instability}.
\subsection{Unstable Patterns}
In this section, we present rigorous CAPs of seven unstable localized patterns with continuous symmetry in \eqref{eq : swift_hohenberg}. Moreover, we conclude how many unstable directions are present for each solution.
 \begin{figure}[t]
    \centering
    \begin{subfigure}[b]{0.24\textwidth}
        \centering
        \epsfig{figure=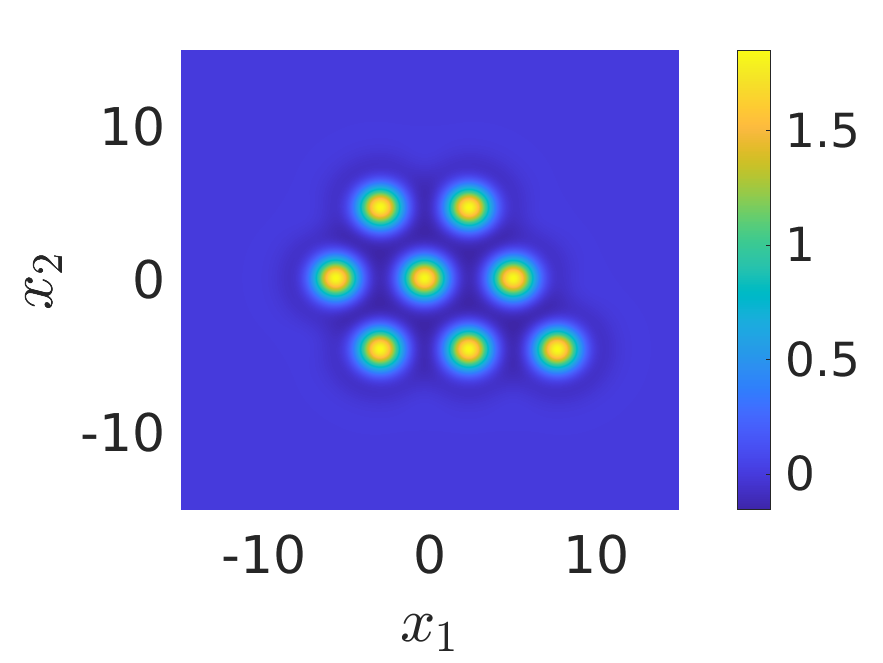, width=\textwidth}
        \caption{Approximate solution used in Theorem \ref{th : proof1} on $(-15,15)^2$.}\label{fig : 8unstab pattern}
    \end{subfigure}
    \hfill
    \begin{subfigure}[b]{0.24\textwidth}
    \centering
        \epsfig{figure=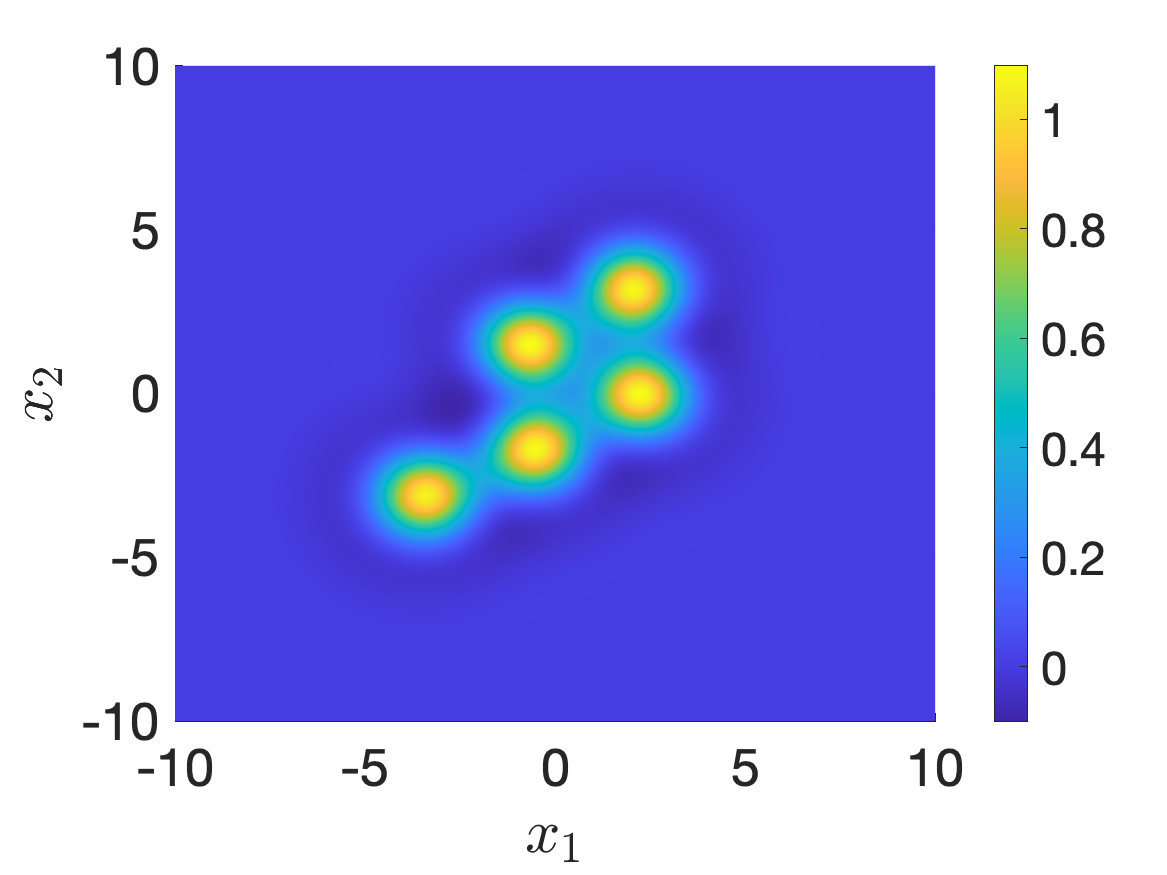, width=\textwidth}
        \caption{Approximate solution used in Theorem \ref{th : proof3} on $(-10,10)^2$.}\label{fig : 11unstab pattern}
    \end{subfigure}
    \hfill
    \begin{subfigure}[b]{0.24\textwidth}
    \centering
        \epsfig{figure=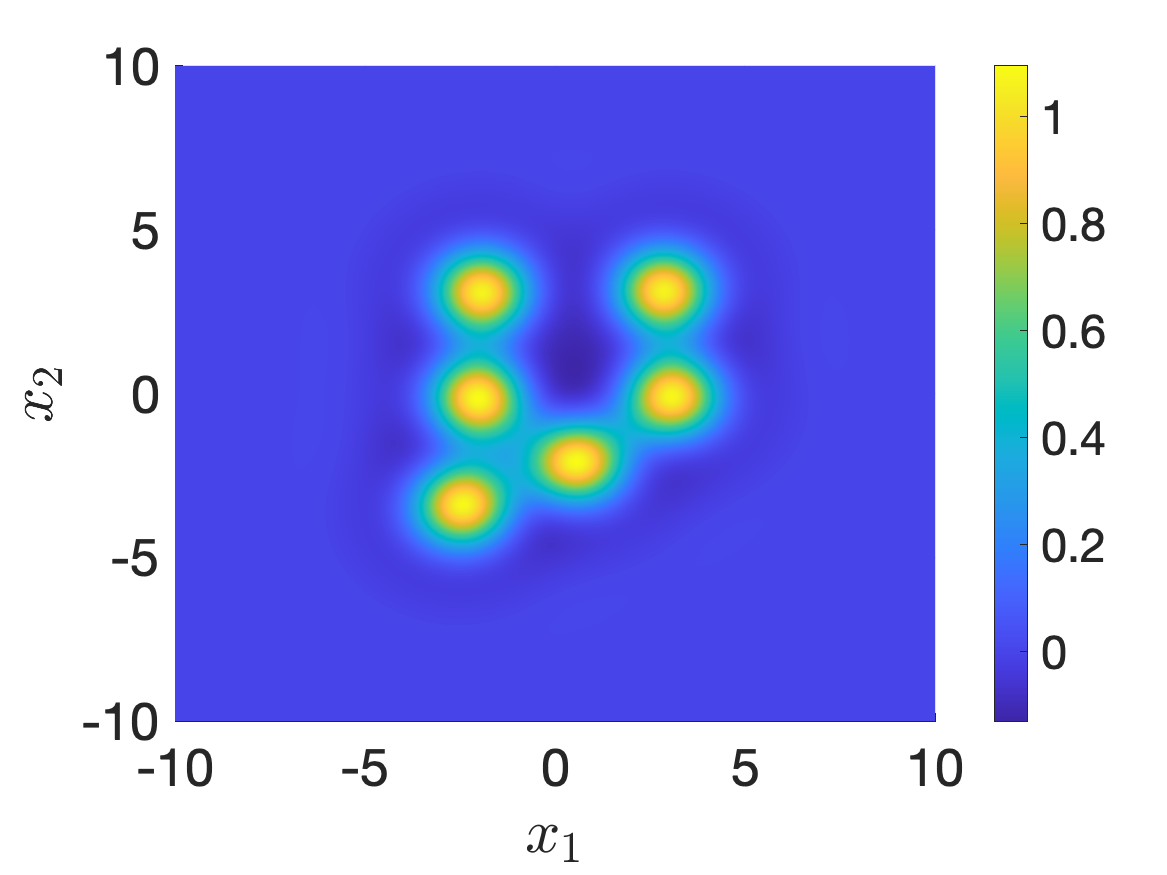, width=\textwidth}
        \caption{Approximate solution used in Theorem \ref{th : proof4} on $(-10,10)^2$.}\label{fig : 13aunstab pattern}
    \end{subfigure}
    \\
    \begin{subfigure}[b]{0.24\textwidth}
    \centering
        \epsfig{figure=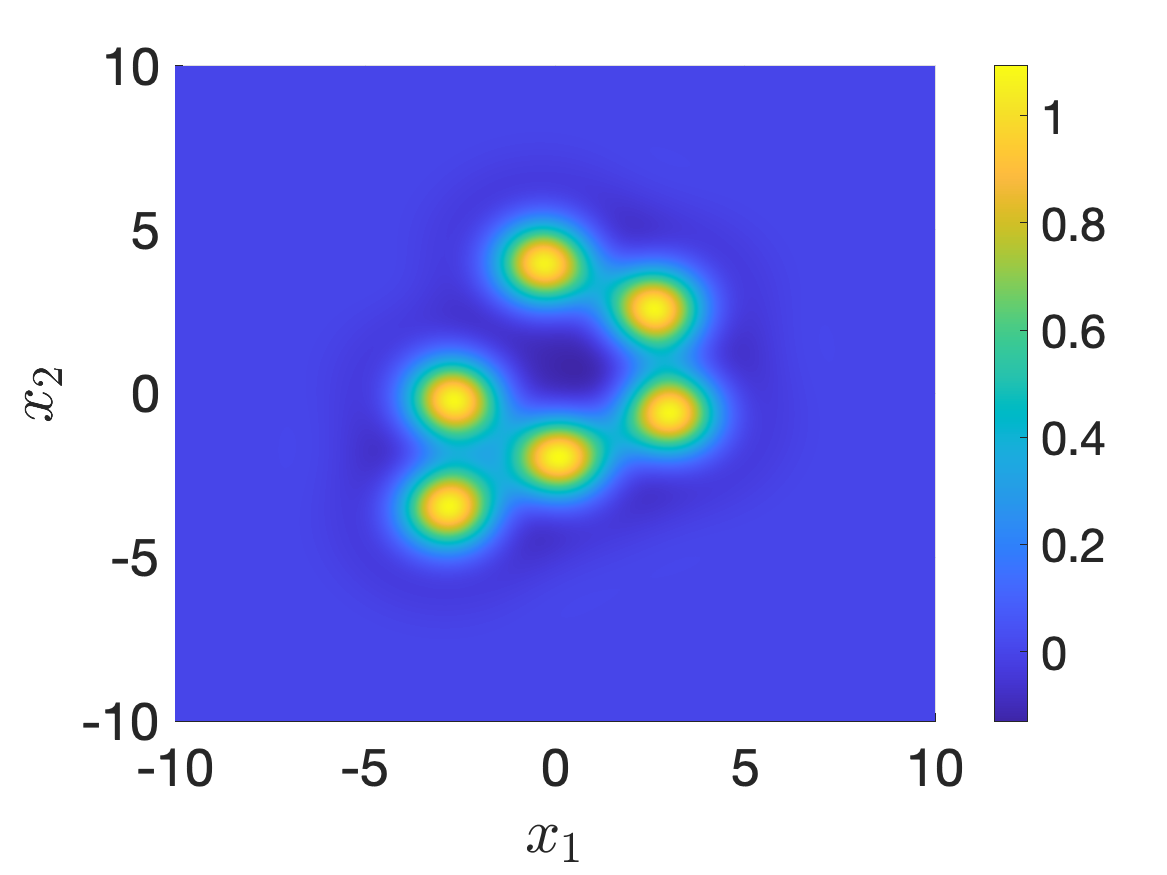, width=\textwidth}
        \caption{Approximate solution used in Theorem \ref{th : proof5} on $(-10,10)^2$.}\label{fig : 13bunstab pattern}
    \end{subfigure}
    \hfill
    \begin{subfigure}[b]{0.24\textwidth}
    \centering
        \epsfig{figure=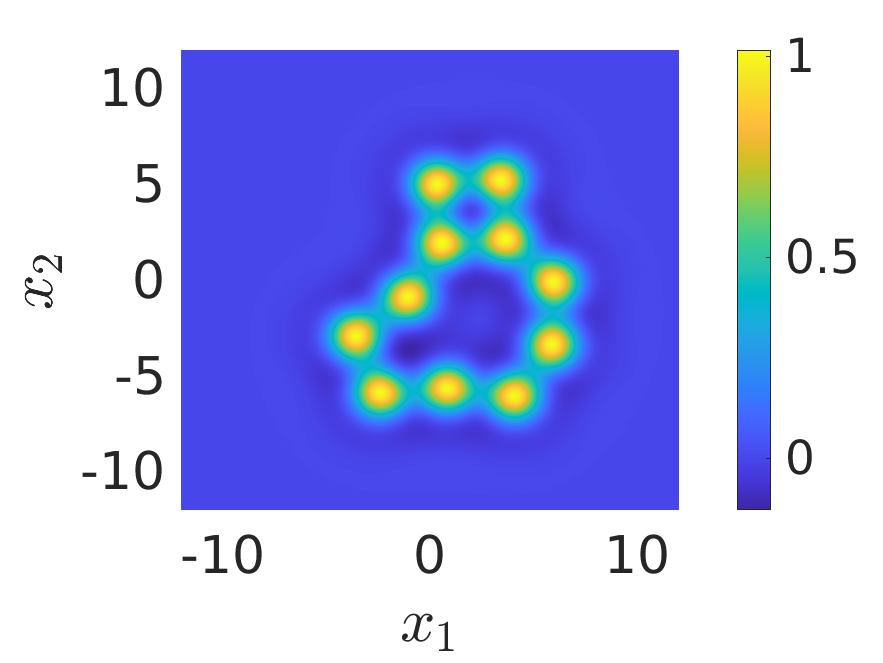, width=\textwidth}
        \caption{Approximate solution used in Theorem \ref{th : proof6} plotted on $(-12,12)^2$.}\label{fig : 25unstab pattern}
    \end{subfigure}
    \hfill
    \begin{subfigure}[b]{0.24\textwidth}
    \centering
        \epsfig{figure=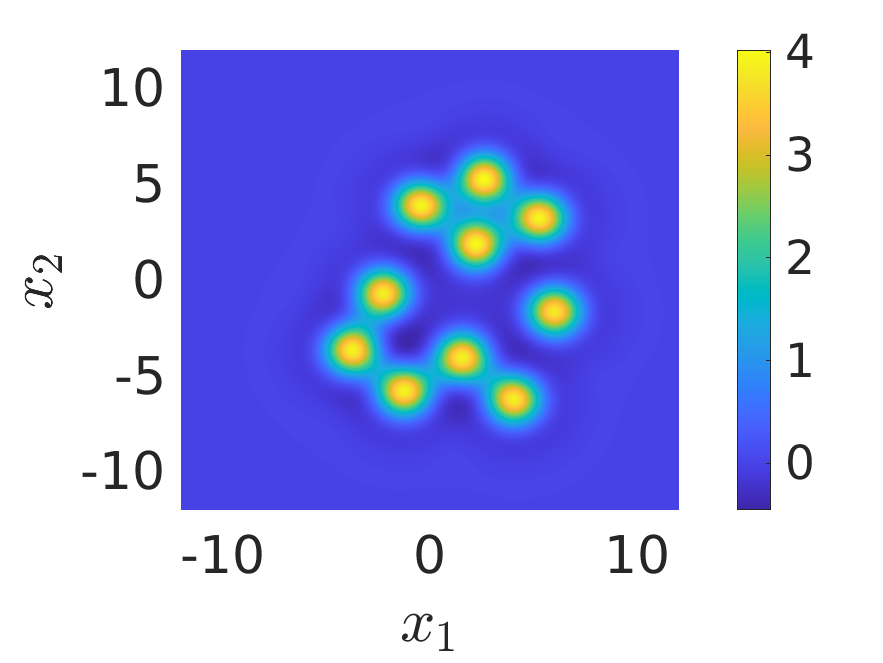, width=\textwidth}
        \caption{Approximate solution used in Theorem \ref{th : proof7} plotted on $(-12,12)^2$.}\label{fig : 19unstab pattern}
    \end{subfigure}
    \hfill
    \begin{subfigure}[b]{0.24\textwidth}
    \centering
        \epsfig{figure=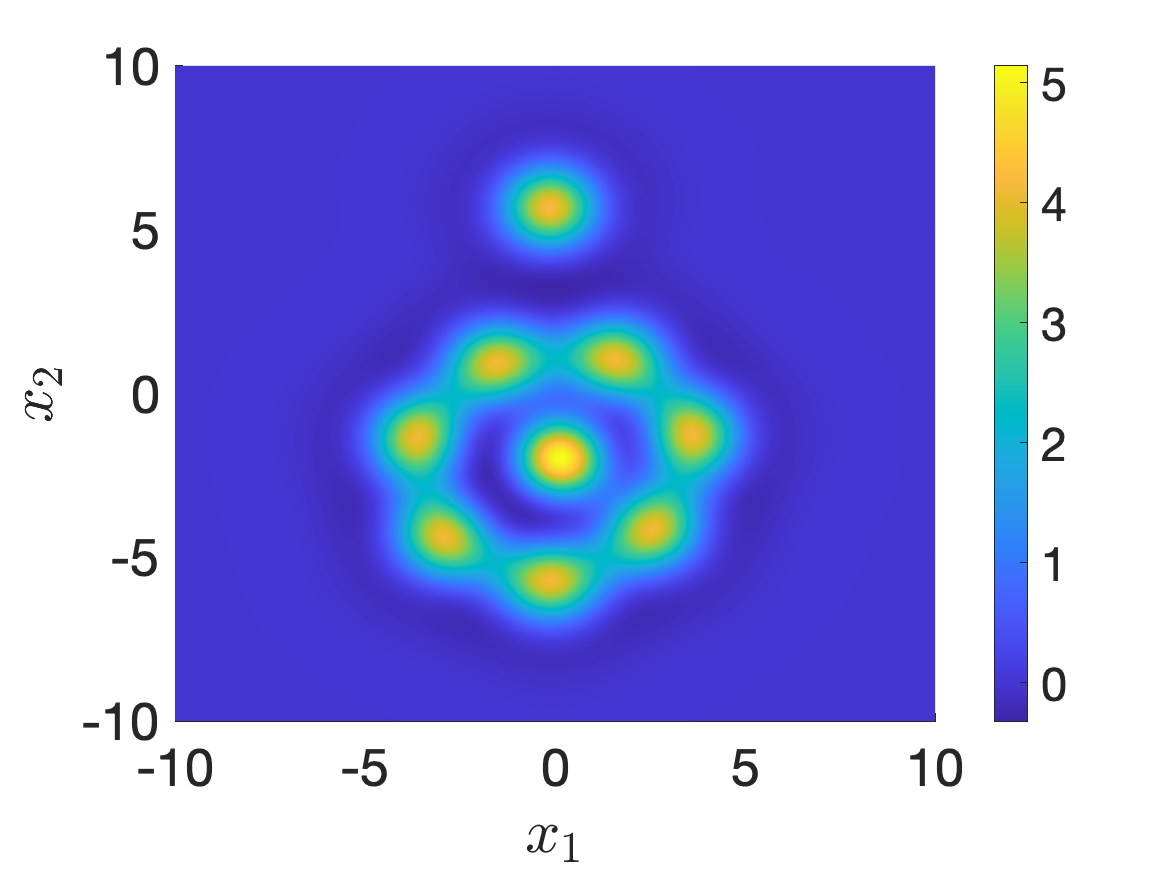, width=\textwidth}
        \caption{Approximate solution used in Theorem \ref{th : proof8} on $(-10,10)^2$.}\label{fig : 19satellite unstab pattern}
    \end{subfigure}
    \caption{Approximations of $\overline{U}$ used in the indicated proof.}\label{fig : unstable patterns}
\end{figure}
\begin{theorem}\label{th : proof1}
Choose $\mu = 10.9637, \nu_1 = -11.33, \nu_2 = 1$ and let $r_0 \bydef 2 \times 10^{-5}$. Then, there exists a unique $\tilde{u} \in \mathcal{H}$ such that $\|\tilde{u} - \overline{u}\|_{\mathcal{H}} \leq r_0$ and $\mathbb{F}(\tilde{u}) = 0$. That is, $\tilde{u}$ is a localized stationary solution of \eqref{eq : swift_hohenberg}. Moreover, the solution is unstable with eight unstable directions.
\end{theorem}
\begin{proof}
Choose $N_0 = 77, N = 42, d = 25$. Then, we perform the full construction described in Section \ref{sec : numerical construction} to build $\overline{u} = \gamma^\dagger(\overline{U})$. We then define $\overline{w} \bydef (0,0,0,\overline{u})$ and build $\overline{B}^N$. Then, using \cite{julia_continuous_sym_localized}, we choose $r_0 \bydef 2 \times 10^{-5}$ and define
\begin{align}
    \mathcal{Y}_0 \bydef 3.13 \times 10^{-6} \text{,}~\mathcal{Z}_{2}(r_0) \bydef 2108.1   \text{,}~\mathcal{Z}_1 \bydef 0.29361,
    \end{align}
and prove that these values satisfy Theorem \ref{th: radii polynomial}. Furthermore, we verify Theorem \ref{th : vanishing unfolding} to ensure that the unfolding parameters vanish.
\par Following this, we choose $t = -15$ and we compute the bounds $\mathcal{C}_j$ for $j = 1,2$,  $\mathcal{Q}_{u,j}$ for $j = 1,2,3$, and $Q_{1,j}$ for $j = 1,2,3,4$. We then verify the conditions of Lemma \ref{lem : link of spectrum unbounded to U0} to conclude that the solution is unstable. We prove that there are three $0$ eigenvalues and eight positive eigenvalues. Its approximation is shown in Figure \ref{fig : 8unstab pattern}.
\end{proof}
 \begin{theorem}\label{th : proof3}
Choose $\mu = 15, \nu_1 = -25, \nu_2 = 1$ and let $r_0 \bydef 4 \times 10^{-6}$. Then, there exists a unique $\tilde{u} \in \mathcal{H}$ such that $\|\tilde{u} - \overline{u}\|_{\mathcal{H}} \leq r_0$ and $\mathbb{F}(\tilde{u}) = 0$. That is, $\tilde{u}$ is a localized stationary solution of \eqref{eq : swift_hohenberg}. Moreover, the solution is unstable with eleven unstable directions.
\end{theorem}
\begin{proof}
Choose $N_0 = 77, N = 43, d = 22$. Then, we perform the full construction described in Section \ref{sec : numerical construction} to build $\overline{u} = \gamma^\dagger(\overline{U})$. We then define $\overline{w} \bydef (0,0,0,\overline{u})$ and build $\overline{B}^N$. Then, using \cite{julia_continuous_sym_localized}, we choose $r_0 \bydef 4 \times 10^{-6}$ and define
\begin{align}
    \mathcal{Y}_0 \bydef 8.352 \times 10^{-7} \text{,}~\mathcal{Z}_{2}(r_0) \bydef 8515.195   \text{,}~\mathcal{Z}_1 \bydef 0.6553,
    \end{align}
and prove that these values satisfy Theorem \ref{th: radii polynomial}. Furthermore, we verify Theorem \ref{th : vanishing unfolding} to ensure that the unfolding parameters vanish.
\par Following this, we choose $t = -1$ and compute the bounds $\mathcal{C}_j$ for $j = 1,2$,  $\mathcal{Q}_{u,j}$ for $j = 1,2,3$, and $Q_{1,j}$ for $j = 1,2,3,4$. We then verify the conditions of Lemma \ref{lem : link of spectrum unbounded to U0} to conclude that the solution is unstable. We prove that there are three $0$ eigenvalues and eleven positive eigenvalues. Its approximation is shown in Figure \ref{fig : 11unstab pattern}.
\end{proof}
 \begin{theorem}\label{th : proof4}
Choose $\mu = 15, \nu_1 = -25, \nu_2 = 1$ and let $r_0 \bydef 5 \times 10^{-5}$. Then, there exists a unique $\tilde{u} \in \mathcal{H}$ such that $\|\tilde{u} - \overline{u}\|_{\mathcal{H}} \leq r_0$ and $\mathbb{F}(\tilde{u}) = 0$. That is, $\tilde{u}$ is a localized stationary solution of \eqref{eq : swift_hohenberg}. Moreover, the solution is unstable with thirteen unstable directions. 
\end{theorem}
\begin{proof}
Choose $N_0 = 68, N = 43, d = 22$. Then, we perform the full construction described in Section \ref{sec : numerical construction} to build $\overline{u} = \gamma^\dagger(\overline{U})$. We then define $\overline{w} \bydef (0,0,0,\overline{u})$ and build $\overline{B}^N$. Then, using \cite{julia_continuous_sym_localized}, we choose $r_0 \bydef 5 \times 10^{-5}$ and define
\begin{align}
    \mathcal{Y}_0 \bydef 1.271 \times 10^{-5} \text{,}~\mathcal{Z}_{2}(r_0) \bydef 6694.5472   \text{,}~\mathcal{Z}_1 \bydef 0.4362,
    \end{align}
and prove that these values satisfy Theorem \ref{th: radii polynomial}. Furthermore, we verify Theorem \ref{th : vanishing unfolding} to ensure that the unfolding parameters vanish.
\par Following this, we choose $t = -1$ and compute the bounds $\mathcal{C}_j$ for $j = 1,2$,  $\mathcal{Q}_{u,j}$ for $j = 1,2,3$, and $Q_{1,j}$ for $j = 1,2,3,4$. We then verify the conditions of Lemma \ref{lem : link of spectrum unbounded to U0} to conclude that the solution is unstable. We prove that there are three $0$ eigenvalues and thirteen positive eigenvalues. Its approximation is shown in Figure \ref{fig : 13aunstab pattern}.
\end{proof}
 \begin{theorem}\label{th : proof5}
Choose $\mu = 15, \nu_1 = -25, \nu_2 = 1$ and let $r_0 \bydef 5 \times 10^{-5}$. Then, there exists a unique $\tilde{u} \in \mathcal{H}$ such that $\|\tilde{u} - \overline{u}\|_{\mathcal{H}} \leq r_0$ and $\mathbb{F}(\tilde{u}) = 0$. That is, $\tilde{u}$ is a localized stationary solution of \eqref{eq : swift_hohenberg}. Moreover, the solution is unstable with thirteen unstable directions. 
\end{theorem}
\begin{proof}
Choose $N_0 = 68, N = 43, d = 22$. Then, we perform the full construction described in Section \ref{sec : numerical construction} to build $\overline{u} = \gamma^\dagger(\overline{U})$. We then define $\overline{w} \bydef (0,0,0,\overline{u})$ and build $\overline{B}^N$. Then, using \cite{julia_continuous_sym_localized}, we choose $r_0 \bydef 5 \times 10^{-5}$ and define
\begin{align}
    \mathcal{Y}_0 \bydef 1.22 \times 10^{-5} \text{,}~\mathcal{Z}_{2}(r_0) \bydef 6569.693  \text{,}~\mathcal{Z}_1 \bydef 0.49981,
    \end{align}
and prove that these values satisfy Theorem \ref{th: radii polynomial}. Furthermore, we verify Theorem \ref{th : vanishing unfolding} to ensure that the unfolding parameters vanish.
\par Following this, we choose $t = -1$ and compute the bounds $\mathcal{C}_j$ for $j = 1,2$,  $\mathcal{Q}_{u,j}$ for $j = 1,2,3$, and $Q_{1,j}$ for $j = 1,2,3,4$. We then verify the conditions of Lemma \ref{lem : link of spectrum unbounded to U0} to conclude that the solution is unstable. We prove that there are three $0$ eigenvalues and thirteen positive eigenvalues. Its approximation is shown in Figure \ref{fig : 13bunstab pattern}.
\end{proof}
 \begin{theorem}\label{th : proof6}
Choose $\mu = 14, \nu_1 = -25, \nu_2 = 1$ and let $r_0 \bydef 3 \times 10^{-5}$. Then, there exists a unique $\tilde{u} \in \mathcal{H}$ such that $\|\tilde{u} - \overline{u}\|_{\mathcal{H}} \leq r_0$ and $\mathbb{F}(\tilde{u}) = 0$. That is, $\tilde{u}$ is a localized stationary solution of \eqref{eq : swift_hohenberg}. Moreover, the solution is unstable with twenty-five unstable directions. 
\end{theorem}
\begin{proof}
Choose $N_0 = 77, N = 55, d = 25$. Then, we perform the full construction described in Section \ref{sec : numerical construction} to build $\overline{u} = \gamma^\dagger(\overline{U})$. We then define $\overline{w} \bydef (0,0,0,\overline{u})$ and build $\overline{B}^N$. Then, using \cite{julia_continuous_sym_localized}, we choose $r_0 \bydef 3 \times 10^{-5}$ and define
\begin{align}
    \mathcal{Y}_0 \bydef 1.33 \times 10^{-5} \text{,}~\mathcal{Z}_{2}(r_0) \bydef 7120.424   \text{,}~\mathcal{Z}_1 \bydef 0.1903,
    \end{align}
and prove that these values satisfy Theorem \ref{th: radii polynomial}. Furthermore, we verify Theorem \ref{th : vanishing unfolding} to ensure that the unfolding parameters vanish.
\par Following this, we choose $t = -0.6$ and compute the bounds $\mathcal{C}_j$ for $j = 1,2$,  $\mathcal{Q}_{u,j}$ for $j = 1,2,3$, and $Q_{1,j}$ for $j = 1,2,3,4$. We then verify the conditions of Lemma \ref{lem : link of spectrum unbounded to U0} to conclude that the solution is unstable. We prove that there are three $0$ eigenvalues and twenty-five positive eigenvalues. Its approximation is shown in Figure \ref{fig : 25unstab pattern}.
\end{proof}
 \begin{theorem}\label{th : proof7}
Choose $\mu = 17, \nu_1 = -10.2, \nu_2 = 1$ and let $r_0 \bydef 8 \times 10^{-5}$. Then, there exists a unique $\tilde{u} \in \mathcal{H}$ such that $\|\tilde{u} - \overline{u}\|_{\mathcal{H}} \leq r_0$ and $\mathbb{F}(\tilde{u}) = 0$. That is, $\tilde{u}$ is a localized stationary solution of \eqref{eq : swift_hohenberg}. Moreover, the solution is unstable with nineteen unstable directions. 
\end{theorem}
\begin{proof}
Choose $N_0 = 77, N = 42, d = 21$. Then, we perform the full construction described in Section \ref{sec : numerical construction} to build $\overline{u} = \gamma^\dagger(\overline{U})$. We then define $\overline{w} \bydef (0,0,0,\overline{u})$ and build $\overline{B}^N$. Then, using \cite{julia_continuous_sym_localized}, we choose $r_0 \bydef 8 \times 10^{-5}$ and define
\begin{align}
    \mathcal{Y}_0 \bydef 1.763 \times 10^{-5} \text{,}~\mathcal{Z}_{2}(r_0) \bydef 2739.241   \text{,}~\mathcal{Z}_1 \bydef 0.6482,
    \end{align}
and prove that these values satisfy Theorem \ref{th: radii polynomial}. Furthermore, we verify Theorem \ref{th : vanishing unfolding} to ensure that the unfolding parameters vanish.
\par Following this, we choose $t = -0.25$ and compute the bounds $\mathcal{C}_j$ for $j = 1,2$,  $\mathcal{Q}_{u,j}$ for $j = 1,2,3$, and $Q_{1,j}$ for $j = 1,2,3,4$. We then verify the conditions of Lemma \ref{lem : link of spectrum unbounded to U0} to conclude that the solution is unstable. We prove that there are three $0$ eigenvalues and nineteen positive eigenvalues. Its approximation is shown in Figure \ref{fig : 19unstab pattern}.
\end{proof}
 \begin{theorem}\label{th : proof8}
Choose $\mu = 20, \nu_1 = -11, \nu_2 = 1$ and let $r_0 \bydef 5 \times 10^{-4}$. Then, there exists a unique $\tilde{u} \in \mathcal{H}$ such that $\|\tilde{u} - \overline{u}\|_{\mathcal{H}} \leq r_0$ and $\mathbb{F}(\tilde{u}) = 0$. That is, $\tilde{u}$ is a localized stationary solution of \eqref{eq : swift_hohenberg}. Moreover, the solution is unstable with nineteen unstable directions. 
\end{theorem}
\begin{proof}
Choose $N_0 = 68, N = 40, d = 19$. Then, we perform the full construction described in Section \ref{sec : numerical construction} to build $\overline{u} = \gamma^\dagger(\overline{U})$. We then define $\overline{w} \bydef (0,0,0,\overline{u})$ and build $\overline{B}^N$. Then, using \cite{julia_continuous_sym_localized}, we choose $r_0 \bydef 5 \times 10^{-4}$ and define
\begin{align}
    \mathcal{Y}_0 \bydef 1.6382 \times 10^{-4} \text{,}~\mathcal{Z}_{2}(r_0) \bydef 749.53   \text{,}~\mathcal{Z}_1 \bydef 0.3169,
    \end{align}
and prove that these values satisfy Theorem \ref{th: radii polynomial}. Furthermore, we verify Theorem \ref{th : vanishing unfolding} to ensure that the unfolding parameters vanish.
\par Following this, we choose $t = 0.6$ and compute the bounds $\mathcal{C}_j$ for $j = 1,2$,  $\mathcal{Q}_{u,j}$ for $j = 1,2,3$, and $Q_{1,j}$ for $j = 1,2,3,4$. We then verify the conditions of Lemma \ref{lem : link of spectrum unbounded to U0} to conclude that the solution is unstable. We prove that there are three $0$ eigenvalues and nineteen positive eigenvalues. Its approximation is shown in Figure \ref{fig : 19satellite unstab pattern}.
\end{proof}
 \subsection{Stable Patterns}
 In this section, we present our rigorous CAPs of two stable localized patterns with continuous symmetries. Apart from the eigenvalue $0$, of multiplicity three, coming from translations and rotations, all their eigenvalues are negative.
 \begin{figure}[t]
\centering
 \begin{minipage}{.45\linewidth}
  \centering\epsfig{figure=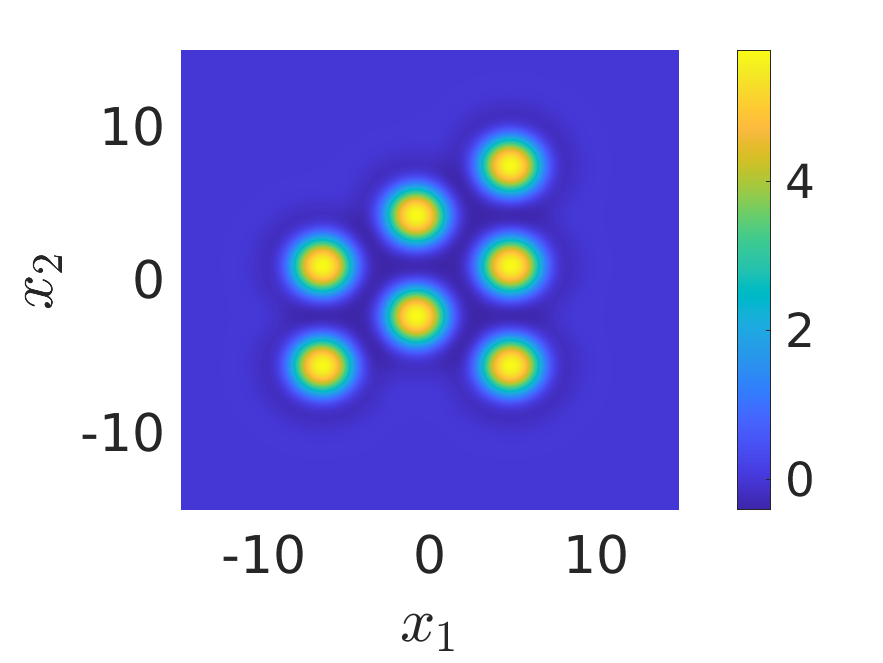,width=\linewidth}
  \end{minipage}%
 \begin{minipage}{.45\linewidth}
  \centering\epsfig{figure=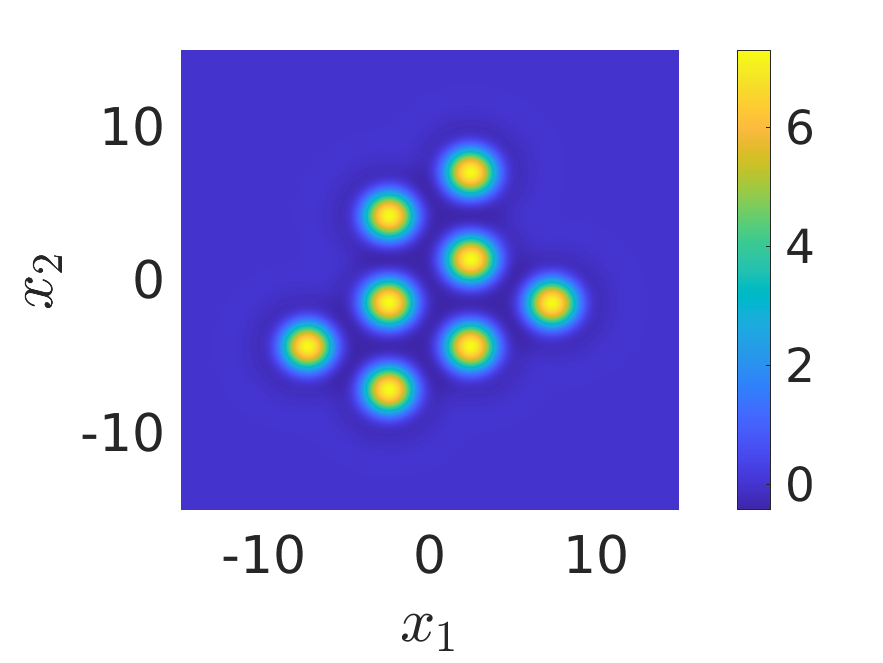,width=\linewidth}
 \end{minipage} %
 \caption{Plot of $\overline{U}$ on $(-15,15)^2$ used in the proofs of Theorems \ref{th : proof2} (L) and \ref{th : proof9} (R).}\label{fig : stable patterns}
 \end{figure}%
  \begin{theorem}\label{th : proof2}
Choose $\mu = 10.942, \nu_1 = -7.3, \nu_2 = 1$ and let $r_0 \bydef 6 \times 10^{-5}$. Then, there exists a unique $\tilde{u} \in \mathcal{H}$ such that $\|\tilde{u} - \overline{u}\|_{\mathcal{H}} \leq r_0$ and $\mathbb{F}(\tilde{u}) = 0$. That is, $\tilde{u}$ is a localized stationary solution of \eqref{eq : swift_hohenberg}. Moreover, the solution is stable.
\end{theorem}
\begin{proof}
Choose $N_0 = 90, N =43, d = 25$. Then, we perform the full construction described in Section \ref{sec : numerical construction} to build $\overline{u} = \gamma^\dagger(\overline{U})$. We then define $\overline{w} \bydef (0,0,0,\overline{u})$ and build $\overline{B}^N$. Then, using \cite{julia_continuous_sym_localized}, we choose $r_0 \bydef 6 \times 10^{-5}$ and define
\begin{align}
    \mathcal{Y}_0 \bydef 1.046 \times 10^{-5} \text{,}~\mathcal{Z}_{2}(r_0) \bydef 5194.88   \text{,}~\mathcal{Z}_1 \bydef 0.30602,
    \end{align}
and prove that these values satisfy Theorem \ref{th: radii polynomial}. Furthermore, we verify Theorem \ref{th : vanishing unfolding} to ensure that the unfolding parameters vanish.
\par Following this, we choose $t = -1$ and compute the bounds $\mathcal{C}_j$ for $j = 1,2$,  $\mathcal{Q}_{u,j}$ for $j = 1,2,3$, and $Q_{1,j}$ for $j = 1,2,3,4$. We then verify the conditions of Lemma \ref{lem : link of spectrum unbounded to U0} to conclude that the solution is stable. We prove that there are three $0$ eigenvalues and all other eigenvalues are negative. Its approximation is shown in the left image of Figure \ref{fig : stable patterns}.
\end{proof}
  \begin{theorem}\label{th : proof9}
Choose $\mu = 20, \nu_1 = -9.7211, \nu_2 = 1$ and let $r_0 \bydef 9 \times 10^{-5}$. Then, there exists a unique $\tilde{u} \in \mathcal{H}$ such that $\|\tilde{u} - \overline{u}\|_{\mathcal{H}} \leq r_0$ and $\mathbb{F}(\tilde{u}) = 0$. That is, $\tilde{u}$ is a localized stationary solution of \eqref{eq : swift_hohenberg}. Moreover, the solution is stable.
\end{theorem}
\begin{proof}
Choose $N_0 = 90, N = 52, d = 22$. Then, we perform the full construction described in Section \ref{sec : numerical construction} to build $\overline{u} = \gamma^\dagger(\overline{U})$. We then define $\overline{w} \bydef (0,0,0,\overline{u})$ and build $\overline{B}^N$. Then, using \cite{julia_continuous_sym_localized}, we choose $r_0 \bydef 9 \times 10^{-5}$ and define
\begin{align}
    \mathcal{Y}_0 \bydef 2.473 \times 10^{-5} \text{,}~\mathcal{Z}_{2}(r_0) \bydef 4167.911   \text{,}~\mathcal{Z}_1 \bydef 0.5247,
    \end{align}
and prove that these values satisfy Theorem \ref{th: radii polynomial}. Furthermore, we verify Theorem \ref{th : vanishing unfolding} to ensure that the unfolding parameters vanish.
\par Following this, we choose $t = 0.6$ and compute the bounds $\mathcal{C}_j$ for $j = 1,2$,  $\mathcal{Q}_{u,j}$ for $j = 1,2,3$, and $Q_{1,j}$ for $j = 1,2,3,4$. We then verify the conditions of Lemma \ref{lem : link of spectrum unbounded to U0} to conclude that the solution is stable. We prove that there are three $0$ eigenvalues and all other eigenvalues are negative. Its approximation is shown in the right image of Figure \ref{fig : stable patterns}.
\end{proof}
\section{Conclusion}\label{sec : conclusion}
In this paper, we investigated the existence (and local uniqueness) of stationary localized patterns with continuous symmetries. We showed how one can obtain their existence by setting up an augmented zero finding problem, and then using a Newton-Kantorovich constructive approach. We also provided the means of studying the (in)stability of the solution.
\par At this juncture, the methodology developed by the authors of \cite{unbounded_domain_cadiot} has become applicable to a wide class of problems. Originally developed for scalar PDEs and shown in \cite{unbounded_domain_cadiot,sh_cadiot}, the first generalization was done in \cite{gs_cadiot_blanco} where it was applied to systems of PDEs. This was followed up by \cite{symmetry_blanco_cadiot} where one could prove a solution with any discrete symmetry. This manuscript now removes the need to have a discrete symmetry enforced. Other works include \cite{cadiot2025stabilityanalysislocalizedsolutions} (for (in)stability), \cite{blanco_cadiot_fassler_saddle} (for saddle-node bifurcations), \cite{matthieu_lindsay} (for non-polynomial nonlinearities), and more. In order to continue to expand the applicability of the method, one needs to tackle more complex problems. This makes improving the computational efficiency of the method of high interest for future research. More specifically, the methodology is often very computationally intensive, especially in higher dimensions where $N$ needs to be taken large. For almost every proof we provided, we had to tinker with the values of $\mu$ and $\nu_1$ to find a solution in a regime where a proof was possible. Such a regime includes a variety of factors, including spatial decay, Fourier coefficient decay, norm of the inverse, and more. The need to find specific solutions that were reasonable to prove further emphasizes the need to improve this aspect of the method. Furthermore, the primary drawback in the general symmetry method developed in \cite{symmetry_blanco_cadiot} is the runtime. Whether viewing it from the speed or memory point of view, the methodology as a whole can be difficult to apply numerically on standard computers. By improving this, the method will be applicable to much more challenging problems. While it is unclear exactly how this could be achieved, it is of interest for not only this work (where the lack of discrete symmetries on its own makes the problem difficult numerically), but for others as well. 
\appendix
\renewcommand{\theequation}{A.\arabic{equation}}
\setcounter{equation}{0}
\section{Proof of Lemma~\ref{lem : invariance identities}}\label{app : invariance}
In this appendix, we prove Lemma \ref{lem : invariance identities}. We will first prove the translation identities, $(\mathbb{F}(u),\partial_{x_j} u)_2 = 0$. After this, we focus on the rotational identity, $(\mathbb{F}(u), \partial_{\theta} u)_2 = 0$.
\subsection{The translation identities}
Let $j\in\{1,2\}$, let $k \neq j$ be the other index, and write $\mathbb{F}(u) = \mathbb{L}u + \nu_1u^2+\nu_2u^3$. Note that $u \in H^4(\mathbb{R}^2)$ is real-valued, $|\hat u|^2$ is even, and $l$ is even. Hence, we apply Plancherel's identity and observe that
\begin{align*}
    (\mathbb{L}u,\partial_{x_j}u)_2 = -2\pi i\int_{\mathbb{R}^2} l(\zeta)\,\zeta_j\,|\hat u(\zeta)|^2\,d\zeta = 0,
\end{align*}
as the integrand is odd in $\zeta$. For the nonlinear part, let $\Psi \bydef \frac{\nu_1}{3}u^3+\frac{\nu_2}{4}u^4$, so that $(\nu_1u^2+\nu_2u^3)\,\partial_{x_j}u = \partial_{x_j}\Psi$. Since $u \in L^2\cap L^\infty$ and $\partial_{x_j}u \in L^2$, both $\Psi$ and $\partial_{x_j}\Psi$ are in $L^1(\mathbb{R}^2)$. By Fubini's theorem, for almost every $x_k$ the function $x_j \mapsto \Psi(x)$ is in $W^{1,1}(\mathbb{R})$ and therefore tends to $0$ as $x_j\to\pm\infty$ by Corollary 8.9 from \cite{brezis2011functional}. Hence
\begin{align*}
    (\nu_1u^2+\nu_2u^3,\partial_{x_j}u)_2 = \int_{\mathbb{R}}\Big(\int_{\mathbb{R}}\partial_{x_j}\Psi\,dx_j\Big)dx_k = \int_{\mathbb{R}}\Big[\lim_{x_j\to\infty}\Psi - \lim_{x_j\to-\infty}\Psi\Big]dx_k = 0 .
\end{align*}
Note that this argument cannot be applied to the rotational identity. In particular, since the rotation does not provide a $\zeta_j$ in Fourier space, the integrand for the linear part is no longer odd. The nonlinear part also requires $|x| \Psi \in L^1$, which we do not know. Hence, we must proceed differently. This will be the topic of the next section.
\subsection{The rotation identity}
We first introduce some notation. Set $z \bydef (I+\Delta)u = u+\Delta u$, so that $(I+\Delta)^2u = z+\Delta z$ and
\begin{align*}
    \mathbb{F}(u) = z + \Delta z + \mu u + \nu_1u^2 + \nu_2u^3.
\end{align*}
Since $u \in H^4(\mathbb{R}^2) \subset L^\infty(\mathbb{R}^2)$, the functions $u, \nabla u, D^2u, z, \nabla z$ are in $L^2(\mathbb{R}^2)$, and $u^3, u^4 \in L^1(\mathbb{R}^2)$. Moreover $\mathbb{F}(u)\partial_\theta u$ and $\mathbb{F}(u)\partial_{x_j}u$ are in $L^1(\mathbb{R}^2)$: if $u \in \mathcal{S}$ this is clear, and if $\mathbb{F}(u)$ vanishes outside a bounded set it follows from $\mathbb{F}(u) \in L^2$ and the continuity of $\partial_\theta u$. Hence, by dominated convergence, for any family of bounded sets $D_R$ increasing to $\mathbb{R}^2$,
\begin{align}\label{eq : app limit}
    (\mathbb{F}(u),\partial u)_2 = \lim_{R\to\infty}\int_{D_R}\mathbb{F}(u)\,\partial u\,dx, \qquad \partial \in \{\partial_{x_1},\partial_{x_2},\partial_\theta\}.
\end{align}
If $\mathbb{F}(u)=0$ outside a bounded set, the integral on the right is in fact equal to $(\mathbb{F}(u),\partial u)_2$ as soon as $D_R$ contains that set. We will also use the potential
\begin{align*}
    \Phi \bydef \frac{\mu}{2}u^2 + \frac{\nu_1}{3}u^3 + \frac{\nu_2}{4}u^4 \in L^1(\mathbb{R}^2), \qquad \text{so that} \qquad (\mu u+\nu_1u^2+\nu_2u^3)\,\partial u = \partial\Phi
\end{align*}
for any first-order derivative $\partial$, by the chain rule.
\par\smallskip\noindent\emph{Polar coordinates.} Now, let $x = (r\cos\theta, r\sin\theta)$, $dx = r\,dr\,d\theta$, and $B_R = \{0\le r<R,\ 0\le\theta<2\pi\}$. For a function $F(x)$ on $\mathbb{R}^2$ we write $f(r,\theta) \bydef  F(r\cos\theta, r\sin\theta)$ and, as usual, use the same letter for both. In these coordinates
\begin{align*}
\partial_\theta = x_1\partial_{x_2} - x_2\partial_{x_1} \quad\text{is literally } \frac{\partial}{\partial\theta}, \qquad
\Delta = \partial_r^2 + \frac1r\partial_r + \frac1{r^2}\partial_\theta^2 \quad (r>0).
\end{align*}
The first claim is the chain rule:
\begin{align*}
\frac{\partial}{\partial\theta}F(r\cos\theta,r\sin\theta) = (-r\sin\theta)\,\partial_{x_1}F + (r\cos\theta)\,\partial_{x_2}F = -x_2\,\partial_{x_1}F + x_1\,\partial_{x_2}F.
\end{align*}
The second is the standard formula for the Laplacian in polar coordinates.
Subscripts denote partial derivatives: $u_\theta = \partial_\theta u$, $z_r = \partial_r z$, etc. Every function is $2\pi$-periodic in $\theta$, because $\cos$ and $\sin$ are: $f(r,\theta+2\pi) = F(r\cos\theta,r\sin\theta) = f(r,\theta)$. The same holds for every $\theta$-derivative of $f$.

Two elementary facts are used repeatedly.

\medskip\noindent\textbf{(P) Periodicity.} For any smooth $f$, $\int_0^{2\pi} f_\theta\,d\theta = 0$. Hence integrating by parts in $\theta$ never gives boundary terms, e.g.\ $\int_0^{2\pi} f_{\theta\theta}\,g\,d\theta = \int_0^{2\pi} f\,g_{\theta\theta}\,d\theta$.

\emph{Proof.} Fix $r$. By the fundamental theorem of calculus and periodicity,
\begin{align*}
\int_0^{2\pi} f_\theta(r,\theta)\,d\theta = f(r,2\pi) - f(r,0) = 0 .
\end{align*}
For the second statement, integrate by parts in $\theta$ twice. Each boundary term has the form $[\,\cdot\,]_{\theta=0}^{\theta=2\pi}$ of a periodic function, so it is $0$:
\begin{align*}
\int_0^{2\pi} f_{\theta\theta}\,g\,d\theta
&= \underbrace{\big[f_\theta\,g\big]_0^{2\pi}}_{=0} - \int_0^{2\pi} f_\theta\,g_\theta\,d\theta
= -\underbrace{\big[f\,g_\theta\big]_0^{2\pi}}_{=0} + \int_0^{2\pi} f\,g_{\theta\theta}\,d\theta .
\end{align*}
In particular, applying the first statement to $f=\Psi(u)$ for a smooth function $\Psi$ of one variable: $\int_0^{2\pi}\partial_\theta\big(\Psi(u)\big)\,d\theta = 0$. \hfill$\square$

\medskip\noindent\textbf{(C) $\partial_\theta$ commutes with $\Delta$.} The coefficients $1,\ \tfrac1r,\ \tfrac1{r^2}$ of $\Delta$ do not depend on $\theta$, so
$\partial_\theta(u_{rr} + \tfrac1r u_r + \tfrac1{r^2}u_{\theta\theta}) = (u_\theta)_{rr} + \tfrac1r(u_\theta)_r + \tfrac1{r^2}(u_\theta)_{\theta\theta}$ (mixed partial derivatives of a smooth function commute, e.g.\ $\partial_\theta\partial_r^2 u = \partial_r^2\partial_\theta u$), i.e.\ $(\Delta u)_\theta = \Delta(u_\theta)$. In particular $z_\theta = u_\theta + \Delta(u_\theta)$.

\par\smallskip\noindent\emph{The integral.} Fix $R>0$ and split $\mathbb{F}(u)u_\theta$ into three pieces:
\begin{align*}
\int_{B_R}\mathbb{F}(u)\,u_\theta\,dx = \underbrace{\int_{B_R}(\mu u+\nu_1u^2+\nu_2u^3)u_\theta\,dx}_{\text{(I)}} + \underbrace{\int_{B_R} z\,u_\theta\,dx}_{\text{(II)}} + \underbrace{\int_{B_R} \Delta z\,u_\theta\,dx}_{\text{(III)}} .
\end{align*}

\par\smallskip\noindent\emph{(I) is zero.} By the chain rule, $(\mu u+\nu_1u^2+\nu_2u^3)u_\theta = \partial_\theta\Phi$ with $\Phi = \frac\mu2u^2+\frac{\nu_1}3u^3+\frac{\nu_2}4u^4$. Writing the integral in polar coordinates and doing the $\theta$-integral first (allowed since the integrand is continuous on the compact set $[0,R]\times[0,2\pi]$),
\begin{align*}
\text{(I)} = \int_0^R\Big(\int_0^{2\pi}\partial_\theta\Phi\,d\theta\Big) r\,dr = \int_0^R 0\cdot r\,dr = 0 \quad\text{by (P)}.
\end{align*}

\par\smallskip\noindent\emph{(III): move $\Delta$ from $z$ to $u_\theta$.} Write $v = u_\theta$.

\emph{Step 1: write (III) in polar coordinates.} Using $dx = r\,dr\,d\theta$ and the polar form of $\Delta$,
\begin{align*}
\text{(III)} = \int_0^{2\pi}\!\!\int_0^R \Big(z_{rr}+\frac1r z_r + \frac1{r^2}z_{\theta\theta}\Big)\,v\,r\,dr\,d\theta .
\end{align*}
Multiply the factor $r$ into the bracket: $r\big(z_{rr}+\frac1r z_r + \frac1{r^2}z_{\theta\theta}\big) = (r z_{rr} + z_r) + \frac1r z_{\theta\theta}$. By the product rule, $(r z_r)_r = 1\cdot z_r + r\,z_{rr}$, so this equals $(r z_r)_r + \frac1r z_{\theta\theta}$. Splitting the integral into these two terms,
\begin{align*}
\text{(III)} = \int_0^{2\pi}\!\!\int_0^R (r z_r)_r\,v\,dr\,d\theta + \int_0^{2\pi}\!\!\int_0^R\frac1r\,z_{\theta\theta}\,v\,dr\,d\theta .
\end{align*}
\emph{Step 2: change the order of integration in the second term.} The integrand $\frac1r z_{\theta\theta}v$ looks singular at $r=0$, but it is bounded: $z_\theta = -x_2 z_{x_1}+x_1z_{x_2}$ and $z_{\theta\theta} = \partial_\theta(z_\theta)$ are both bounded by a constant times $r$ near $0$, and likewise $|v| = |u_\theta| \le r|\nabla u|$. So $\frac1r|z_{\theta\theta}v| \le C r$ is bounded on $[0,R]\times[0,2\pi]$, and Fubini's theorem lets us swap the order:
\begin{align*}
\int_0^{2\pi}\!\!\int_0^R\frac1r\,z_{\theta\theta}\,v\,dr\,d\theta = \int_0^R\frac1r\Big(\int_0^{2\pi} z_{\theta\theta}\,v\,d\theta\Big)dr .
\end{align*}

\emph{$\theta$-part.} By (P), $\int_0^{2\pi} z_{\theta\theta}v\,d\theta = \int_0^{2\pi} z\,v_{\theta\theta}\,d\theta$ for each fixed $r$. Hence the second term equals $\int_0^R\frac1r\int_0^{2\pi} z\,v_{\theta\theta}\,d\theta\,dr$.

\emph{$r$-part.} Fix $\theta$. Integrate by parts in $r$ twice. The terms at $r=0$ vanish because of the factor $r$ (and $z$, $z_r$, $v$, $v_r$ are bounded near $0$):
\begin{align*}
\int_0^R (r z_r)_r\,v\,dr &= \big[r\,z_r\,v\big]_{0}^{R} - \int_0^R r\,z_r\,v_r\,dr\\
&= R\,z_r v\big|_{r=R} - \big[r\,z\,v_r\big]_0^R + \int_0^R z\,(r v_r)_r\,dr\\
&= R\,\big(z_r v - z v_r\big)\big|_{r=R} + \int_0^R z\,(r v_r)_r\,dr .
\end{align*}
\emph{Step 3: reassemble.} Integrate the $r$-part over $\theta\in[0,2\pi]$ and add the $\theta$-part:
\begin{align*}
\text{(III)} &= \underbrace{R\int_0^{2\pi}\big(z_r v - z v_r\big)\big|_{r=R}\,d\theta}_{=:\,b(R)}
+ \int_0^{2\pi}\!\!\int_0^R z\,\Big[(r v_r)_r + \frac1r v_{\theta\theta}\Big]\,dr\,d\theta .
\end{align*}
By the product rule again, $(r v_r)_r + \frac1r v_{\theta\theta} = r\big(v_{rr} + \frac1r v_r + \frac1{r^2}v_{\theta\theta}\big) = r\,\Delta v$. So the last integral is $\int_0^{2\pi}\!\int_0^R z\,\Delta v\,r\,dr\,d\theta = \int_{B_R} z\,\Delta v\,dx$. Therefore
\begin{align*}
\text{(III)} = \int_{B_R} z\,\Delta v\,dx + b(R), \qquad b(R) \bydef  R\int_0^{2\pi}\big(z_r\,u_\theta - z\,u_{r\theta}\big)\big|_{r=R}\,d\theta .
\end{align*}

\par\smallskip\noindent\emph{(II)+(III).} By (C), $v + \Delta v = u_\theta + \Delta(u_\theta) = z_\theta$. Therefore
\begin{align*}
\text{(II)}+\text{(III)} &= \int_{B_R} z\,(v+\Delta v)\,dx + b(R) = \int_{B_R} z\,z_\theta\,dx + b(R)\\
&= \int_0^R\Big(\int_0^{2\pi}\partial_\theta\big(\tfrac12 z^2\big)d\theta\Big)r\,dr + b(R) = b(R),
\end{align*}
using $z\,z_\theta = \partial_\theta(\frac12 z^2)$ (chain rule) and (P) once more. Adding (I) $=0$:
\begin{align*}
\boxed{\ \int_{B_R}\mathbb{F}(u)\,u_\theta\,dx = b(R) = R\int_0^{2\pi}\big(z_r\,u_\theta - z\,u_{r\theta}\big)\big|_{r=R}\,d\theta. \ }
\end{align*}

\par\smallskip\noindent\emph{Why $b(R)=0$.}
\begin{enumerate}
\item \emph{$b(R)$ tends to the pairing.} Let $c \bydef (\mathbb{F}(u),u_\theta)_2$, which is one fixed number that does not involve $R$. Our goal is to show $c=0$. Split $\mathbb{R}^2 = B_R \cup (\mathbb{R}^2\setminus B_R)$:
\begin{align*}
c = \int_{B_R}\mathbb{F}(u)\,u_\theta\,dx + \int_{\mathbb{R}^2\setminus B_R}\mathbb{F}(u)\,u_\theta\,dx = b(R) + \int_{\mathbb{R}^2\setminus B_R}\mathbb{F}(u)\,u_\theta\,dx .
\end{align*}
If $\mathbb{F}(u)=0$ outside a bounded set, the last integral is $0$ as soon as $B_R$ contains that set, so $b(R) = c$ for all large $R$. If $u \in \mathcal{S}$, the last integral tends to $0$ as $R\to\infty$ by \eqref{eq : app limit}. In both cases $b(R) \to c$ as $R \to \infty$.

\item \emph{A bound on $b(R)$.} We bound each factor in $b(R)$ at a point with $|x| = R$. Write $e_r = (\cos\theta,\sin\theta)$ and $e_\theta = (-\sin\theta,\cos\theta)$, which are unit vectors.
\begin{itemize}
\item $z_r = e_r\cdot\nabla z$, so $|z_r| \le |\nabla z|$.
\item $u_\theta = -x_2u_{x_1}+x_1u_{x_2} = R\,e_\theta\cdot\nabla u$, so $|u_\theta| \le R|\nabla u|$.
\item Differentiating $u_\theta = r\,e_\theta\cdot\nabla u$ in $r$ (product rule; $e_\theta$ does not depend on $r$, and $\partial_r\nabla u = D^2u\,e_r$) gives $u_{r\theta} = e_\theta\cdot\nabla u + r\,e_\theta\cdot D^2u\,e_r$. So $|u_{r\theta}| \le |\nabla u| + R|D^2u|$.
\end{itemize}
Inserting these into $b(R)$:
\begin{align*}
|b(R)| &\le R\int_0^{2\pi}\big(|z_r||u_\theta| + |z||u_{r\theta}|\big)\,d\theta\\
&\le R\int_0^{2\pi}\big(R|\nabla z||\nabla u| + |z||\nabla u| + R|z||D^2u|\big)\,d\theta .
\end{align*}
For $R\ge1$ we may replace the middle term $|z||\nabla u|$ by $R|z||\nabla u|$, which only makes it larger. Pulling out one factor $R$ gives
\begin{align*}
&|b(R)| \le R\,H(R) \quad (R\ge1), \qquad\text{where}\\
&H(R) \bydef  \int_0^{2\pi} g(R,\theta)\,R\,d\theta,\qquad g \bydef  |\nabla z||\nabla u| + |z||D^2u| + |z||\nabla u| .
\end{align*}

\item \emph{$H$ is integrable.} In polar coordinates, $\int_0^\infty H(R)\,dR = \int_0^\infty\!\!\int_0^{2\pi} g(R,\theta)\,R\,d\theta\,dR = \int_{\mathbb{R}^2} g\,dx$. This is just the area integral of $g$ written in polar coordinates, $dx = R\,dR\,d\theta$. This is finite because $ab\le\frac12(a^2+b^2)$ gives
\begin{align*}
\int_{\mathbb{R}^2} g\,dx \le \frac12\int_{\mathbb{R}^2}\big(|\nabla z|^2 + |\nabla u|^2 + |z|^2 + |D^2u|^2 + |z|^2 + |\nabla u|^2\big)\,dx < \infty,
\end{align*}
since $u\in H^4$ means $u,\nabla u,\dots,D^4u\in L^2$, and $z = u+\Delta u$ only uses two derivatives of $u$, so $z,\nabla z\in L^2$.

\item \emph{Conclusion.} Suppose $c\neq0$. By step 1, there is $R_1 \ge 1$ such that $|b(R)| \ge \frac{|c|}{2}$ for every $R\ge R_1$. By step 2, $H(R) \ge \frac{|b(R)|}{R} \ge \frac{|c|}{2R}$ for every $R\ge R_1$. Integrate this from $R_1$ to any $T>R_1$:
\begin{align*}
\int_{R_1}^T H(R)\,dR \;\ge\; \frac{|c|}{2}\int_{R_1}^T\frac{dR}{R} \;=\; \frac{|c|}{2}\,\ln\frac{T}{R_1}.
\end{align*}
The right side tends to $\infty$ as $T\to\infty$. But $H\ge0$, so the left side is at most $\int_0^\infty H(R)\,dR$, which is finite by step 3. This is a contradiction. So $c=0$, that is, $(\mathbb{F}(u),\partial_\theta u)_2 = 0$, which is the third identity in \eqref{eq:invariance-identity}.
\end{enumerate}
\renewcommand{\theequation}{B.\arabic{equation}}
\setcounter{equation}{0}
\section{Proving \texorpdfstring{$\mathbb{M}$}{M} is invertible}\label{apen : M invertible}
In this section, we show one approach to verify Theorem \ref{th : vanishing unfolding}. Before doing so, we state two preliminary propositions. 
\begin{prop}\label{lem : kappaj}
Let $v \in \mathcal{H}$. Let $\kappa_j > 0$ for $j = 1,2,3$ be defined as 
\begin{align}
    &\kappa_1 \bydef \sup_{\zeta \in \mathbb{R}^2} \frac{2\pi |\zeta_1|}{|l(\zeta)|}, ~~\kappa_2 \bydef \sup_{\zeta \in \mathbb{R}^2} \frac{2\pi |\zeta_2|}{|l(\zeta)|}, ~~
    \kappa_3 \bydef \sqrt{2} d \sqrt{\kappa_1^2 + \kappa_2^2}.
\end{align}
Then, it follows that 
\begin{align}
    &\|\partial_{x_1} v\|_{L^2(\om)} \leq \kappa_1 \|v\|_{\mathcal{H}},~~\|\partial_{x_2} v\|_{L^2(\om)} \leq \kappa_2 \|v\|_{\mathcal{H}},~~\|\partial_{\theta} v\|_{L^2(\om)} \leq \kappa_3 \|v\|_{\mathcal{H}}.
\end{align}
\end{prop}
\begin{proof}
Firstly, for $j \in \{1,2\}$, we have
\begin{align}
    \|\partial_{x_j} v\|_{L^2(\om)} \leq \|\partial_{x_j} v\|_{2} &= \|\partial_{x_j}\mathbb{L}^{-1} \mathbb{L} v\|_{2} 
    \leq \sup_{\zeta \in \mathbb{R}^2} \frac{2\pi |\zeta_j|}{|l(\zeta)|} \|\mathbb{L} v\|_{2} 
    = \kappa_j \|v\|_{\mathcal{H}}.
\end{align}
For the final estimate, observe that
\begin{align}
    \|\partial_{\theta} v\|_{L^2(\om)}^2 = \int_{\om} |x_1 \partial_{x_2} v - x_2 \partial_{x_1} v|^2 dx
    &\leq \int_{\om} (|x_1|^2 + |x_2|^2) (|\partial_{x_1} v|^2 + |\partial_{x_2} v|^2) dx \\
    &\leq 2d^2 \int_{\om} |\partial_{x_1} v|^2 + |\partial_{x_2} v|^2 dx \\
    &\leq 2d^2 (\|\partial_{x_1} v\|_{L^2(\om)}^2 + \|\partial_{x_2} v\|_{L^2(\om)}^2) \\
    &\leq 2d^2 (\kappa_1^2 + \kappa_2^2) \|v\|_{\mathcal{H}}^2,
\end{align}
leading to the result.
\end{proof}
For the second proposition, we recall some notation on Fourier coefficients. On $\om$ we have $|\om| = 4d^2$,
\begin{align}
    \overline{u}(x) = \sum_{n \in I^{N_0}} \overline{u}_n e^{2\pi i \tilde{n}\cdot x}, \qquad
    \partial_{x_k}\overline{u}(x) = \sum_{n \in I^{N_0}} 2\pi i \tilde{n}_k \overline{u}_n e^{2\pi i \tilde{n}\cdot x}, \quad k = 1,2,
\end{align}
both finite sums. Recall again that $\partial_\theta \overline{u} = x_1 \partial_{x_2}\overline{u} - x_2 \partial_{x_1}\overline{u}$. Now, for $k \in \mathbb{Z}^2$ define
\begin{align}
    g_k \bydef \frac{1}{|\om|}\int_{\om} \partial_\theta \overline{u}(x)\, e^{-2\pi i \tilde{k}\cdot x}\,dx.
\end{align}
These are the Fourier coefficients of $\partial_{\theta} \overline{u}$ on $\om$. We now provide the second preliminary proposition, which computes such coefficients.
\begin{prop}\label{lem : dtheta coefficients}
For all $k = (k_1,k_2) \in \mathbb{Z}^2$,
\begin{align}\label{eq : dtheta coefficients}
    g_k = k_2 \sum_{\substack{|n_1| \leq N_0 \\ n_1 \neq k_1}} \frac{(-1)^{n_1-k_1}}{n_1-k_1}\, \overline{u}_{(n_1,k_2)}
    \;-\; k_1 \sum_{\substack{|n_2| \leq N_0 \\ n_2 \neq k_2}} \frac{(-1)^{n_2-k_2}}{n_2-k_2}\, \overline{u}_{(k_1,n_2)},
\end{align}
where $\overline{u}_n \bydef 0$ for $n \notin I^{N_0}$. Moreover, for $j = 4,5,6$,
\begin{align}\label{eq : xi dtheta inner product}
    (\xi_j, \partial_\theta \overline{u})_{L^2(\om)} = |\om| \sum_{k \in I^N} (\Xi_j)_k\, g_k^*.
\end{align}
\end{prop}

\begin{proof}
For $j \in \mathbb{Z}$, let
\begin{align}
    \psi(j) \bydef \frac{1}{2d}\int_{-d}^{d} x\, e^{i\pi j x/d}\,dx, \qquad \frac{1}{2d}\int_{-d}^{d} e^{i\pi j x/d}\,dx = \delta_{j,0}.
\end{align}
Since the integrand is odd, $\psi(0) = 0$. For $j \neq 0$, set $a = \pi j/d$. Integrating by parts,
\begin{align}
    \int_{-d}^{d} x\, e^{iax}\,dx = -\frac{2id\cos(ad)}{a} + \frac{2i\sin(ad)}{a^2} = -\frac{2i d^2 (-1)^j}{\pi j},
\end{align}
so that $\psi(j) = -\frac{i d (-1)^j}{\pi j}$.

Since the series for $\partial_{x_2}\overline{u}$ is finite, we may exchange sum and integral, and the integral over $\om$ factors:
\begin{align}
    &\frac{1}{|\om|}\int_{\om} x_1 \partial_{x_2}\overline{u}(x)\, e^{-2\pi i\tilde{k}\cdot x}\,dx
    \\
    &= \sum_{n \in I^{N_0}} 2\pi i \tilde{n}_2 \overline{u}_n \left(\frac{1}{2d}\int_{-d}^{d} x_1 e^{i\pi(n_1-k_1)x_1/d}\,dx_1\right)\left(\frac{1}{2d}\int_{-d}^{d} e^{i\pi(n_2-k_2)x_2/d}\,dx_2\right) \\
    &= \sum_{|n_1| \leq N_0} 2\pi i \tilde{k}_2\, \overline{u}_{(n_1,k_2)}\, \psi(n_1-k_1).
\end{align}
For $n_1 \neq k_1$, we have $2\pi i \tilde{k}_2 \psi(n_1-k_1) = 2\pi i \frac{k_2}{2d}\cdot\left(-\frac{i d(-1)^{n_1-k_1}}{\pi(n_1-k_1)}\right) = \frac{k_2(-1)^{n_1-k_1}}{n_1-k_1}$, and the term $n_1 = k_1$ vanishes. This gives the first sum in \eqref{eq : dtheta coefficients}. The term $x_2\partial_{x_1}\overline{u}$ is treated in the same way with the roles of the indices exchanged, which gives the second sum.

For \eqref{eq : xi dtheta inner product}, recall that on $\om$, $\xi_j = \sum_{k \in I^N} (\Xi_j)_k e^{2\pi i\tilde{k}\cdot x}$ is a finite sum. Therefore
\begin{align}
    (\xi_j, \partial_\theta \overline{u})_{L^2(\om)} = \int_{\om} \xi_j\, (\partial_\theta\overline{u})^*\,dx
    = \sum_{k \in I^N} (\Xi_j)_k \left(\int_{\om} \partial_\theta\overline{u}\, e^{-2\pi i\tilde{k}\cdot x}\,dx\right)^*
    = |\om|\sum_{k \in I^N} (\Xi_j)_k\, g_k^*.
\end{align}
Only linearity of the integral is used, so no tail of the (infinite) Fourier series of $\partial_\theta\overline{u}$ appears.
\end{proof}
We now provide a lemma, which can be used to verify that $\mathbb{M}$ is invertible.
\begin{lemma}
Let $\mathbb{M}$ be defined as in \eqref{def : M}. Then, it follows that 
\begin{align}
    \mathbb{M} \in |\om|M_0 + \sqrt{|\om|}r_0 \begin{bmatrix}
        \kappa_1 \| \Xi_4\|_{2} & \kappa_1 \| \Xi_5\|_{2} & \kappa_1 \|\Xi_6\|_{2} \\
        \kappa_2 \| \Xi_4\|_{2} & \kappa_2 \| \Xi_5\|_{2} & \kappa_2 \|\Xi_6\|_{2} \\
        \kappa_3 \| \Xi_4\|_{2} & \kappa_3 \| \Xi_5\|_{2} &  \kappa_3 \|\Xi_6\|_{2}
    \end{bmatrix}[-1,1],
\end{align}
where 
\begin{align}
    &M_0 \bydef \begin{bmatrix}
        ( \Xi_4,  \partial_{x_1} \overline{U})_{2} & ( \Xi_5,  \partial_{x_1} \overline{U})_{2} & ( \Xi_6,  \partial_{x_1} \overline{U})_{2} \\
        ( \Xi_4,  \partial_{x_2} \overline{U})_{2} & ( \Xi_5,  \partial_{x_2} \overline{U})_{2} & ( \Xi_6,  \partial_{x_2} \overline{U})_{2} \\
        ( \Xi_4,  \partial_{\theta} \overline{U})_{2} & ( \Xi_5,  \partial_{\theta} \overline{U})_{2} & ( \Xi_6,  \partial_{\theta} \overline{U})_{2}
    \end{bmatrix},
\end{align}
and where $\partial_{x_k} \overline{U} = (2\pi i \tilde{n}_k \overline{u}_n)_{n \in I^{N_0}}$ for $k = 1,2$ and $\partial_{\theta} \overline{U} = (g_n)_{n \in \mathbb{Z}^2}$ is defined as in \eqref{eq : dtheta coefficients}.
Hence, invertibility of $\mathbb{M}$ can be verified by rigorously checking that the determinant of the right hand side is non-zero.
\end{lemma}
\begin{proof}
Note that $\mathbb{M}$ involves the true, unknown solution $\tilde{u}$. We write $\tilde{u} = \overline{u} + v$ for some $v \in \overline{B_{r_0}(0)} \subset \mathcal{H}$. Then, we let $\mathbb{M} = \mathbb{M}_0 + \mathbb{M}_{\epsilon}$ where
\begin{align}
    &\mathbb{M}_0 \bydef \begin{bmatrix}
        ( \xi_4,  \partial_{x_1} \overline{u})_{L^2(\om)} & ( \xi_5,  \partial_{x_1} \overline{u})_{L^2(\om)} & ( \xi_6,  \partial_{x_1} \overline{u})_{L^2(\om)} \\
        ( \xi_4,  \partial_{x_2} \overline{u})_{L^2(\om)} & ( \xi_5,  \partial_{x_2} \overline{u})_{L^2(\om)} & ( \xi_6,  \partial_{x_2} \overline{u})_{L^2(\om)} \\
        ( \xi_4,  \partial_{\theta} \overline{u})_{L^2(\om)} & ( \xi_5,  \partial_{\theta} \overline{u})_{L^2(\om)} & ( \xi_6,  \partial_{\theta} \overline{u})_{L^2(\om)}
    \end{bmatrix}, 
    \\&\mathbb{M}_{\epsilon} \bydef \begin{bmatrix}
        ( \xi_4, \partial_{x_1} v)_{L^2(\om)} & ( \xi_5, \partial_{x_1} v)_{L^2(\om)} & ( \xi_6, \partial_{x_1} v)_{L^2(\om)} \\
        ( \xi_4, \partial_{x_2} v)_{L^2(\om)} & ( \xi_5, \partial_{x_2} v)_{L^2(\om)} & ( \xi_6, \partial_{x_2} v)_{L^2(\om)} \\
        ( \xi_4, \partial_{\theta} v)_{L^2(\om)} & ( \xi_5, \partial_{\theta}v)_{L^2(\om)} & ( \xi_6, \partial_{\theta}v)_{L^2(\om)} \\
    \end{bmatrix}.
\end{align}
The matrix $\mathbb{M}_0$ only involves fixed functions. For $j =4,5,6$ and $k = 1,2$, $(\xi_j, \partial_{x_k} \overline{u})_{L^2(\om)}$ are computable directly with Parseval's identity as both components of the inner product have finitely many Fourier coefficients. For $(\xi_j, \partial_{\theta} \overline{u})_{L^2(\om)}$, we use Proposition \ref{lem : dtheta coefficients}. Hence, $\mathbb{M}_0$ is computable, and we use $M_0$ in practice.
\par The perturbation $\mathbb{M}_{\epsilon}$ is controlled by Proposition \ref{lem : kappaj}. 
Hence, $\mathbb{M}$ lies in the interval matrix
\begin{align}
    \mathbb{M} \in \mathbb{M}_0+ r_0 \begin{bmatrix}
        \kappa_1 \| \xi_4\|_{2} & \kappa_1 \| \xi_5\|_{2} & \kappa_1 \|\xi_6\|_{2} \\
        \kappa_2 \| \xi_4\|_{2} & \kappa_2 \| \xi_5\|_{2} & \kappa_2 \|\xi_6\|_{2} \\
        \kappa_3 \| \xi_4\|_{2} & \kappa_3 \| \xi_5\|_{2} & \kappa_3 \|\xi_6\|_{2}
    \end{bmatrix}[-1,1],
\end{align}
where the interval $[-1,1]$ multiplies each entry. Since $\xi_4,\xi_5,\xi_6$ are supported on $\overline{\om}$, Lemma \ref{lem : gamma and Gamma properties} gives 
\begin{align}
    \mathbb{M} \in |\om|M_0 + \sqrt{|\om|}\,r_0 \begin{bmatrix}
        \kappa_1 \|\Xi_4\|_{2} & \kappa_1 \|\Xi_5\|_{2} & \kappa_1 \| \Xi_6\|_{2} \\
        \kappa_2 \|\Xi_4\|_{2} & \kappa_2 \|\Xi_5\|_{2} & \kappa_2 \| \Xi_6\|_{2} \\
        \kappa_3 \|\Xi_4\|_{2} & \kappa_3 \|\Xi_5\|_{2} & \kappa_3 \| \Xi_6\|_{2}
    \end{bmatrix}[-1,1].
\end{align}
The right hand side is now computable, and we can check the determinant (rigorously) to verify that $\mathbb{M}$ is invertible.
\end{proof}
\renewcommand{\theequation}{C.\arabic{equation}}
\setcounter{equation}{0}
\section{The real-valued formulation}\label{app : real valued}
In this appendix, we give the real-valued formulation used in the implementation, and we prove the transfer principle behind Remark~\ref{rem : real valued}.
\par We are looking for real-valued solutions of $\mathbb{F}$. One (more commonly used) option is to compute with full complex Fourier series and verify real-valuedness a posteriori. As we will be examining 2D localized solutions though, this approach quickly becomes numerically expensive. As a result, it is advantageous to impose real-valuedness from the beginning. We do so by decomposing functions into their four even/odd parts with respect to the reflections $(x_1,x_2) \mapsto (-x_1,x_2)$ and $(x_1,x_2) \mapsto (x_1,-x_2)$. In Fourier space this amounts to working with real cosine/sine coefficients instead of complex exponential ones.
\par We now introduce some notations and a real-valued version of the problem.
When $u$ is real-valued, we can change the problem $\mathbb{F}$ to take this into account. This makes the problem cheaper to compute even though no symmetry is imposed on $u$. In particular, we are restricting to real-valued functions $u$. We first introduce the reflection operators $R_1$ and $R_2$ as 
\begin{align}
    R_1 \bydef \begin{bmatrix}
        -1 & 0 \\
        0 & 1
    \end{bmatrix}, ~~ R_2 \bydef \begin{bmatrix}
        1 & 0 \\
        0 & -1
    \end{bmatrix}.\label{def : reflections}
\end{align}
We will often abuse notation and write $(R_j u)(x) = u(R_j x)$. We then introduce the symmetric-spaces
\begin{align}
    &\mathcal{H}_{ee} \bydef \{u \in \mathcal{H}, ~ u = R_1 u = R_2 u\}, ~L^2_{ee} \bydef \{u \in L^2, ~ u = R_1 u = R_2 u\} \\
    &\mathcal{H}_{eo} \bydef \{u \in \mathcal{H}, ~ u = R_1 u = -R_2 u\}, ~ L^2_{eo} \bydef \{u \in L^2, ~ u = R_1 u = -R_2 u\} \\
    &\mathcal{H}_{oe} \bydef \{u \in \mathcal{H}, ~ u = -R_1 u = R_2 u\}, ~L^2_{oe} \bydef \{u \in L^2, ~ u = -R_1 u = R_2 u\} \\
    &\mathcal{H}_{oo} \bydef \{u \in \mathcal{H}, ~ u = -R_1 u = -R_2 u\}, ~ L^2_{oo} \bydef \{u \in L^2, ~ u = -R_1 u = -R_2 u\}.
\end{align}
Now, we define the spaces
\begin{align} 
&\pmb{\mathcal{H}} \bydef \mathcal{H}_{ee} \times \mathcal{H}_{eo} \times \mathcal{H}_{oe} \times \mathcal{H}_{oo}, ~ \text{and} ~ \pmb{L^2} \bydef L^2_{ee} \times L^2_{eo} \times L^2_{oe} \times L^2_{oo},
\end{align} 
with norms
\begin{align}
    \|\mathbf{u}\|_{\pmb{\mathcal{H}}} &\bydef \sqrt{\sum_{k = 1}^4 \|u_k\|_{\mathcal{H}}^2}, ~ \text{and} ~ \|\mathbf{u}\|_{\mathbf{2}} \bydef \sqrt{\sum_{k = 1}^4 \|u_k\|_{2}^2},
\end{align}
where $\mathbf{u} = (u_1,u_2,u_3,u_4)$. We then introduce the operator $\mathbb{J} : L^2 \to \pmb{L^2}$ as 
\begin{align}\label{def : J}
    \mathbb{J}(u) \bydef \frac{1}{4} \begin{bmatrix}
        (I_d + R_1)(I_d + R_2)u \\
        (I_d + R_1)(I_d - R_2)u \\
        (I_d - R_1)(I_d + R_2)u \\
        (I_d - R_1)(I_d - R_2)u
    \end{bmatrix}.
\end{align}
Writing $\mathbb{J}(u) = (u_1,u_2,u_3,u_4)$, every $u \in L^2$ thus decomposes uniquely as $u = u_1 + u_2 + u_3 + u_4$, where $u_1$ is even in $x_1$ and in $x_2$, $u_2$ is even in $x_1$ and odd in $x_2$, $u_3$ is odd in $x_1$ and even in $x_2$, and $u_4$ is odd in both variables. We now have the following theorem regarding the operator $\mathbb{J}$.
\begin{theorem}\label{th : J results}
Let $\mathbb{J} : L^2 \to \pmb{L^2}$ be defined as in \eqref{def : J}. Then, $\mathbb{J}$ is invertible, and its inverse $\mathbb{J}^{-1} : \pmb{L^2} \to L^2$ is given by 
\begin{align}
    \mathbb{J}^{-1}(\mathbf{u}) \bydef u_1 + u_2 + u_3 + u_4.\label{def : J inverse}
\end{align}
Furthermore, it follows that
\begin{align}
    \|u\|_{2} = \|\mathbb{J}(u)\|_{\mathbf{2}}.\label{norm equivalence}
\end{align}
Finally, we also have
\begin{align}
    \|\mathbb{K}\|_{\mathcal{B}(L^2)} = \|\mathbb{J} \mathbb{K} \mathbb{J}^{-1}\|_{\mathcal{B}(\pmb{L^2})}.\label{operator norm equivalence}
\end{align}
\end{theorem}
\begin{proof}
To prove \eqref{def : J inverse}, we verify that $\mathbb{J}^{-1}$ is a left and right inverse of $\mathbb{J}$. Given $u \in L^2$, we have
{\footnotesize\begin{align}
    \mathbb{J}^{-1}(\mathbb{J}(u)) &= \mathbb{J}^{-1}\left( \frac{1}{4}\begin{bmatrix}
        (I_d + R_1)(I_d + R_2)u \\
        (I_d + R_1)(I_d - R_2)u \\
        (I_d - R_1)(I_d + R_2)u \\
        (I_d - R_1)(I_d - R_2)u
    \end{bmatrix}\right) \\
    &= \frac{1}{4} \left((I_d + R_1)(I_d + R_2)u +
        (I_d + R_1)(I_d - R_2)u +
        (I_d - R_1)(I_d + R_2)u +
        (I_d - R_1)(I_d - R_2)u\right) \\
        &= \frac{1}{4} \left(4 u\right) \\
        &= u,
\end{align}}
which proves it is a left inverse. Then,
\begin{align}
    \mathbb{J}(\mathbb{J}^{-1}(\mathbf{u})) = \mathbb{J}(u_1 + u_2 + u_3 + u_4) = \frac{1}{4}\begin{bmatrix}
        (I_d + R_1)(I_d + R_2)(u_1 + u_2 + u_3 + u_4) \\
        (I_d + R_1)(I_d - R_2)(u_1 + u_2 + u_3 + u_4) \\
        (I_d - R_1)(I_d + R_2)(u_1 + u_2 + u_3 + u_4) \\
        (I_d - R_1)(I_d - R_2)(u_1 + u_2 + u_3 + u_4)
    \end{bmatrix} = \frac{1}{4}\begin{bmatrix}
        4u_1 \\
        4u_2 \\
        4u_3 \\
        4u_4
    \end{bmatrix} = \mathbf{u},
\end{align}
as desired. Now, we move to the norm identity \eqref{norm equivalence}. Firstly, observe that
\begin{align}
    &R_j R_k = R_k R_j, \\
    &(R_j u, R_j u)_2 = (u, R_j^2 u)_2 = (u,u)_2, \\
    &(R_j u, R_k u)_2 = (u, R_j R_k u)_2, \\
    &(R_j u, R_j R_k u)_2 = (u, R_k u)_2.
\end{align}
Using these, notice that
\begin{align}
    &\|(I_d + R_1)(I_d + R_2)u\|_{2}^2 \\
    &= \|u + R_1 u + R_2 u + R_1 R_2 u\|_{2}^2 \\
    &= (u + R_1 u + R_2 u + R_1 R_2 u,u + R_1 u + R_2 u + R_1 R_2 u)_2 \\
    &= (u,u)_2 + 2(u,R_1u)_2 + 2(u,R_2 u)_2 + 2(u,R_1 R_2 u)_2 + (R_1 u, R_1 u)_2 + 2(R_1 u, R_2 u)_2 \\&\hspace{+2cm}+ 2(R_1 u, R_1 R_2 u)_2+ (R_2 u, R_2 u)_2 + 2(R_2 u, R_1 R_2 u)_2 + (R_1 R_2 u, R_1 R_2 u)_2 \\
    &= 4(u,u)_2 + 4(u, R_1 u)_2 + 4(u, R_2 u)_2 + 4(u, R_1R_2 u)_2 \\
    &=4(u, u + R_1 u + R_2 u + R_1 R_2 u)_2.
\end{align}
Very similarly one can obtain
\begin{align}
    &\|(I_d + R_1)(I_d - R_2)u\|_{2}^2 = 4(u,u + R_1 u - R_2 u - R_1 R_2 u)_2 \\
    &\|(I_d - R_1)(I_d + R_2)u\|_{2}^2 = 4(u,u - R_1 u + R_2 u - R_1 R_2 u)_2 \\
    &\|(I_d - R_1)(I_d - R_2)u\|_{2}^2 = 4(u,u - R_1 u - R_2 u + R_1 R_2 u)_2.
\end{align}
Now, we go to the main result we wish to compute. Observe that
\begin{align}
    16\|\mathbb{J}(u)\|_{\mathbf{2}}^2 
    &= 
        \|(I_d + R_1)(I_d + R_2)u\|_{2}^2 +
        \|(I_d + R_1)(I_d - R_2)u\|_{2}^2 +
        \|(I_d - R_1)(I_d + R_2)u\|_{2}^2
        \\
        &\hspace{+1cm}+\|(I_d - R_1)(I_d - R_2)u\|_{2}^2 \\
        &= 4(u, u + R_1 u + R_2 u + R_1 R_2 u)_2 + 4(u,u + R_1 u - R_2 u - R_1 R_2 u)_2 \\
        &\hspace{+1cm}+ 4(u,u - R_1 u + R_2 u - R_1 R_2 u)_2 + 4(u,u - R_1 u - R_2 u + R_1 R_2 u)_2 \\
        &= 16(u,u)_2 \\
        &= 16\|u\|_{2}^2.
\end{align}
Dividing by $16$, we get the result. Finally, we move to \eqref{operator norm equivalence}. By \eqref{norm equivalence}, $\mathbb{J}$ is a bijective isometry, and so is $\mathbb{J}^{-1}$. Hence, for all $\mathbf{u} \in \pmb{L^2}$, letting $u \bydef \mathbb{J}^{-1}(\mathbf{u})$, we have $\|\mathbb{J}\mathbb{K}\mathbb{J}^{-1}\mathbf{u}\|_{\mathbf{2}} = \|\mathbb{K}u\|_{2}$ and $\|\mathbf{u}\|_{\mathbf{2}} = \|u\|_{2}$. Since $\mathbf{u} \mapsto \mathbb{J}^{-1}(\mathbf{u})$ maps the unit sphere of $\pmb{L^2}$ onto the unit sphere of $L^2$,
\begin{align}
    \|\mathbb{J}\mathbb{K}\mathbb{J}^{-1}\|_{\mathcal{B}(\pmb{L^2})} = \sup_{\|\mathbf{u}\|_{\mathbf{2}} = 1} \|\mathbb{J}\mathbb{K}\mathbb{J}^{-1}\mathbf{u}\|_{\mathbf{2}} = \sup_{\|u\|_{2} = 1} \|\mathbb{K}u\|_{2} = \|\mathbb{K}\|_{\mathcal{B}(L^2)},
\end{align}
as desired.
\end{proof}
Hence, for a given $u \in \mathcal{H}$ (resp. $L^2$), Theorem \ref{th : J results} allows us to write $u = u_1 + u_2 + u_3 + u_4$ where $u_1 \in \mathcal{H}_{ee}, u_2 \in \mathcal{H}_{eo}, u_3 \in \mathcal{H}_{oe}, u_4 \in \mathcal{H}_{oo}$ (resp. in the $L^2$-symmetric spaces). In other words, we break \eqref{zero finding SH} into even and odd parts. Moreover, for $j = 1,\dots,6$, we write $(\xi_{j,1},\xi_{j,2},\xi_{j,3},\xi_{j,4}) \bydef \mathbb{J}(\xi_j)$, so that $\xi_j = \xi_{j,1} + \xi_{j,2} + \xi_{j,3} + \xi_{j,4}$. Consider the tuple $\mathbf{u} \bydef (u_1,u_2,u_3,u_4)$. This leads to an equivalent problem
\begin{align}
    \pmb{\mathbb{F}}(\mathbf{u}) \bydef \begin{bmatrix}
        \mathbb{L}u_1 + \mathbb{g}_1(\mathbf{u}) \\
        \mathbb{L} u_2 +  \mathbb{g}_2(\mathbf{u}) \\
        \mathbb{L} u_3 + \mathbb{g}_3(\mathbf{u}) \\
        \mathbb{L} u_4 + \mathbb{g}_4(\mathbf{u})
    \end{bmatrix},\label{def : Fbold}
\end{align}
where
\begin{align}
    &\mathbb{g}_1(\mathbf{u}) \bydef \nu_1(u_1^2 + u_2^2 + u_3^2 + u_4^2)  + \nu_2 (u_1^3 + 3u_1 (u_2^2 + u_3^2 + u_4^2) + 6u_2 u_3 u_4) \\
    &\mathbb{g}_2(\mathbf{u}) \bydef 2\nu_1 (u_1 u_2 + u_4 u_3) + \nu_2 (u_2^3 + 3u_2(u_1^2 + u_3^2 + u_4^2) + 6u_1 u_3 u_4) \\
    &\mathbb{g}_3(\mathbf{u}) \bydef 2\nu_1 (u_1 u_3 + u_4 u_2) + \nu_2 (u_3^3 + 3u_3 (u_1^2 + u_2^2 + u_4^2) + 6u_1 u_2 u_4) \\
    &\mathbb{g}_4(\mathbf{u}) \bydef 2\nu_1 (u_1 u_4 + u_2 u_3) + \nu_2 (u_4^3 + 3u_4 (u_1^2 + u_2^2 + u_3^2) + 6u_1 u_2 u_3).
\end{align}
We also introduce the notation 
\begin{align}
    \pmb{\mathbb{L}} \bydef \begin{bmatrix}
        \mathbb{L} & 0 & 0 & 0 \\
        0 & \mathbb{L} & 0 & 0 \\
        0 & 0 & \mathbb{L} & 0 \\
        0 & 0 & 0 & \mathbb{L}
    \end{bmatrix}, ~ \text{and} ~\pmb{\mathbb{G}}(\mathbf{u}) \bydef \begin{bmatrix}
        \mathbb{g}_1(\mathbf{u}) \\
        \mathbb{g}_2(\mathbf{u}) \\
        \mathbb{g}_3(\mathbf{u}) \\
        \mathbb{g}_4(\mathbf{u})
    \end{bmatrix}.
\end{align}
By considering \eqref{def : Fbold} directly, our solutions will automatically be real-valued meaning no checking is needed at the conclusion of our proof. Hence, from now on, we will be looking for $\mathbf{u} \in \pmb{\mathcal{H}}$, and using $\mathbb{J}^{-1}(\mathbf{u}) \in \mathcal{H}$ when convenient. 
In particular, notice that 
\begin{align}\label{Fbold and F relation with J}
\pmb{\mathbb{F}}(\mathbf{u}) = \mathbb{J}(\mathbb{F}(\mathbb{J}^{-1}(\mathbf{u}))), ~ \text{and} ~ D\pmb{\mathbb{F}}(\mathbf{u}) = \mathbb{J} D\mathbb{F}(\mathbb{J}^{-1}(\mathbf{u})) \mathbb{J}^{-1}.
\end{align}
We then go one step further and introduce 
\begin{align}
    \pmb{H_1} \bydef \mathbb{R}^3 \times \pmb{\mathcal{H}}, ~ \text{and} ~ \pmb{H_2} \bydef \mathbb{R}^3 \times \pmb{L^2}.
\end{align}
Given $\mathbf{w} \bydef (\beta_1,\beta_2,\beta_3,\mathbf{u})$, we define their norms as 
\begin{align}
    \|\mathbf{w}\|_{\pmb{H_1}} \bydef \sqrt{|\beta_1|^2 + |\beta_2|^2 + |\beta_3|^2 + \|\mathbf{u}\|_{\pmb{\mathcal{H}}}^2}, ~ \text{and} ~\|\mathbf{w}\|_{\pmb{H_2}} \bydef \sqrt{|\beta_1|^2 + |\beta_2|^2 + |\beta_3|^2 + \|\mathbf{u}\|_{\mathbf{2}}^2}.
\end{align}
Let $\pmb{\xi}_j \bydef (\xi_{j,1},\xi_{j,2},\xi_{j,3},\xi_{j,4}) = \mathbb{J}(\xi_j)$ for $j = 1,\dots,6$. We can then introduce $\overline{\pmb{\mathbb{F}}} : \pmb{H_1} \to \pmb{H_2}$ as 
\begin{align}
    \overline{\pmb{\mathbb{F}}}(\mathbf{w}) \bydef \begin{bmatrix}
        (\pmb{\mathbb{L}}(\mathbf{u}-\overline{\mathbf{u}}), \pmb{\xi}_1)_{\mathbf{2}} \\
        (\pmb{\mathbb{L}}(\mathbf{u}-\overline{\mathbf{u}}), \pmb{\xi}_2)_{\mathbf{2}} \\
        (\pmb{\mathbb{L}}(\mathbf{u}-\overline{\mathbf{u}}), \pmb{\xi}_3)_{\mathbf{2}} \\
        \pmb{\mathbb{F}}(\mathbf{u}) + \beta_1  \pmb{\xi}_4 + \beta_2 \pmb{\xi}_5 + \beta_3 \pmb{\xi}_6
    \end{bmatrix}\label{def : Fbar bold}
\end{align}
where $\overline{\mathbf{u}} \bydef \mathbb{J}(\overline{u})$.
Then, if we define $\overline{\mathbb{J}} : \mathbb{R}^3 \times L^2 \to \mathbb{R}^3 \times \pmb{L^2}$ as 
\begin{align}
    \overline{\mathbb{J}} \bydef \begin{bmatrix}
        1 & 0 & 0 & 0 \\
        0 & 1 & 0 & 0 \\
        0 & 0 & 1 & 0 \\
        0 & 0 & 0 & \mathbb{J}
    \end{bmatrix},
\end{align}
and we let $\mathbf{w} \bydef (\beta_1,\beta_2,\beta_3,\mathbf{u}) \in \pmb{H_1}$, we have
\begin{align}
    \overline{\pmb{\mathbb{F}}}(\mathbf{w}) = \overline{\mathbb{J}}(\overline{\mathbb{F}}(\overline{\mathbb{J}}^{-1}(\mathbf{w}))), ~ \text{and} ~ D\overline{\pmb{\mathbb{F}}}(\mathbf{w}) = \overline{\mathbb{J}} D\overline{\mathbb{F}}(\overline{\mathbb{J}}^{-1}(\mathbf{w})) \overline{\mathbb{J}}^{-1}.\label{Fbarbold equivalence}
\end{align}
\subsection{Real-valued periodic spaces}\label{sec : app periodic}
As we are looking for $\mathbf{u} \in \pmb{\mathcal{H}}$, we note that 
\begin{align}
    &u_1(x) \bydef \sum_{n \in \mathbb{N}_0^2} \alpha_{1,n} a_{1,n} \cos(2\pi\tilde{n}_1x_1) \cos(2\pi\tilde{n}_2x_2) \\
    &u_2(x) \bydef \sum_{n \in \mathbb{N}_0 \times \mathbb{N}} \alpha_{2,n} a_{2,n} \cos(2\pi\tilde{n}_1x_1) \sin(2\pi\tilde{n}_2x_2) \\
    &u_3(x) \bydef \sum_{n \in \mathbb{N}\times\mathbb{N}_0} \alpha_{3,n} a_{3,n} \sin(2\pi\tilde{n}_1x_1) \cos(2\pi\tilde{n}_2x_2) \\
    &u_4(x) \bydef \sum_{n \in \mathbb{N}^2} \alpha_{4,n} a_{4,n} \sin(2\pi\tilde{n}_1x_1) \sin(2\pi\tilde{n}_2x_2)
\end{align}
where
\begin{align}
    &\alpha_{1,n} \bydef \begin{cases}
        1 & n = (0,0) \\
        2 & n = (k,0), (0,k), ~ \text{where} ~ k > 0 \\
        4 & n = (k_1,k_2), ~ \text{where} ~ k_1, k_2 > 0
    \end{cases} \\
    &\alpha_{2,n} \bydef \begin{cases}
        0 & n = (0,0), (k,0), ~ \text{where} ~ k > 0 \\
        2 & n = (0,k), ~ \text{where} ~ k > 0 \\
        4 & n = (k_1,k_2), ~ \text{where} ~ k_1,k_2 > 0
    \end{cases} \\
    &\alpha_{3,n} \bydef \begin{cases}
        0 & n = (0,0), (0,k), ~ \text{where} ~ k > 0 \\
        2 & n = (k,0), ~ \text{where} ~ k > 0 \\
        4 & n = (k_1,k_2), ~ \text{where} ~ k_1,k_2 > 0
    \end{cases} \\
    &\alpha_{4,n} \bydef \begin{cases}
        0 & n = (0,0), (k,0), (0,k) ~ \text{where} ~ k > 0 \\
        4 & n = (k_1,k_2), ~ \text{where} ~ k_1,k_2 > 0
    \end{cases}.
\end{align}
We let $\ell^p_{ee}, \ell^p_{eo}, \ell^p_{oe}, \ell^p_{oo}$ be the restrictions defined as 
\begin{align}
    &\ell^p_{ee} \bydef \left\{ U = (u_n)_{n \in \mathbb{N}_0^2}: ~ \|U\|_{p} \bydef \left(\sum_{n \in \mathbb{N}_0^2} \alpha_{1,n} |u_n|^p\right)^{\frac{1}{p}} < \infty\right\}, \\
    &\ell^p_{eo} \bydef \left\{ U = (u_n)_{n \in \mathbb{N}_0 \times \mathbb{N}}: ~ \|U\|_{p} \bydef \left(\sum_{n \in \mathbb{N}_0 \times \mathbb{N}} \alpha_{2,n} |u_n|^p\right)^{\frac{1}{p}} < \infty\right\} \\
    &\ell^p_{oe} \bydef \left\{ U = (u_n)_{n \in \mathbb{N}\times\mathbb{N}_0}: ~ \|U\|_{p} \bydef \left(\sum_{n \in \mathbb{N}\times\mathbb{N}_0} \alpha_{3,n} |u_n|^p\right)^{\frac{1}{p}} < \infty\right\} \\
    &\ell^p_{oo} \bydef \left\{ U = (u_n)_{n \in \mathbb{N}^2}: ~ \|U\|_{p} \bydef \left(\sum_{n \in \mathbb{N}^2} \alpha_{4,n} |u_n|^p\right)^{\frac{1}{p}} < \infty\right\}.
\end{align}
We then define 
\begin{align}
    \pmb{\ell^p} \bydef \ell^p_{ee} \times \ell^p_{eo} \times \ell^p_{oe} \times \ell^p_{oo}.
\end{align}
For $\mathbf{U} \bydef (U_1,U_2,U_3,U_4)$, its norm is defined as 
\begin{align}
    \|\mathbf{U}\|_{\mathbf{p}} \bydef \left(\|U_1\|_{p}^p + \|U_2\|_{p}^p + \|U_3\|_{p}^p + \|U_4\|_{p}^p\right)^{\frac{1}{p}}.
\end{align}
We still denote the inner product on each space by $(\cdot,\cdot)_2$. That is, 
\begin{align} 
(U,V)_2 \bydef \sum_{n \in \mathcal{I}} \alpha_{k,n} u_n v_n^*,
\end{align}
on the $k$-th space. The weights $\alpha_{k,n}$ and index set $\mathcal{I}$ are chosen so that this coincides with the $\ell^2(\mathbb{Z}^2)$ inner product of the unfolded (full) sequences. Additionally, we define
\begin{align}
    (\mathbf{U},\mathbf{V})_{\mathbf{2}} \bydef (U_1,V_1)_2 + (U_2,V_2)_2 + (U_3,V_3)_2 + (U_4,V_4)_2.
\end{align}
Now, $L$ is invariant under reflectional symmetry, and hence it has a representation in each of the symmetric spaces. Therefore, it makes sense to let
\begin{align}
    &\mathscr{h}_{ee} \bydef \{U \in \ell^2_{ee}, ~ \|U\|_{\mathscr{h}}  < \infty\} \\
    &\mathscr{h}_{eo} \bydef \{U \in \ell^2_{eo}, ~ \|U\|_{\mathscr{h}}  < \infty\} \\
    &\mathscr{h}_{oe} \bydef \{U \in \ell^2_{oe}, ~ \|U\|_{\mathscr{h}} < \infty\} \\
    &\mathscr{h}_{oo} \bydef \{U \in \ell^2_{oo}, ~ \|U\|_{\mathscr{h}} < \infty\} \\
    &\pmb{\mathscr{h}} \bydef \mathscr{h}_{ee} \times \mathscr{h}_{eo} \times \mathscr{h}_{oe} \times \mathscr{h}_{oo},
\end{align}
where in each case $\|U\|_{\mathscr{h}} \bydef \|LU\|_{2}$ (with the weighted norm of the corresponding space). We equip $\pmb{\mathscr{h}}$ with the norm  
\begin{align}
    \|\mathbf{U}\|_{\pmb{\mathscr{h}}} \bydef \sqrt{\|U_1\|_{\mathscr{h}}^2 + \|U_2\|_{\mathscr{h}}^2 + \|U_3\|_{\mathscr{h}}^2 + \|U_4\|_{\mathscr{h}}^2}.
\end{align}
More generally, we can let
\begin{align}
    \mathbf{L} \bydef \begin{bmatrix}
        L & 0 & 0 & 0 \\
        0 & L & 0 & 0 \\
        0 & 0 & L & 0 \\
        0 & 0 & 0 & L
    \end{bmatrix}, ~ \|\mathbf{U}\|_{\pmb{\mathscr{h}}} = \|\mathbf{L} \mathbf{U}\|_{\mathbf{2}}.
\end{align}
For discrete convolution, we use the full Fourier sequence version by unfolding the symmetric sequences. This allows us to define 
{\small\begin{align}
    \mathbf{G}(\mathbf{U}) \bydef \begin{bmatrix}
        g_1(\mathbf{U}) \\
        g_2(\mathbf{U}) \\
        g_3(\mathbf{U}) \\
        g_4(\mathbf{U})
    \end{bmatrix} = \begin{bmatrix} \nu_1(U_1^2 + U_2^2+ U_3^2 + U_4^2)  + \nu_2 (U_1^3 + 3U_1 *(U_2^2 + U_3^2 + U_4^2) + 6U_2 *U_3 *U_4)  \\
     2\nu_1 (U_1 *U_2 + U_4* U_3) + \nu_2 (U_2^3 + 3U_2*(U_1^2 + U_3^2 + U_4^2) + 6U_1 *U_3 *U_4) \\
     2\nu_1 (U_1 *U_3 + U_4* U_2) + \nu_2 (U_3^3 + 3U_3 *(U_1^2 + U_2^2 + U_4^2) + 6U_1 *U_2* U_4) \\
     2\nu_1 (U_1 *U_4 + U_2 *U_3) + \nu_2 (U_4^3 + 3U_4 *(U_1^2 + U_2^2 + U_3^2) + 6U_1 *U_2 *U_3)\end{bmatrix},
\end{align}}
where $U_j^2 = U_j * U_j$ and $U_j^3 = U_j * U_j * U_j$. Additionally, we define $\mathbf{X}_1 \bydef \mathbb{R}^3 \times \pmb{\mathscr{h}}$ and $\mathbf{X}_2 \bydef \mathbb{R}^3 \times \pmb{\ell^2}$ with corresponding norms.
\begin{align}
    \|\mathbf{W}\|_{\mathbf{X}_1} \bydef \sqrt{|\beta_1|^2 + |\beta_2|^2 + |\beta_3|^2 + |\om|\|\mathbf{U}\|_{\pmb{\mathscr{h}}}^2}, ~ \text{and} ~ \|\mathbf{W}\|_{\mathbf{X}_2} \bydef \sqrt{|\beta_1|^2 + |\beta_2|^2 + |\beta_3|^2 + |\om|\|\mathbf{U}\|_{\mathbf{2}}^2}.
\end{align}
We now move to the link between these real periodic spaces and the full complex ones. Note that the operator $\mathbb{J}$ has an equivalent on real valued periodic sequences, which we denote by $J : \ell^2 \to \pmb{\ell^2}$ given by 
\begin{align}
    (J(U))_n \bydef \begin{cases}
        \begin{bmatrix} U_{(0,0)} \\ 0 \\0\\0\end{bmatrix} & n_1 = n_2 = 0 \\
        \begin{bmatrix} \frac{1}{2} (U_{(n_1,0)} + U_{(-n_1,0)})\\0\\\frac{i}{2} (U_{(n_1,0)} - U_{(-n_1,0)})\\0\end{bmatrix} & n_1 \geq 1, n_2 = 0 \\
        \begin{bmatrix} \frac{1}{2} (U_{(0,n_2)} + U_{(0,-n_2)})\\\frac{i}{2} (U_{(0,n_2)} - U_{(0,-n_2)})\\0\\0\end{bmatrix} & n_1 = 0, n_2 \geq 1 \\
        \begin{bmatrix}
            \frac{1}{4} (U_{(n_1,n_2)} + U_{(-n_1,n_2)} + U_{(n_1,-n_2)} + U_{(-n_1,-n_2)}) \\
            \frac{i}{4} (U_{(n_1,n_2)} + U_{(-n_1,n_2)} - U_{(n_1,-n_2)} - U_{(-n_1,-n_2)}) \\
            \frac{i}{4} (U_{(n_1,n_2)} - U_{(-n_1,n_2)} + U_{(n_1,-n_2)} - U_{(-n_1,-n_2)}) \\
            -\frac{1}{4} (U_{(n_1,n_2)} - U_{(-n_1,n_2)} - U_{(n_1,-n_2)} + U_{(-n_1,-n_2)})
        \end{bmatrix} & \mathrm{else}
    \end{cases}.
\end{align}
Its inverse, $J^{-1} : \pmb{\ell^2} \to \ell^2$ is given by 
{\tiny\begin{align}
    J^{-1}(\mathbf{U}) \bydef \begin{cases}
        (U_1)_{(0,0)} & n_1 = n_2 = 0 \\
        (U_1)_{(|n_1|,0)} - i \mathrm{sign}(n_1) (U_3)_{(|n_1|,0)} & n_1 \neq 0, n_2 = 0 \\
        (U_1)_{(0,|n_2|)} - i \mathrm{sign}(n_2) (U_2)_{(0,|n_2|)} & n_1 = 0, n_2 \neq 0 \\
        (U_1)_{(|n_1|,|n_2|)} - i \mathrm{sign}(n_2) (U_2)_{(|n_1|,|n_2|)} - i \mathrm{sign}(n_1) (U_3)_{(|n_1|,|n_2|)} - \mathrm{sign}(n_1)\mathrm{sign}(n_2) (U_4)_{(|n_1|,|n_2|)} & \mathrm{else}
    \end{cases}.
\end{align}}
Now that we have introduced many notations on periodic spaces, we would like to obtain the periodic versions of the zero finding problems $\overline{\mathbb{F}}$ and $\overline{\pmb{\mathbb{F}}}$. To do so, let us discuss the transition between functions and sequences.
\par Now, the map $\gamma$ can be applied to functions in the symmetric spaces as well. In particular, when applying $\gamma$ to a function $u$ in one of the symmetric spaces, the resulting Fourier coefficients will have the symmetry of $u$. Hence, one can only store the coefficients in the corresponding index set, expressed in the cosine/sine basis. As a result, we define $\boldsymbol{\gamma}(\mathbf{u}) \bydef (\gamma_{ee}(u_1),\gamma_{eo}(u_2),\gamma_{oe}(u_3),\gamma_{oo}(u_4)) : \pmb{L^2} \to \pmb{\ell^2}$, where
\begin{align}
    &(\gamma_{ee}(u))_n \bydef \frac{1}{|\om|}\int_{\om} u(x) \cos(2\pi\tilde{n}_1 x_1)\cos(2\pi\tilde{n}_2 x_2)dx, ~~ n \in \mathbb{N}_0^2,\\
    &(\gamma_{eo}(u))_n \bydef \frac{1}{|\om|}\int_{\om} u(x) \cos(2\pi\tilde{n}_1 x_1)\sin(2\pi\tilde{n}_2 x_2)dx, ~~ n \in \mathbb{N}_0\times\mathbb{N},\\
    &(\gamma_{oe}(u))_n \bydef \frac{1}{|\om|}\int_{\om} u(x) \sin(2\pi\tilde{n}_1 x_1)\cos(2\pi\tilde{n}_2 x_2)dx, ~~ n \in \mathbb{N}\times\mathbb{N}_0,\\
    &(\gamma_{oo}(u))_n \bydef \frac{1}{|\om|}\int_{\om} u(x) \sin(2\pi\tilde{n}_1 x_1)\sin(2\pi\tilde{n}_2 x_2)dx, ~~ n \in \mathbb{N}^2.
\end{align}
Note that $\gamma_{eo}(u_2)$ is \emph{not} the restriction of $\gamma(u_2)$: for $u_2 \in L^2_{eo}$ one has $(\gamma_{eo}(u_2))_n = i(\gamma(u_2))_n$, and similarly $(\gamma_{oe}(u_3))_n = i(\gamma(u_3))_n$ and $(\gamma_{oo}(u_4))_n = -(\gamma(u_4))_n$. These factors are exactly the ones appearing in the definition of $J$. We must define $\gamma^{\dagger}_{ee}, \gamma^{\dagger}_{eo}, \gamma^{\dagger}_{oe},$ and $\gamma^{\dagger}_{oo}$ individually though. We have
\begin{align}
    &\gamma^{\dagger}_{ee}(U)(x) \bydef \mathbb{1}_{\om}(x) \sum_{n \in \mathbb{N}_0^2} \alpha_{1,n} u_n \cos(2\pi\tilde{n}_1 x_1) \cos(2\pi\tilde{n}_2 x_2) \\
    &\gamma^{\dagger}_{eo}(U)(x) \bydef \mathbb{1}_{\om}(x) \sum_{n \in \mathbb{N}_0 \times \mathbb{N}} \alpha_{2,n} u_n \cos(2\pi\tilde{n}_1 x_1) \sin(2\pi\tilde{n}_2 x_2) \\
    &\gamma^{\dagger}_{oe}(U)(x) \bydef \mathbb{1}_{\om}(x) \sum_{n \in \mathbb{N}\times \mathbb{N}_0} \alpha_{3,n} u_n \sin(2\pi\tilde{n}_1 x_1) \cos(2\pi\tilde{n}_2 x_2) \\
    &\gamma^{\dagger}_{oo}(U)(x) \bydef \mathbb{1}_{\om}(x) \sum_{n \in \mathbb{N}^2} \alpha_{4,n} u_n \sin(2\pi\tilde{n}_1 x_1) \sin(2\pi\tilde{n}_2 x_2).
\end{align}
We then define $\boldsymbol{\gamma}^{\dagger}(\mathbf{U}) \bydef (\gamma^{\dagger}_{ee}(U_1),\gamma^{\dagger}_{eo}(U_2),\gamma^{\dagger}_{oe}(U_3),\gamma^{\dagger}_{oo}(U_4)) : \pmb{\ell^2} \to \pmb{L^2}$. Now, notice that $\mathbb{1}_{\om}(x)$ commutes with both $R_1$ and $R_2$, since $\om$ is invariant under $R_1$ and $R_2$. Consequently, $(\gamma(R_j u))_n = (\gamma(u))_{R_j n}$ for $j = 1,2$, so $\gamma$ maps each symmetric space of functions into the corresponding space of symmetric sequences. A direct computation using the definitions of $J$ and of $\gamma_{ee},\dots,\gamma_{oo}$ (for instance, for $n_1,n_2 \geq 1$, $\frac{i}{4}\big(e^{-i(a+b)} + e^{-i(-a+b)} - e^{-i(a-b)} - e^{-i(-a-b)}\big) = \cos(a)\sin(b)$ with $a = 2\pi \tilde{n}_1 x_1$, $b = 2\pi\tilde{n}_2 x_2$) then shows that
\begin{align}\label{eq : J gamma}
    J \circ \gamma = \boldsymbol{\gamma} \circ \mathbb{J}, ~ \text{and} ~ \mathbb{J} \circ \gamma^{\dagger} = \boldsymbol{\gamma}^{\dagger} \circ J.
\end{align}
In particular, the already established theory can be used in the real-valued case through the operator $\mathbb{J}$. Hence, all the results hold for $\boldsymbol{\gamma}$ and $\boldsymbol{\gamma}^{\dagger}$.
\subsection{The real-valued periodic system}
We define $\mathbf{F} : \pmb{\mathscr{h}} \to \pmb{\ell^2}$ as $\mathbf{F}(\mathbf{U}) \bydef \mathbf{L} \mathbf{U} + \mathbf{G}(\mathbf{U})$.
Note that 
\begin{align}
    \mathbf{F}(\mathbf{U}) = J(F(J^{-1}(\mathbf{U}))), ~ \text{and} ~ D\mathbf{F}(\mathbf{U}) = J DF(J^{-1}(\mathbf{U})) J^{-1}.
\end{align}
Now, we let  
\begin{align}
    \overline{J} \bydef \begin{bmatrix}
        1 & 0 & 0 & 0 \\
        0 & 1 & 0 & 0 \\
        0 & 0 & 1 & 0 \\
        0 & 0 & 0 & J
    \end{bmatrix}, ~ \overline{J}^{-1} \bydef \begin{bmatrix}
        1 & 0 & 0 & 0 \\
        0 & 1 & 0 & 0 \\
        0 & 0 & 1 & 0 \\
        0 & 0 & 0 & J^{-1}
    \end{bmatrix}
\end{align}
be the periodic versions of $\overline{\mathbb{J}}$ and its inverse respectively. We then define $\pmb{\Xi}_j \bydef J(\Xi_j)$ for $j = 1,\dots,6$. Then, we let $\overline{\mathbf{F}} : \mathbf{X}_1 \to \mathbf{X}_2$ be defined as 
\begin{align}
    \overline{\mathbf{F}}(\mathbf{W}) \bydef \begin{bmatrix}
        |\om|(\mathbf{L}(\mathbf{U}-\overline{\mathbf{U}}),\pmb{\Xi}_1)_{\mathbf{2}} \\
        |\om|(\mathbf{L}(\mathbf{U}-\overline{\mathbf{U}}),\pmb{\Xi}_2)_{\mathbf{2}}\\
        |\om|(\mathbf{L}(\mathbf{U}-\overline{\mathbf{U}}),\pmb{\Xi}_3)_{\mathbf{2}}\\
        \mathbf{F}(\mathbf{U}) + \beta_1 \pmb{\Xi}_4 + \beta_2 \pmb{\Xi}_5 + \beta_3 \pmb{\Xi}_6
    \end{bmatrix}, 
\end{align}
where $\overline{\mathbf{U}} \bydef J(\overline{U})$ and
\begin{align}
    \overline{\mathbf{F}}(\mathbf{W}) = \overline{J}(\overline{F}(\overline{J}^{-1}(\mathbf{W}))), ~ \text{and} ~ D\overline{\mathbf{F}}(\mathbf{W}) = \overline{J} D\overline{F}(\overline{J}^{-1}(\mathbf{W})) \overline{J}^{-1}.\label{Fbarbold periodic equivalence}
\end{align}
\subsection{The transfer principle}
The decomposition is given by the operator $\mathbb{J}$ on functions and its counterpart $J$ on Fourier coefficients, and both are isometric isomorphisms between the relevant spaces (Theorem~\ref{th : J results} and Lemma~\ref{lem : transfer}). Consequently, every norm and operator norm appearing in Theorem~\ref{th: radii polynomial} and in Sections~\ref{sec : bounds} and \ref{sec : instability} is unchanged when the problem is written in the real-valued formulation. We therefore state and prove everything for $\overline{\mathbb{F}}$ and its periodic counterpart $\overline{F}$, and we use the real-valued formulation only to compute the finite-dimensional quantities (the matrices $\overline{B}^N$, $M(\overline{W})$, $P^N$ and their norms), which are then real rather than complex. Theorem~\ref{th: radii polynomial} is applied on the real Hilbert spaces of real-valued functions in $H_1$ and $H_2$, which in the cosine/sine basis correspond to real coefficients, so the solution obtained is real-valued by construction. This is justified by the following lemma.
\begin{lemma}\label{lem : transfer}
Let $\overline{\mathbb{J}} \bydef \mathrm{diag}(1,1,1,\mathbb{J})$ and $\overline{J} \bydef \mathrm{diag}(1,1,1,J)$. Then $\overline{\mathbb{J}} : H_i \to \pmb{H_i}$ and $\overline{J} : X_i \to \mathbf{X}_i$ are isometric isomorphisms for $i = 1,2$, and
\begin{align}
    \overline{\pmb{\mathbb{F}}} = \overline{\mathbb{J}}\,\overline{\mathbb{F}}\,\overline{\mathbb{J}}^{-1}, \qquad \overline{\mathbf{F}} = \overline{J}\,\overline{F}\,\overline{J}^{-1}, \qquad \boldsymbol{\Gamma}^\dagger(J K J^{-1}) = \mathbb{J}\,\Gamma^\dagger(K)\,\mathbb{J}^{-1}
\end{align}
for all $K \in \mathcal{B}(\ell^2)$, where $\boldsymbol{\Gamma}^\dagger(\mathbf{K}) \bydef \boldsymbol{\gamma}^\dagger\mathbf{K}\boldsymbol{\gamma}$. In particular, $\|\overline{J} K \overline{J}^{-1}\| = \|K\|$ for every bounded linear operator $K$ between the spaces $X_i$ (and similarly for $\overline{\mathbb{J}}$ on the spaces $H_i$). Consequently, if $\overline{\mathbb{A}}$ is constructed as in Section~\ref{sec : numerical construction} and $\overline{\pmb{\mathbb{A}}} \bydef \overline{\mathbb{J}}\,\overline{\mathbb{A}}\,\overline{\mathbb{J}}^{-1}$, then the three quantities in \eqref{eq: definition Y0 Z1 Z2} are the same for $(\overline{\mathbb{F}},\overline{\mathbb{A}})$ and for $(\overline{\pmb{\mathbb{F}}},\overline{\pmb{\mathbb{A}}})$, and every bound of Sections~\ref{sec : bounds} and \ref{sec : instability} may be evaluated in either formulation.
\end{lemma}
\begin{proof}
On $L^2$, $\mathbb{J}$ is an isometric isomorphism by Theorem~\ref{th : J results}. Since $l(R_j\zeta) = l(\zeta)$ for $j = 1,2$, $\mathbb{L}$ commutes with $R_1$ and $R_2$, hence with $\mathbb{J}$, so that $\|\mathbb{J}u\|_{\pmb{\mathcal{H}}} = \|\mathbb{L}\mathbb{J}u\|_{\mathbf{2}} = \|\mathbb{J}\mathbb{L}u\|_{\mathbf{2}} = \|u\|_{\mathcal{H}}$. This gives the statement for $\overline{\mathbb{J}}$, since $\overline{\mathbb{J}}$ is the identity on $\mathbb{R}^3$. For $J$, let $U \in \ell^2$ and $u \bydef \gamma^\dagger(U) \in L^2_{\om}$, so that $U = \gamma(u)$. By \eqref{eq : J gamma}, $J(U) = \boldsymbol{\gamma}(\mathbb{J}(u))$, and by Lemma~\ref{lem : gamma and Gamma properties} and its analogue for $\boldsymbol{\gamma}$, $\|J(U)\|_{\mathbf{2}} = \|\mathbb{J}(u)\|_{\mathbf{2}}/\sqrt{|\om|} = \|u\|_2/\sqrt{|\om|} = \|U\|_2$. Since $L$ also commutes with $J$, the same holds for the $\mathscr{h}$-norms, and hence for $\overline{J}$ on $X_1, X_2$. The first two identities are \eqref{Fbarbold equivalence} and \eqref{Fbarbold periodic equivalence}. For the third, \eqref{eq : J gamma} gives $\gamma\,\mathbb{J}^{-1} = J^{-1}\boldsymbol{\gamma}$ and $\mathbb{J}\gamma^\dagger = \boldsymbol{\gamma}^\dagger J$, so $\mathbb{J}\,\gamma^\dagger K \gamma\,\mathbb{J}^{-1} = \boldsymbol{\gamma}^\dagger (JKJ^{-1})\boldsymbol{\gamma}$. The remaining statements follow because conjugating by an isometric isomorphism preserves operator norms.
\end{proof}
Finally, if $u$ is real-valued, then the cosine/sine coefficients $\boldsymbol{\gamma}(\mathbb{J}(u))$ are real. Hence, working with real cosine/sine coefficients is the same as working on the real Hilbert spaces of real-valued functions, as stated in Remark~\ref{rem : real valued}.

\nocite{julia_olivier}
\nocite{julia_interval}
\bibliographystyle{abbrv}
\bibliography{biblio}
\end{document}